\documentclass[reqno]{amsart}
\usepackage{amssymb,latexsym}
\usepackage{amsmath}
\usepackage{amsthm}
\usepackage{graphicx}
\usepackage{hyperref}
\usepackage{titletoc}
\usepackage{cancel}
\usepackage{color,xcolor}
\usepackage{epsfig}
\usepackage{epstopdf}
\usepackage{bm}
\usepackage{esint}
\usepackage{textcase}

\usepackage[pagewise]{lineno}

\numberwithin{equation}{section}
\newtheorem{theorem}{Theorem}[section]

\newtheorem{lemma}[theorem]{Lemma}
\newtheorem{corollary}[theorem]{Corollary}

\newtheorem{definition}[theorem]{Definition}
\newtheorem{remark}[theorem]{Remark}

\def\D{{\mathfrak D}}

\def\begeq{\begin{equation}}
\def\endeq{\end{equation}}

\def \D {\Delta}

\allowdisplaybreaks

\title[Gradient estimates for Lane-Emden equations]{Liouville theorems and gradient estimates for positive solutions to \NoCaseChange{\texorpdfstring{$\Delta_pu+u^q=0$}}{Lane-Emden equations} on a complete manifold}

\author{Linlin Sun}

\author{Youde Wang}

\author{Liqin Zhang}

\address{Linlin Sun, School of Mathematics and Computational Science, Xiangtan University, Xiangtan 411105, China}
\email{sunll@xtu.edu.cn}
	
\address{Youde Wang, 1. School of Mathematics and Information Sciences, Guangzhou University, China; 2. State Key Laboratory of Mathematical Sciences (SKLMS), Academy of Mathematics and Systems Science, Chinese Academy of Sciences, Beijing 100190, China; 3. School of Mathematical Sciences, University of Chinese Academy of Sciences, Beijing 100049, China}
\email{wyd@math.ac.cn}
	
\address{Liqin Zhang, School of Mathematics Sciences, Tsinghua  University, Beijing,  100084, China}
\email{liqin-zhang@mail.tsinghua.edu.cn}

\begin{document}

\maketitle

\rm\begin{abstract}\vspace{-2.5em}
{In this paper, in the full subcritical range $q\in(-\infty,\, p^*-1)$ where
\begin{align*}
p^*=
\begin{cases}
\frac{np}{n-p},&1<p<n,\\[3mm]
+\infty,&p\ge n,
\end{cases}
\end{align*}
we employ a novel method to establish the exact Cheng-Yau logarithmic gradient estimate for positive solutions to the Lane-Emden equation
\begin{align*}
\Delta_pu+u^q=0,
\end{align*}
which is defined on a complete Riemannian manifold with Ricci curvature bounded from below. By virtue of this estimate, the Harnack inequality and the optimal Liouville theorem for such Lane-Emden equation are also derived. Hence, we provide a new proof of the optimal Liouville theorem for $p$-Laplacian Lane-Emden equations established in \cite{HSW}. We study also the relationships among Cheng-Yau type logarithm gradient estimates, Harnack inequalities and Liouville type theorems for positive solutions to the  Lane-Emden equations on Riemannian manifolds.}\\

\end{abstract}

\section{Introduction}

In this paper, we are concerned with the following equation defined on a complete Riemannian manifold $\left(M^n,g\right)$
\begin{align*}
\Delta_pu+ h_0(u)=0,
\end{align*}
where $p>1$, $h_0\in C^1((0,+\infty))$ and
$$\Delta_pu=\mathrm{div}\left(\left|\nabla u\right|^{p-2}\nabla u\right)$$
is the usual $p$-Laplace operator.

Over the past half-century, many mathematicians paid the attention to this equation and great progress has been made for the existence, nonexistence, gradient estimates and Harnack inequalities of solutions to this equation, for instance, the Liouville properties of positive solutions to the equation were established by Gidas-Spruck and Serrin-Zou respectively in \cite{GS, SZ02}. Caffarelli, Gidas, and Spruck  studied the asymptotic symmetry and local behavior of solutions to the critical equation
$$\Delta u + u^\frac{n+2}{n-2} =0$$
in \cite{CGS}. For further results, we refer to \cite{B-V, B-V-V, CM, CMR, C-Yau75, CiFP, CG, CK, Dancer, K-Ni, Li-Z, NiSerrin, PV, PQS, QS}.

Very recently, He and the first and second named authors of the present paper in \cite{HSW} (also see \cite{SunWan}) proved an optimal Liouville theorem, demonstrating the nonexistence of positive solutions for subcritical $p$-Laplacian Lane-Emden equations on complete noncompact Riemannian manifolds with nonnegative Ricci curvature. Their approach is based on two key ingredients: (i) an adapted Nash-Moser iteration scheme yielding universal log-gradient estimates for the degenerate elliptic operator, and (ii) a new Kato-type inequality and integral estimates that produce sharp nonexistence results. These techniques enable them to extend the Euclidean quasilinear theory of Serrin-Zou \cite{SZ02} to general Riemannian manifolds. In particular, as an application of the main theorem of \cite{HSW}, He, Sun and Wang showed that there are no positive solutions to  $\Delta_pu+u^q=0$ on any complete Riemannian manifold $M^n$ with nonnegative Ricci curvature for all
\begin{align*}
    q<
\begin{cases}
\frac{np}{n-p}-1,&1<p<n,\\[3mm]
+\infty,&p\ge n.
\end{cases}
\end{align*}

It is well known that if the Cheng-Yau gradient estimate holds, then the Liouville type theorem follows naturally. This suggests that the optimal range of $q$ for the Liouville theorem with $h_0(u)=u^q$ may coincide with the optimal range for the Cheng-Yau logarithmic gradient estimate. Hence a natural problem arises:
\medskip

\textbf{Problem:} {\it``whether one can establish a Cheng-Yau logarithmic gradient estimate for positive solutions to $p$-Laplace Lane-Emden type equation $$\Delta_pu+ h_0(u)=0$$ defined on a complete manifold with Ricci curvature lower bound, when $h_0(u)\geq0$ and satisfies an appropriate subcritical growth condition?"}
\medskip

For the sake of simplicity, in this paper we will focus on the following $p$-Laplace Lane-Emden equation
\begin{align}\label{new1.1}
\Delta_pu+u^q=0,
\end{align}
which is defined on a complete manifold with Ricci curvature lower bound, and try to establish exact Cheng-Yau gradient estimates on the positive solutions to this equation with {\it $q$ $(<p^*-1)$ is subcritical} where $p^*=\frac{np}{n-p}$ for $1<p<n$ or $p^*=+\infty$ for $p\geq n$ is the critical Sobolev exponent. In other words, one wants to know what is the optimal range of $q$?

Next, let us recall some other closely related literature on Cheng-Yau gradient estimates of the positive solutions to Lane-Emden equations defined on complete Riemannian manifolds. In 1975, Cheng-Yau's renowned gradient estimate for harmonic functions \cite{C-Yau75} demonstrated that every positive harmonic function on any complete Riemannian manifold with nonnegative Ricci curvature is constant. This result was extended to  $p$-harmonic functions by Kotschwar and Ni \cite{K-Ni} under a nonnegative sectional curvature assumption. Subsequently, Wang and Zhang \cite{WanZ} initially employed the Moser iteration technique to investigate local gradient estimates and Harnack inequalities for $p$-harmonic functions on Riemannian manifolds. They established that any positive $p$-harmonic function on any complete Riemannian manifold with nonnegative Ricci curvature is constant. Notably, Wang and Zhang's result required only the lower bound of the Ricci curvature, thereby extending Cheng-Yau's result for harmonic functions to $p$-harmonic functions and significantly enhancing Kotschwar and Ni's finding.

Using Cheng-Yau's method, Li \cite{Li91} considered the more general Lane-Emden type equation (with $p=2$) and obtained several gradient estimates and Harnack inequalities on Riemannian manifolds with nonnegative Ricci curvature under the assumption $1\leq q < \frac{n}{n-2}, \ n\geq 4$. Notably, he established a Liouville theorem concerning the nonexistence of positive solutions. When $n\geq 5$, Ma, Huang, and Luo \cite{MHL} studied the same equation and proved a gradient estimate by which one can derive the nonexistence of positive solutions (assumed bounded when $q>1$) for
$$-\infty< q < \frac{2n^2 + 9n + 6}{2n(n+2)}.$$

In 2023, Wang and Wei \cite{WanWei} used the Nash-Moser iteration method to derive Cheng-Yau type gradient estimates for positive solutions to \eqref{new1.1} in the case $p=2$ and
$$q\in \left(-\infty,~\frac{n+1}{n-1}+\frac{2}{\sqrt{n(n-1)}}\right).$$
Shortly after, for the case $p=2$, inspired by Li's method \cite{Li91}, Lu used the method of maximum principle to prove in \cite{Lu} that the Cheng-Yau logarithm gradient estimate holds for $q$ in the following range
\begin{align*}
    q<
\begin{cases}
\frac{n+2}{n-2},&n>2,\\[3mm]
+\infty,&n=2.
\end{cases}
\end{align*}
Almost simultaneously, He, Wang and Wei \cite{HWW} used the Nash-Moser iteration method  to obtained the Cheng-Yau estimate for positive solutions to \eqref{new1.1} for $p>1$, $n>2$ and  $q$ belongs to the following range:
$$q\in \left(-\infty,~\frac{n+3}{n-1}(p-1)\right).$$

More recently, Sun \cite{Sun2026} established sharp amplitude and gradient comparison estimates for positive solutions of a class of semilinear elliptic equations on complete manifolds with a Ricci lower bound. The local estimates are uniform in the mixing coefficients and the number of terms for positive mixtures of subcritical powers, and the equality case yields a hyperbolic rigidity statement. These results concern the semilinear Laplacian and a comparison framework different from the $p$-Laplace estimates considered here.

For more conclusions on Cheng-Yau gradient estimates and Liouville properties for positive solutions to
$$\Delta_p u+ h_0(u, |\nabla u|)=0$$
on a complete Riemannian manifold we refer to \cite{HanHeWan23, HanHeWan26, HeHuWan26, HeMaWan25, HeWan26}.

Recently, Wang and Zhang in \cite{WZ} derived  the following gradient estimate for $n\ge3$ and $\mathrm{Ric}\ge-(n-1)\kappa$
\begin{align}\label{001.2}
\mathop{\sup}\limits_{B_{\frac{R}{2}}\left(o\right)}\frac{|\nabla u|^2}{u^\beta}\le\mathcal{C}\frac{1+\kappa R^2}{R^2}\mathop{\sup}\limits_{B_{{R}}(o)}\left(u^{2-\beta}\right)
\end{align}
for positive solutions to \eqref{new1.1} under the assumption
\begin{align*}
q\in\left(-\infty,\quad\frac{\beta}{2}\frac{n+1}{n-1}(p-1)+\sqrt{\beta(p-1)\left[\frac{p-n}{(n-1)^2}\beta+\frac{2}{n-1}\right]}\right).
\end{align*}
It is worth noting that $\beta>0$ must satisfy $$\beta(p-1)\left[\frac{p-n}{(n-1)^2}\beta+\frac{2}{n-1}\right]>0.$$
Moreover, in the case $M$ is an Euclidean space, this equation was studied by Serrin and Zou in \cite{SZ02} and some Liouville theorems and universal estimates were established. By using \eqref{001.2} and the Harnack inequalities in \cite{SZ02}, Wang and Zhang \cite{WZ} derived Cheng-Yau type gradient estimates for positive solutions to \eqref{new1.1} in $\mathbb{R}^n$ under the assumption
\begin{align*}
q<
\begin{cases}
\frac{n(p-1)}{n-p},&1<p<n,\\[3mm]
+\infty,&p\ge n.
\end{cases}
\end{align*}
Obviously, for $1<p<n$ we have
$$\frac{n(p-1)}{n-p}<\frac{np}{n-p}-1=p^*-1.$$
Thus, before the present work, even for the case $p\neq 2$, $1<p<n$ and $\Omega$ is a domain in an Euclidean space, it seems that one did not know whether or not the local Cheng-Yau logarithmic gradient estimates for positive solutions to \eqref{new1.1} on $\Omega$ holds true or not as $-\infty< q <p^*-1$.

Unfortunately, the method adopted in \cite{HWW} can not be improved directly to approach the present situation. It seems that the approach in \cite{Lu} does not necessarily work for $p\neq2$. Here, we will combine the Kato-type inequality established recently in \cite{HSW}, the $\beta$-gradient estimates obtained in \cite{WZ}, the Morrey-Sobolev inequality, weak Harnack inequality and Nash-Moser iteration to approach this problem.

\vspace{2ex}

First, we introduce the definition of solutions to equation \eqref{new1.1}.
\begin{definition}
$u$ is said to be a positive (weak) solution of equation \eqref{new1.1} on an open set $\Omega\subset M$, if $u>0$, $u\in C^1(\Omega)\cap W_{loc}^{1,p}(\Omega)$ and for all $\psi\in W_{0}^{1,p}(\Omega)$, we have
\begin{align*}
\int_\Omega{\left|\nabla u\right|^{p-2}\langle\nabla u,\nabla\psi\rangle}=\int_\Omega{u^q}\psi.
\end{align*}
\end{definition}
On the regular set $\{\nabla u\neq 0\}$, the $p$-Laplace equation is uniformly elliptic locally. Standard interior regularity therefore justifies the classical differentiations below; the pointwise computations are first carried out on this set.

Then, we give a general theorem on the relation between $\beta$-gradient estimates and logarithm gradient estimates to positive weak $p$-superharmonic functions, which will be useful in the proof of Theorem \ref{theorem1.1} under $p\ge n$. In fact, by the $\beta$-gradient estimate we mean an estimate of the following form:
\begin{align*}
\mathop{\sup}\limits_{B_{\frac{\Hat{r}}{2}}(x_0)}\frac{|\nabla v|^2}{v^\beta}\le C_1\frac{1+\kappa \Hat{r}^2}{\Hat{r}^2}\mathop{\sup}\limits_{B_{\Hat{r}}(x_0)}\left(v^{2-\beta}\right).
\end{align*}
For its precise definition, see Definition \ref{def3.1}. In addition, it is worth noting that when $\beta=2$, the $\beta$-gradient estimate is actually the logarithm gradient estimate.
\begin{theorem}\label{theorem3.3}
Let $(M,g)$ be an $n$-dim $(n\ge2)$ complete manifold with $\mathrm{Ric}\ge-(n-1)\kappa$, where $\kappa$ is a non-negative constant. Let $p>1$ and let $\Omega\subset M$ be open. Suppose that $v$ is a positive weak $p$-superharmonic function. Moreover, there exists
\begin{align}\label{beta}
\begin{split}
\begin{cases}
\beta\in\left(2,~\frac{2(n-1)}{n-p}\right),&1<p<n,\\[3mm]
\beta\in(2,~+\infty),&p\ge n,
\end{cases}
\end{split}
\end{align}
such that $v$ satisfies $\beta$-gradient estimate. Then for any $B_{17R}(o)\subset\Omega$, the following gradient estimate holds true
\begin{align*}
    \mathop{\sup}_{B_{R}(o)}\frac{|\nabla v|}{v}\le\Hat{\mathcal{C}}(C_1,n,p,\beta)\frac{1+\sqrt{\kappa}R}{R}.
\end{align*}
\end{theorem}

\begin{remark}
\item[(1)] Here, $C_1$ is the constant in Definition \ref{def3.1}.

\item[(2)] The definition of weak $p$-superharmonic function is given in Definition \ref{def2.1}.

\item[(3)] Indeed, for positive solutions of \eqref{new1.1}, suitable $\beta$-gradient estimates follow under some additional assumptions on $q$. Furthermore, we will focus on applying the above fact to obtain the Cheng-Yau gradient estimates in the case $p\ge n$.

\item[(4)] The above theorem can be used to study a wider class of equations, for instance,

\begin{align*}
\begin{split}
\begin{cases}
\Delta_pu+{h}_0(u,|\nabla u|^2)=0,\\[3mm]
u>0,\quad\quad\Delta_pu\le0.
\end{cases}
\end{split}
\end{align*}
Notably, under the assumptions of Theorem \ref{theorem7.4}, the $\beta$-gradient estimate can be obtained by following the proof in the reference \cite{WZ}, and then the Cheng-Yau gradient estimate follows by applying the above theorem.
\end{remark}

Lemma \ref{Lemma4.5} provides an estimate of the following type
\begin{align*}
\mathop{\sup}\limits_{B_{l_0R}(x_0)}\frac{|\nabla u|^p}{u^p}\le\mathcal{C}_{9}(n,p,q,l_0)\left[\left(\frac{1+\sqrt{\kappa}R}{R}\right)^p+\left\|u^{q-p+1}\right\|_{L^\infty(B_R(x_0))}\right],
\end{align*}
where $l_0\in(0,1)$ and $u$ is a positive solution to equation \eqref{new1.1} on the geodesic ball $B_{2R}(x_0)\subset M$.
Hence, the above estimate implies that $$\mathop{\sup}\limits_{B_{l_0R}(x_0)}\frac{|\nabla u|^p}{u^p}$$ is controlled by $\left\|u^{q-p+1}\right\|_{L^\infty(B_R(x_0))}$ together with the geometric term
$$\left(\frac{1+\sqrt{\kappa}R}{R}\right)^p.$$
Accordingly, the following theorem focuses on the $L^\infty$ estimates for $u^{q-p+1}$ under $1<p<n$.

\begin{theorem}\label{theorem5.1}
Let $1<p< n$ and $(M,g)$ be an $n$-dim $(n\ge2)$ complete manifold with $\mathrm{Ric}\ge-(n-1)\kappa$, where $\kappa$ is a non-negative constant. Assume $u$ is a positive solution to equation \eqref{new1.1} on the geodesic ball $B_{3R}(x_0)\subset M$. Suppose that $q$ satisfies
\begin{align*}
p-1<q<\frac{np}{n-p}-1.
\end{align*}
Then there exists a positive constant ${\mathcal{C}}={\mathcal{C}}(n,p,q)$ such that the following estimate holds true
\begin{align*}
\left\|u^{q-p+1}\right\|_{L^\infty(B_R(x_0))}\le\mathcal{C}\left(\frac{1+\sqrt{\kappa}R}{R}\right)^p.
\end{align*}
\end{theorem}

\begin{remark}
To obtain the above $L^\infty$-estimate, we employed the Kato's inequality and Morrey-Sobolev inequality. Indeed, this approach can be applied to study a wider class of equations, for instance,
\begin{align*}
\Delta_pu+{h}_0(u)=0.
\end{align*}
For the assumptions on $h_0$, see Theorem \ref{theorem7.1}.
\end{remark}

Next, we use Theorem \ref{theorem3.3} and Theorem \ref{theorem5.1} to derive the Cheng-Yau gradient estimate.
\begin{theorem}\label{theorem1.1}
Let $1<p$ and $(M,g)$ be an $n$-dim $(n\ge2)$ complete manifold with $\mathrm{Ric}\ge-(n-1)\kappa$, where $\kappa$ is a non-negative constant. Assume $u$ is a positive solution to equation \eqref{new1.1} on the geodesic ball $B_{17\widetilde{ R}}(o)\subset M$. Suppose $q$ satisfies
\begin{align*}
    q<
\begin{cases}
\frac{np}{n-p}-1,&1<p<n,\\[3mm]
+\infty,&p\ge n,
\end{cases}
\end{align*}
then there exists a positive constant ${\mathcal{C}}={\mathcal{C}}(n,p,q)$, which depends only on $n$, $p$ and $q$, such that the following estimate holds true
\begin{align*}
\sup_{B_{\widetilde R}(o)}\frac{|\nabla u|}{u}\le\mathcal{C}\frac{1+\sqrt{\kappa}\widetilde R}{\widetilde R}.
\end{align*}
\end{theorem}

\begin{remark}
\item[(1)] The exponent $q$ in the above theorem is sharp. Indeed, for $1<p<n$, $$U=A\left(1+|x|^\frac{p}{p-1}\right)^{-\frac{n-p}{p}}$$
with $$A^{p^*-p}=n\left(\frac{n-p}{p-1}\right)^{p-1}$$
satisfies $\Delta_pU+U^{p^*-1}=0$ in $\mathbb{R}^n$, whereas the estimate would forth $U$ to be constant as $\widetilde{R}\longrightarrow \infty$.

\item[(2)] When $p=2$, the principle operator $\Delta_pu$ of the equation \eqref{new1.1} reduces to $\Delta u$. For this case, Lu gave a proof in \cite{Lu}. Our method is different from Lu's approach, which uses the maximum principle and Bernstein's method.
\end{remark}

As a corollary, we can get the following Liouville theorem.
\begin{corollary}\label{corollary1.2}
Let $1<p$ and $(M,g)$ be an $n$-dim $(n\ge2)$ complete, noncompact manifold with  non-negative Ricci curvature. Suppose $q$ satisfies
\begin{align*}
    q<
\begin{cases}
\frac{np}{n-p}-1,&1<p<n,\\[3mm]
+\infty,&p\ge n,
\end{cases}
\end{align*}
    then \eqref{new1.1} admits no positive solution on $M$.
\end{corollary}

\begin{remark}
Although the above corollary was proved in \cite{HSW}, we give a new proof here from a different viewpoint.
\end{remark}

Subsequently, we use Theorem \ref{theorem1.1} to derive the following Harnack inequality.
\begin{corollary}\label{corollary1.5}
Let $1<p$ and $(M,g)$ be an $n$-dim $(n\ge2)$ complete manifold with $\mathrm{Ric}\ge-(n-1)\kappa$, where $\kappa$ is a non-negative constant. Assume $u$ is a positive solution to equation \eqref{new1.1} on $\Omega\subset M$ and $q$ satisfies
\begin{align*}
q<
\begin{cases}
\frac{np}{n-p}-1,&1<p<n,\\[3mm]
+\infty,&p\ge n.
\end{cases}
\end{align*}
Let $$\sqrt{\kappa}r\le1\quad and\quad B_{17r}(o)\subset\Omega,$$  then there exists a positive constant $\overline{\mathcal{C}}=\overline{\mathcal{C}}(n,p,q)$, such that the following Harnack inequality holds true
\begin{align*}
\mathop{\sup}_{B_{r}(o)}u\le\overline{\mathcal{C}}\mathop{\inf}_{B_{r}(o)}u.
\end{align*}
\end{corollary}

\begin{remark}
\item[(1)] In the proof of Theorem \ref{newtheorem3.2}, we show that by supposing $u>0$ satisfies $\beta$-gradient estimate and weak Harnack inequality, one can also achieve Harnack inequality.

\item[(2)] In $\mathbb{R}^n$, by Theorem 4.1 $(a)$ in \cite{SZ02}, one can achieve the Harnack inequality under $1<p<n$ and $p-1<q<\frac{p(n-1)}{n-p}-1$. The above corollary not only generalizes the result to Riemannian manifolds, but also optimizes the range of the parameter.
\end{remark}

Next, we use Corollary \ref{corollary1.5} to derive the following $L^\infty$-estimate of $u^{q-p+1}$.
\begin{corollary}\label{corollary1.12}
Let $1<p$ and $(M,g)$ be an $n$-dim $(n\ge2)$ complete manifold with $\mathrm{Ric}\ge-(n-1)\kappa$, where $\kappa$ is a non-negative constant. Assume $u$ is a positive solution to equation \eqref{new1.1} on the geodesic ball $B_{17R}(o)\subset M$. Suppose $q$ satisfies
\begin{align*}
    q<
\begin{cases}
\frac{np}{n-p}-1,&1<p<n,\\[3mm]
+\infty,&p\ge n,
\end{cases}
\end{align*}
then there exists a positive constant ${\mathcal{C}}={\mathcal{C}}(n,p,q)$, which depends only on $n$, $p$ and $q$, such that the following estimate holds true
\begin{align*}
\sup_{B_R(o)}u^{q-p+1}\le\mathcal{C}\left(\frac{1+\sqrt{\kappa} R}{ R}\right)^p.
\end{align*}
\end{corollary}
\begin{remark}
    By Theorem \ref{theorem1.1} and Corollary \ref{corollary1.12}, we obtain that, under the assumptions of Corollary \ref{corollary1.12}, the following estimate holds
    \begin{align*}
        \sup_{B_R(o)}\left(\frac{|\nabla u|^p}{u^p}+u^{q-p+1}\right)\le\mathcal{C}(n,p,q)\left(\frac{1+\sqrt{\kappa} R}{ R}\right)^p.
    \end{align*}
\end{remark}

Finally, we give the gradient estimate for positive solutions of equation  \eqref{new1.1}. By Remark 1.13, we obtain the following corollary.
\begin{corollary}\label{corollary1.11}
   Let $1<p$ and $(M,g)$ be an $n$-dim $(n\ge2)$ complete manifold with $\mathrm{Ric}\ge-(n-1)\kappa$, where $\kappa$ is a non-negative constant. Assume $u$ is a positive solution to equation \eqref{new1.1} on $\Omega\subset M$ and $q$ satisfies
\begin{align*}
p-1<q<
\begin{cases}
\frac{np}{n-p}-1,&1<p<n,\\[3mm]
+\infty,&p\ge n,
\end{cases}
\end{align*}
 then there exists a positive constant $\mathcal{C}$, depending on $n,\,p$ and $q$, such that the following estimate holds true
\begin{align*}
u(x)^{\frac{q+1}{p}}+|\nabla u(x)|\le \mathcal{C}\left( \frac{1+\sqrt{\kappa}d(x,\partial\Omega)}{d(x,\partial\Omega)}\right)^{\frac{q+1}{q+1-p}}.
\end{align*}
Here $x\in\Omega$.
\end{corollary}
\begin{remark} This corollary is analogous to Theorem 3.3 in \cite{PQS}, but our proof is established from a different angle. It is worth noting that \cite{PQS} works in the Euclidean space, whereas our result is established on Riemannian manifolds.
\end{remark}


\vspace{2ex}

The Harnack inequality, the $\beta$-gradient estimate, and the Cheng-Yau gradient estimate are closely connected. First, we can use the Harnack inequality to deduce the Cheng-Yau gradient estimate from the $\beta$-gradient estimate, as shown in the proof of Theorem \ref{theorem3.3}. Secondly, the $\beta$-gradient estimate together with the weak Harnack inequality yields the Harnack inequality; see the proof of Theorem \ref{newtheorem3.2} for details. Thirdly, the Cheng-Yau gradient estimate implies the Harnack inequality; see Corollary \ref{corollary1.5}. Here the implication from the $\beta$-gradient estimate to the Harnack inequality uses the range \eqref{beta} and weak $p$-superharmonicity.


\vspace{2ex}

In Section 2, we present some preliminary theorems, which will be useful in later sections. In particular, we prove Theorem \ref{newtheorem2.2} and Theorem \ref{theorem2.6}. Theorem \ref{newtheorem2.2} provides a weak Harnack inequality. Theorem \ref{theorem2.6} shows how to get the $L^\infty$-estimate from a particular integral estimate via Nash-Moser iteration. In Section 3, we show how to deduce the Cheng-Yau gradient estimate from the $\beta$-gradient estimate. In Chapter 4, we give the proof of Lemma \ref{Lemma4.5}. In Chapter 5, we employed the Kato's inequality and Morrey-Sobolev inequality to give a proof of Theorem \ref{theorem5.1}. In Chapter 6, we present the proofs of the remaining results. In the last chapter, we state some more general theorems without proof.

\section{Preliminaries}

In this section, we first recall some elementary inequalities for functions in Sobolev spaces and give the proof of Morrey-Sobolev inequalities on a manifold. Then, we employ Nash-Moser iteration to establish a weak Harnack inequality for weak $p$-superharmonic functions on a manifold. We also derive a general $L^\infty$-estimates for functions which fulfill some integral inequalities.

\subsection{\texorpdfstring{Poincar\'e}{Poincare} and Sobolev inequalities}

We begin with the following Saloff-Coste's Sobolev inequality.
\begin{theorem}[see Theorem 10.3 in \cite{SC}]  Let $(M,g)$ be an $n$-dim $(n\ge2)$ complete manifold with $\mathrm{Ric}\ge-(n-1)\kappa$, where $\kappa$ is a non-negative constant. If $1\le \widetilde{p}<n$, then there exists $\widetilde{\mathcal{C}}$, depending on $n$ and $\widetilde{p}$, such that, for any ball $B=B_r(o)\subset M$, we have
$$\|h\|_{L^{\frac{n\widetilde p}{n-\widetilde p}}(B)}\le \exp\left\{\widetilde{\mathcal{C}}(1+\sqrt{\kappa}r)\right\}V^{-\frac{1}{n}}r\left(\|\nabla h\|_{L^{\widetilde p}(B)}+r^{-1}\|h\|_{L^{\widetilde p}(B)}\right),$$
where $h\in C_c^\infty(B)$ and $V=vol(B)$. If $\widetilde{p}\ge n$,then the above inequality holds with $n$ replaced by any $n'>\widetilde p$.

\end{theorem}

We also need the following Poincar\'e inequality. Write
\begin{align*}
    h_D=\frac{1}{|D|}\int_Dh
\end{align*}
for the integral average over a set of positive finite volume.
\begin{theorem}[see Theorem 9.2 in \cite{SC}]
Let $(M,g)$ be an $n$-dim $(n\ge2)$ complete manifold with $\mathrm{Ric}\ge-(n-1)\kappa$, where $\kappa$ is a non-negative constant. Given $1\le \widetilde{p}$, there exist $\widetilde{\mathcal{C}}$, depending only on $n$, and $\widetilde{\mathcal{C}}_0$, depending on $n$ and $\widetilde p$, such that,  for any ball $B=B_r(o)\subset M$, we have
$$\left(\int_B\left|h-\fint_B h\right|^{\widetilde{p}}\right)^{\frac{1}{\widetilde{p}}}\le\widetilde{\mathcal{C}}_0\exp\left\{\widetilde{\mathcal{C}}\sqrt{\kappa}r\right\}r\|\nabla h\|_{L^{\widetilde{p}}(B)},\quad \forall h\in  W^{1,\widetilde{p}}(B).$$
\end{theorem}

By density, the preceding Sobolev inequalities apply to $W_0^{1,\widetilde{p}}(B)$.
Now we can state the following Morrey-Sobolev inequality.
\begin{theorem}\label{theorem2.3}
Let $(M,g)$ be an $n$-dim $(n\ge2)$ complete manifold with $\mathrm{Ric}\ge-(n-1)\kappa$, where $\kappa$ is a non-negative constant. Given $\widetilde{p}$ such that $n< \widetilde{p}$, there exist $\widetilde{\mathcal{C}}$, depending only on $n$, and $\widetilde{\mathcal{C}}_0$, depending on $n$ and $\widetilde p$, such that,  for any ball $B_{2r}(o)\subset  M$, we have
$$\mathop{\mathrm{esssup}}\limits_{B_{\frac{r}{2}}(o)}|h|\le\widetilde{\mathcal{C}}_0\exp\left\{\widetilde{\mathcal{C}}\sqrt{\kappa}r\right\}\left[\left(\fint_{B_r(o)}|h|^{\widetilde{p}}\right)^{\frac{1}{\widetilde{p}}}+r\left(\fint_{B_r(o)}|\nabla h|^{\widetilde{p}}\right)^{\frac{1}{\widetilde{p}}}\right],$$
where $h\in W^{1,\widetilde{p}}(B_r(o))$.
\end{theorem}

\begin{proof}The proof is classical. For reader's convenience, we provide a proof here.

Fix a Lebesgue point $x\in B_{\frac{r}{2}}(o)$ and set
$$r_i=\frac{r}{2^{i+1}},\quad D_i=B_{r_i}(x).$$
Then $B_{r_i}(x)\subset B_r(o)$. Since $x$ is a Lebesgue point and $r_i\longrightarrow0_+$, we have
\begin{align}\label{s2.1}
\left|h(x)-h_{D_0}\right|=&\left|\sum_{i=0}^\infty \left(h_{D_{i+1}}-h_{D_i}\right)\right|\le\sum_{i=0}^\infty \left|h_{D_{i+1}}-h_{D_i}\right|=\sum_{i=0}^\infty \left|\fint_{D_{i+1}}\left(h-h_{D_i}\right)\right|\nonumber\\
\le&\sum_{i=0}^\infty \fint_{D_{i+1}}\left|h-h_{D_i}\right|\le\sum_{i=0}^\infty \frac{|D_i|}{|D_{i+1}|}\fint_{D_{i}}\left|h-h_{D_i}\right|.
\end{align}
By the Bishop-Gromov comparison theorem, we have
\begin{align*}
\frac{|D_i|}{|D_{i+1}|}\le \widetilde{\mathcal{C}}_1(n)\exp\{\widetilde{\mathcal{C}}_1(n)\sqrt{\kappa}r\}.
\end{align*}
By H\"older's inequality and Poincar\'e's inequality, we obtain
\begin{align*}
\fint_{D_{i}}\left|h-h_{D_i}\right|\le&\left(\fint_{D_{i}}\left|h-h_{D_i}\right|^{\widetilde{p}}\right)^{\frac{1}{\widetilde{p}}}\le\widetilde{\mathcal{C}}_2(n,\widetilde{p})\exp\left\{\widetilde{\mathcal{C}}_3(n)\sqrt{\kappa}r_i\right\}r_i\left(\fint_{D_{i}}\left|\nabla h\right|^{\widetilde{p}}\right)^{\frac{1}{\widetilde{p}}}\\
\le&\widetilde{\mathcal{C}}_2(n,\widetilde{p})\exp\left\{\widetilde{\mathcal{C}}_3(n)\sqrt{\kappa}r\right\}r_i\left(\fint_{D_{i}}\left|\nabla h\right|^{\widetilde{p}}\right)^{\frac{1}{\widetilde{p}}}.
\end{align*}
Substituting the above two inequalities into \eqref{s2.1}, we arrive at
\begin{align}\label{s2.2}
\left|h(x)-h_{D_0}\right|\le&\widetilde{\mathcal{C}}_1\widetilde{\mathcal{C}}_2\exp\left\{(\widetilde{\mathcal{C}}_1+\widetilde{{\mathcal{C}}}_3)\sqrt{\kappa}r\right\}\sum_{i=0}^\infty r_i\left(\fint_{D_{i}}\left|\nabla h\right|^{\widetilde{p}}\right)^{\frac{1}{\widetilde{p}}}.
\end{align}
Since $B_{r_i}(x)\subset B_r(o)$, we have
\begin{align}\label{s2.3}
\left(\fint_{D_{i}}\left|\nabla h\right|^{\widetilde{p}}\right)^{\frac{1}{\widetilde{p}}}\le\left(\frac{|B_r(o)|}{|D_i|}\right)^\frac{1}{\widetilde{p}}\left(\fint_{B_r(o)}\left|\nabla h\right|^{\widetilde{p}}\right)^{\frac{1}{\widetilde{p}}}.
\end{align}
By the Bishop-Gromov comparison theorem, we have
\begin{align}\label{s2.4}
\frac{|B_r(o)|}{|D_i|}\le\frac{|B_{\frac{3}{2}r}(x)|}{|D_i|}\le \widetilde{\mathcal{C}}_4(n)\exp\{\widetilde{\mathcal{C}}_4(n)\sqrt{\kappa}r\}\left(\frac{r}{r_i}\right)^n=\widetilde{\mathcal{C}}_4(n)\exp\{\widetilde{\mathcal{C}}_4(n)\sqrt{\kappa}r\}2^{(i+1)n}.
\end{align}
Substituting \eqref{s2.4} into \eqref{s2.3}, we obtain
\begin{align}\label{s2.5}
\left(\fint_{D_{i}}\left|\nabla h\right|^{\widetilde{p}}\right)^{\frac{1}{\widetilde{p}}}\le&\left[\widetilde{\mathcal{C}}_4\exp\{\widetilde{\mathcal{C}}_4\sqrt{\kappa}r\}2^{(i+1)n}\right]^\frac{1}{\widetilde{p}}\left(\fint_{B_r(o)}\left|\nabla h\right|^{\widetilde{p}}\right)^{\frac{1}{\widetilde{p}}}\nonumber\\
\le&(\widetilde{\mathcal{C}}_4+1)\exp\{\widetilde{\mathcal{C}}_4\sqrt{\kappa}r\}2^{\frac{(i+1)n}{\widetilde{p}}}\left(\fint_{B_r(o)}\left|\nabla h\right|^{\widetilde{p}}\right)^{\frac{1}{\widetilde{p}}}.
\end{align}
Inserting \eqref{s2.5} into \eqref{s2.2}, we arrive at
\begin{align*}
\left|h(x)-h_{D_0}\right|\le&\widetilde{\mathcal{C}}_1\widetilde{\mathcal{C}}_2(\widetilde{\mathcal{C}}_4+1)\exp\left\{(\widetilde{\mathcal{C}}_1+\widetilde{{\mathcal{C}}}_3+\widetilde{{\mathcal{C}}}_4)\sqrt{\kappa}r\right\}\left(\fint_{B_r(o)}\left|\nabla h\right|^{\widetilde{p}}\right)^{\frac{1}{\widetilde{p}}}\sum_{i=0}^\infty r_i2^{\frac{(i+1)n}{\widetilde{p}}}\nonumber\\
=&\widetilde{\mathcal{C}}_1\widetilde{\mathcal{C}}_2(\widetilde{\mathcal{C}}_4+1)\exp\left\{(\widetilde{\mathcal{C}}_1+\widetilde{{\mathcal{C}}}_3+\widetilde{{\mathcal{C}}}_4)\sqrt{\kappa}r\right\}\left(\fint_{B_r(o)}\left|\nabla h\right|^{\widetilde{p}}\right)^{\frac{1}{\widetilde{p}}}r\sum_{i=0}^\infty 2^{(i+1)\left(\frac{n}{\widetilde{p}}-1\right)}.
\end{align*}
Since
$$\sum_{i=0}^\infty 2^{(i+1)\left(\frac{n}{\widetilde{p}}-1\right)}<+\infty,$$
we have
\begin{align}\label{s2.6}
\left|h(x)-h_{D_0}\right|\le \widetilde{\mathcal{C}}_5(n,\widetilde{p})\exp\left\{\widetilde{\mathcal{C}}_6(n)\sqrt{\kappa}r\right\}r\left(\fint_{B_r(o)}\left|\nabla h\right|^{\widetilde{p}}\right)^{\frac{1}{\widetilde{p}}}.
\end{align}
By \eqref{s2.4} and H\"older's inequality, we obtain
\begin{align}\label{s2.7}
\left|h_{D_0}\right|=&\left|\fint_{D_0}h\right|\le\frac{|B_r(o)|}{|D_0|}\fint_{B_r(o)}\left|h\right|\le 2^n \widetilde{\mathcal{C}}_4\exp\{\widetilde{\mathcal{C}}_4\sqrt{\kappa}r\}\fint_{B_r(o)}|h|\nonumber\\
\le&2^n \widetilde{\mathcal{C}}_4\exp\{\widetilde{\mathcal{C}}_4\sqrt{\kappa}r\}\left(\fint_{B_r(o)}
|h|^{\widetilde{p}}\right)^{\frac{1}{\widetilde{p}}}.
\end{align}
Thus we conclude from \eqref{s2.6} and \eqref{s2.7}
\begin{align*}
|h(x)|\le\left|h(x)-h_{D_0}\right|+\left|h_{D_0}\right|\le\widetilde{\mathcal{C}}_0(n,\widetilde{p})\exp\left\{\widetilde{\mathcal{C}}(n)\sqrt{\kappa}r\right\}\left[\left(\fint_{B_r(o)}|h|^{\widetilde{p}}\right)^{\frac{1}{\widetilde{p}}}+r\left(\fint_{B_r(o)}|\nabla h|^{\widetilde{p}}\right)^{\frac{1}{\widetilde{p}}}\right].
\end{align*}
Since $x\in B_{\frac{r}{2}}(o)$, we finish the proof of Theorem \ref{theorem2.3}.
\end{proof}

\subsection{Weak Harnack inequalities}
\begin{definition}\label{def2.1}
We say that $V\in C^1(\Omega)\cap W^{1,p}_{loc}(\Omega)$ is a weak $p$-superharmonic function, if for all $0\le\phi\in C_{c}^\infty(\Omega)$ we have
\begin{align*}
\int_{\Omega}|\nabla V|^{p-2}\left\langle\nabla V,\nabla\phi\right\rangle\ge0.
\end{align*}
\end{definition}

We have the following weak Harnack inequalities for weak $p$-superharmonic functions.
\begin{theorem}\label{newtheorem2.2}
    Let $(M,g)$ be an $n$-dim $(n\ge2)$ complete manifold. Denote
    \begin{align*}
    \widetilde{\chi}=
\begin{cases}
\frac{n}{n-p},&1<p<n,\\[3mm]
\frac{\widetilde{n}}{\widetilde{n}-p},&p\ge n,
\end{cases}
\end{align*}
where $\widetilde{n}>p$ is any positive number. Assume
$$\mathrm{Ric}\ge-(n-1)\kappa~(\kappa\ge0),\quad p>1$$
and let
$$B_{16r}(x_0)\subset M,\quad\sqrt{\kappa}r\le1.$$
Suppose $V\ge0$ is a weak $p$-superharmonic function in $B_{16r}(x_0)$. Then for any
\begin{align*}
l\in\left(0,~\widetilde{\chi}(p-1)\right),
\end{align*}
we have
\begin{align}\label{new2.1}
\left(\fint_{B_{\frac{3}{2}r}(x_0)} V^{l}\right)^{\frac{1}{l}}\le \mathcal{C}_1\mathop{\mathrm{essinf}}_{B_{r}(x_0)}V,
\end{align}
where $\mathcal{C}_1$ is a positive constant and just depends on $n,\,p,\,l,\,\widetilde{n}$.
\end{theorem}

\begin{proof} We follow the approach in \cite{HSW}.
Set
\begin{align*}
V_\varepsilon=V+\varepsilon,\quad(\varepsilon>0)
\end{align*}
then $V_\varepsilon$ is also a weak $p$-superharmonic function. Let $\Omega_0=B_{16r}(x_0)$, $0\le\eta\in C_0^\infty(\Omega_0)$ and $\alpha>0$, then we can choose
\begin{align*}
V_\varepsilon^{-\alpha}\eta^p
\end{align*}
as a test function. Using Definition \ref{def2.1}, we obtain the following integral inequality
\begin{align*}
\int_{\Omega_0}|\nabla V_\varepsilon|^{p-2}\left\langle\nabla V_\varepsilon,\nabla( V_\varepsilon^{-\alpha}\eta^p)\right\rangle\ge0.
\end{align*}
Direct computation shows that
\begin{align}\label{new2.2}
\int_{\Omega_0} V^{-\alpha-1}_\varepsilon|\nabla V|^p\eta^p\le\frac{p}{\alpha}\int_{\Omega_0}V^{-\alpha}_\varepsilon|\nabla V|^{p-2}\langle\nabla V,\nabla\eta\rangle\eta^{p-1}.
\end{align}
By absolute inequality, we have
\begin{align}\label{new2.3}
\int_{\Omega_0}V^{-\alpha}_\varepsilon|\nabla V|^{p-2}\langle\nabla V,\nabla\eta\rangle\eta^{p-1}\le\int_{\Omega_0}V^{-\alpha}_\varepsilon|\nabla V|^{p-1}|\nabla\eta|\eta^{p-1}.
\end{align}
Upon inserting \eqref{new2.3} into \eqref{new2.2}, we obtain
\begin{align}\label{new2.4}
\int_{\Omega_0} V^{-\alpha-1}_\varepsilon|\nabla V|^p\eta^p\le\frac{p}{\alpha}\int_{\Omega_0}V^{-\alpha}_\varepsilon|\nabla V|^{p-1} |\nabla\eta|\eta^{p-1}.
\end{align}
By Young's inequality, we have
\begin{align*}
\frac{p}{\alpha}\int_{\Omega_0}V^{-\alpha}_\varepsilon|\nabla V|^{p-1}|\nabla\eta|\eta^{p-1}\le\frac{p-1}{p}\int_{\Omega_0} V^{-\alpha-1}_\varepsilon|\nabla V|^p\eta^p+\frac{1}{p}\left(\frac{p}{\alpha}\right)^p\int_{\Omega_0}V_{\varepsilon}^{p-1-\alpha}|\nabla\eta|^p.
\end{align*}
Substituting the above inequality into \eqref{new2.4} and combining like terms, we arrive at
\begin{align}\label{new2.6}
\int_{\Omega_0} V^{-\alpha-1}_\varepsilon|\nabla V|^p\eta^p\le\left(\frac{p}{\alpha}\right)^p\int_{\Omega_0}V_{\varepsilon}^{p-1-\alpha}|\nabla\eta|^p.
\end{align}

Next we need to consider the following three cases: {\bf Case 1.} $\alpha=p-1$; {\bf Case 2.} $\alpha>p-1$; {\bf Case 3.} $0<\alpha<p-1$.
\medskip

{\bf Case 1:} By \eqref{new2.6} and letting $h=\log V_\varepsilon$, we have
\begin{align}\label{new2.7}
\int_{\Omega_0} |\nabla h|^p\eta^p\le\left(\frac{p}{p-1}\right)^p\int_{\Omega_0}|\nabla\eta|^p.
\end{align}
Choose $D=B_s(y)\subset B_{4r}(x_0)$ and let $2D=B_{2s}(y)$. By H\"older's inequality, we have
\begin{align}\label{new2.8}
\fint_D|h-h_D|\le\left(\fint_D|h-h_D|^p\right)^{\frac{1}{p}}.
\end{align}
By Poincar\'e's inequality, we obtain
\begin{align}\label{new2.9}
\fint_D|h-h_D|^p\le \Hat{C}_1(n,p)s^p\fint_D|\nabla h|^p
\end{align}
Let
\begin{align*}
\begin{cases}
\mathrm{supp}\eta\subset2D,\quad|\nabla \eta(x)|\leq \frac{C(n)}{s},\ & \forall x\in 2D,\\[3mm]
\eta(x)\equiv 1,\ & \forall x\in D,
\end{cases}
\end{align*}
then we have
\begin{align*}
\Hat{C}_1(n,p)s^p\fint_D|\nabla h|^p\le \Hat{C}_1(n,p)s^p\frac{|2D|}{|D|}\fint_{2D}|\nabla h|^p\eta^p.
\end{align*}
By Bishop-Gromov comparison theorem, $s\le4r$ and $\sqrt{\kappa}r\le1$, we deduce
\begin{align*}
\frac{|2D|}{|D|}\le \Hat{C}_2(n).
\end{align*}
Hence, we have
\begin{align}\label{new2.10}
\Hat{C}_1(n,p)s^p\fint_D|\nabla h|^p\le \Hat{C}_3(n,p)s^p\fint_{2D}|\nabla h|^p\eta^p.
\end{align}
Substituting \eqref{new2.7} into \eqref{new2.10} yields
\begin{align}\label{new2.11}
\Hat{C}_1(n,p)s^p\fint_D|\nabla h|^p\le& \Hat{C}_3(n,p)s^p\left(\frac{p}{p-1}\right)^p\fint_{2D}|\nabla\eta|^p\nonumber\\
\le&\Hat{C}_3(n,p)s^p\left(\frac{p}{p-1}\right)^p\left(\frac{C}{s}\right)^p.
\end{align}
By \eqref{new2.8}, \eqref{new2.9} and \eqref{new2.11}, we have
\begin{align*}
\fint_D|h-h_D|\le \Hat{C}_4(n,p).
\end{align*}
Therefore, we have
\begin{align*}
\|h\|_{BMO\left(B_{4r}(x_0)\right)}\le \Hat{C}_4(n,p).
\end{align*}
By John-Nirenberg inequality [\cite{BM}, Theorem 9.1], we know that there exists $\beta_0=\beta_0(n,p)\in(0,~1)$ such that the following integral inequality holds true
\begin{align*}
\fint_{B_{2r}(x_0)}\exp \left\{\beta_0\left|h-h_{B_{2r}(x_0)}\right|\right\}\le \Hat{C}_5(n,p).
\end{align*}
Hence, we have
\begin{align*}
&\left(\fint_{B_{2r}(x_0)} V_\varepsilon^{\beta_0}\right)^\frac{1}{\beta_0}\left(\fint_{B_{2r}(x_0)} V_\varepsilon^{-\beta_0}\right)^\frac{1}{\beta_0}\nonumber\\
=& \left(\fint_{B_{2r}(x_0)}\exp \left\{\beta_0\left(h-h_{B_{2r}(x_0)}\right)\right\}\right)^{\frac{1}{\beta_0}}\left(\fint_{B_{2r}(x_0)}\exp \left\{\beta_0\left(h_{B_{2r}(x_0)}-h\right)\right\}\right)^{\frac{1}{\beta_0}}\nonumber\\
\le&\left(\fint_{B_{2r}(x_0)}\exp \left\{\beta_0\left|h-h_{B_{2r}(x_0)}\right|\right\}\right)^{\frac{2}{\beta_0}}\nonumber\\
\le&\Hat{C}_6(n,p).
\end{align*}
Combining above, we have
\begin{align}\label{new2.12}
\left(\fint_{B_{2r}(x_0)} V_\varepsilon^{\beta_0}\right)^\frac{1}{\beta_0}\left(\fint_{B_{2r}(x_0)} V_\varepsilon^{-\beta_0}\right)^\frac{1}{\beta_0}\le \Hat{C}_6,
\end{align}
where $\beta_0=\beta_0(n,p)\in(0,1)$ and $\Hat{C}_6=\Hat{C}_6(n,p)>0$.
\medskip

{\bf Case 2:} By \eqref{new2.6} and letting $\alpha=p-1+\widetilde{\beta}$, we obtain
\begin{align*}
\int_{\Omega_0} V^{-\widetilde{\beta}-p}_\varepsilon|\nabla V|^p\eta^p\le\left(\frac{p}{p-1+\widetilde{\beta}}\right)^p\int_{\Omega_0}V_{\varepsilon}^{-\widetilde{\beta}}|\nabla\eta|^p.
\end{align*}
Since
\begin{align*}
\int_{\Omega_0} V^{-\widetilde{\beta}-p}_\varepsilon|\nabla V|^p\eta^p=\left(\frac{p}{\widetilde{\beta}}\right)^p\int_{\Omega_0}\left|\nabla\left(V_\varepsilon^{-\frac{\widetilde{\beta}}{p}}\eta\right)-V_\varepsilon^{-\frac{\widetilde{\beta}}{p}}\nabla\eta\right|^p,
\end{align*}
we have
\begin{align}\label{new2.13}
\int_{\Omega_0}\left|\nabla\left(V_\varepsilon^{-\frac{\widetilde{\beta}}{p}}\eta\right)-V_\varepsilon^{-\frac{\widetilde{\beta}}{p}}\nabla\eta\right|^p\le&\left(\frac{\widetilde{\beta}}{p-1+\widetilde{\beta}}\right)^p\int_{\Omega_0}V_{\varepsilon}^{-\widetilde{\beta}}|\nabla\eta|^p\nonumber\\
\le& \Hat{C}_7(p)\int_{\Omega_0}V_{\varepsilon}^{-\widetilde{\beta}}|\nabla\eta|^p.
\end{align}
It is easy to see that
    \begin{align*}
        \int_{\Omega_0}\left|\nabla\left(V_\varepsilon^{-\frac{\widetilde{\beta}}{p}}\eta\right)-V_\varepsilon^{-\frac{\widetilde{\beta}}{p}}\nabla\eta\right|^p\ge\frac{1}{2^p}\int_{\Omega_0}\left|\nabla\left(V_\varepsilon^{-\frac{\widetilde{\beta}}{p}}\eta\right)\right|^p-\int_{\Omega_0}V_{\varepsilon}^{-\widetilde{\beta}}|\nabla\eta|^p.
    \end{align*}
Substituting the above inequality into \eqref{new2.13}, we obtain
    \begin{align}\label{new2.14}
        \int_{\Omega_0}\left|\nabla\left(V_\varepsilon^{-\frac{\widetilde{\beta}}{p}}\eta\right)\right|^p\le&2^p(\Hat{C}_7+1)\int_{\Omega_0}V_{\varepsilon}^{-\widetilde{\beta}}|\nabla\eta|^p.
    \end{align}
By Sobolev inequality, we have
    \begin{align*}
        \left[\fint_{B_{2r}(x_0)}\left(V_\varepsilon^{-\frac{\widetilde{\beta}}{p}}\eta\right)^{p\widetilde{\chi}}\right]^\frac{1}{\widetilde{\chi}}\le& \Hat{C}_8(n,p,\widetilde{n})\left[\fint_{B_{2r}(x_0)}V_\varepsilon^{-\widetilde{\beta}}\eta^p+r^p\fint_{B_{2r}(x_0)}\left|\nabla\left(V_\varepsilon^{-\frac{\widetilde{\beta}}{p}}\eta\right)\right|^p\nonumber\right]\\
        \le&\Hat{C}_9(n,p,\widetilde{n})\left[\fint_{B_{2r}(x_0)}V_\varepsilon^{-\widetilde{\beta}}\eta^p+r^p\fint_{B_{2r}(x_0)}V_{\varepsilon}^{-\widetilde{\beta}}|\nabla\eta|^p\nonumber\right]
    \end{align*}
    Let
    $$\Omega_{m}=B_{r_m}(x_0),\quad r_m=\frac{3}{2}r+\frac{r}{2^{m+1}},~m=0,1,2,\cdots$$
    and
    \begin{align*}
		\begin{cases}
		 \mathrm{supp}\eta_m\subset\Omega_{m},\quad|\nabla \eta_m(x)|\leq \frac{C(n)2^{m}}{r},\ & \forall x\in \Omega_m,\\[3mm]
		\eta_m(x)\equiv 1,\ & \forall x\in \Omega_{m+1},
		\end{cases}
		\end{align*}
        we have
         \begin{align*}
        \left(\frac{|\Omega_{m+1}|}{|B_{2r}(x_0)|}\fint_{\Omega_{m+1}}V_\varepsilon^{-\widetilde{\beta}\widetilde{\chi}}\right)^\frac{1}{\widetilde{\chi}}
        \le&\Hat{C}_{10}(n,p,\widetilde{n})2^{mp}\frac{|\Omega_m|}{|B_{2r}(x_0)|}\fint_{\Omega_m}V_{\varepsilon}^{-\widetilde{\beta}}.
    \end{align*}
     By Bishop-Gromov comparison theorem and $\sqrt{\kappa}r\le1$, we can know that
     \begin{align*}
         1\le\frac{|B_{2r}(x_0)|}{|\Omega_j|}\le\frac{|B_{2r}(x_0)|}{|B_{\frac{3}{2}r}(x_0)|}\le \Hat{C}_{11}(n).
     \end{align*}
Hence, we obtain
\begin{align*}
\left(\fint_{\Omega_{m+1}}V_\varepsilon^{-\widetilde{\beta}\widetilde{\chi}}\right)^\frac{1}{\widetilde{\chi}}
\le&\Hat{C}_{12}(n,p,\widetilde{n})2^{mp}\fint_{\Omega_m}V_{\varepsilon}^{-\widetilde{\beta}}.
\end{align*}
Letting
$$\beta_m=\beta_0\widetilde{\chi}^{m}\quad and \quad \widetilde{\beta}=\beta_m,$$
we obtain
\begin{align*}
\left(\fint_{\Omega_{m+1}}V_\varepsilon^{-\beta_{m+1}}\right)^\frac{1}{\beta_{m+1}}
\le&\left(\Hat{C}_{12}2^{mp}\right)^{\frac{1}{\beta_m}}\left(\fint_{\Omega_m}V_{\varepsilon}^{-\beta_m}\right)^{\frac{1}{\beta_m}}.
\end{align*}
Notice that
\begin{align*}
\sum_{m=0}^\infty \frac{m}{\beta_m}<+\infty,
\end{align*}
we have
\begin{align*}
\mathop{\sup}_{B_{\frac{3}{2}r}(x_0)}\left(V_\varepsilon^{-1}\right)\le \Hat{C}_{13}(n,p,\widetilde{n})\left(\fint_{B_{2r}(x_0)} V_\varepsilon^{-\beta_0}\right)^\frac{1}{\beta_0}.
\end{align*}
Therefore, we obtain
\begin{align}\label{new2.15}
\left(\fint_{B_{2r}(x_0)} V_\varepsilon^{-\beta_0}\right)^{-\frac{1}{\beta_0}}\le \Hat{C}_{13}(n,p,\widetilde{n})\mathop{\inf}_{B_{\frac{3}{2}r}(x_0)}V_\varepsilon.
\end{align}
Combining \eqref{new2.12} and \eqref{new2.15}, we arrive at
\begin{align}\label{new2.16}
\left(\fint_{B_{2r}(x_0)} V_\varepsilon^{\beta_0}\right)^{\frac{1}{\beta_0}}\le \Hat{C}_6(n,p)\Hat{C}_{13}(n,p,\widetilde{n})\mathop{\inf}_{B_{\frac{3}{2}r}(x_0)}V_\varepsilon.
\end{align}
\medskip

{\bf Case 3:} By H\"older's inequality and \eqref{new2.16}, we can know that for any $l\in(0,~\beta_0]$, the following estimate holds true
\begin{align*}
\left(\fint_{B_{2r}(x_0)} V_\varepsilon^{l}\right)^{\frac{1}{l}}\le \Hat{C}_6(n,p)\Hat{C}_{13}(n,p,\widetilde{n})\mathop{\inf}_{B_{\frac{3}{2}r}(x_0)}V_\varepsilon.
\end{align*}
For these $l$ the desired bound follows by volume comparison. For $0<\alpha_0<p-1$, by \eqref{new2.6} and letting $\alpha=p-1-\alpha_0$, we obtain
\begin{align*}
\int_{\Omega_0} V^{\alpha_0-p}_\varepsilon|\nabla V|^p\eta^p\le\left(\frac{p}{p-1-\alpha_0}\right)^p\int_{\Omega_0}V_{\varepsilon}^{\alpha_0}|\nabla\eta|^p.
\end{align*}
Similar to the proof of \eqref{new2.14}, we have
\begin{align*}
\int_{\Omega_0}\left|\nabla\left(V_\varepsilon^{\frac{\alpha_0}{p}}\eta\right)\right|^p\le&\Hat{C}_{14}(n,p)\left(\frac{p-1}{p-1-\alpha_0}\right)^p\int_{\Omega_0}V_{\varepsilon}^{\alpha_0}|\nabla\eta|^p.
\end{align*}
By Sobolev inequality, we have
\begin{align*}
&\left[\fint_{B_{2r}(x_0)}\left(V_\varepsilon^{\frac{{\alpha_0}}{p}}\eta\right)^{p\widetilde{\chi}}\right]^\frac{1}{\widetilde{\chi}}\\
\le& \Hat{C}_{8}(n,p,\widetilde{n})\left[\fint_{B_{2r}(x_0)}V_\varepsilon^{{\alpha}_0}\eta^p+r^p\fint_{B_{2r}(x_0)}
\left|\nabla\left(V_\varepsilon^{\frac{{\alpha}_0}{p}}\eta\right)\right|^p\nonumber\right]\\
\le&\Hat{C}_{15}(n,p,\widetilde{n})\left[\fint_{B_{2r}(x_0)}V_\varepsilon^{\alpha_0}\eta^p+r^p\left(\frac{p-1}{p-1-\alpha_0}\right)^p
\fint_{B_{2r}(x_0)}V_{\varepsilon}^{\alpha_0}|\nabla\eta|^p\right].
\end{align*}
For any $l\in(\beta_0,~\widetilde{\chi}(p-1))$, we can find $k\in \mathbb{N}$ such that
$$\beta_0\widetilde{\chi}^k<l\quad and\quad \beta_0\widetilde{\chi}^{k+1}\ge l.$$
Let
$$\widetilde\Omega_{m}=B_{\widetilde{r}_m}(x_0),\quad \widetilde{r}_m=2r-\frac{m}{2(k+1)}r,~m=0,1,2,\cdots,k+1$$
and
\begin{align*}
\begin{cases}
\mathrm{supp}\widetilde{\eta}_m\subset\widetilde{\Omega}_{m},\quad|\nabla \widetilde{\eta}_m(x)|\leq \frac{C(n)(k+1)}{r},\ & \forall x\in \widetilde{\Omega}_m,\\[3mm]
\widetilde{\eta}_m(x)\equiv 1,\ & \forall x\in \widetilde{\Omega}_{m+1},
\end{cases}
\end{align*}
we have
\begin{align*}
\left(\frac{|\widetilde{\Omega}_{m+1}|}{|B_{2r}(x_0)|}\fint_{\widetilde{\Omega}_{m+1}}
V_\varepsilon^{\alpha_0\widetilde{\chi}}\right)^\frac{1}{\widetilde{\chi}}
\le&\Hat{C}_{16}(n,p,\widetilde{n})(k+1)^p\left(\frac{p-1}{p-1-\alpha_0}\right)^p\frac{|\widetilde{\Omega}_{m}|}{|B_{2r}(x_0)|}
\fint_{\widetilde{\Omega}_m}V_{\varepsilon}^{\alpha_0}.
\end{align*}
By Bishop-Gromov comparison theorem and $\sqrt{\kappa}r\le1$, we can know that
\begin{align*}
1\le\frac{|B_{2r}(x_0)|}{|\widetilde{\Omega}_j|}\le\frac{|B_{2r}(x_0)|}{|B_{\frac{3}{2}r}(x_0)|}\le \Hat{C}_{11}(n).
\end{align*}
Hence, we obtain
\begin{align}\label{new2.17}
\left(\fint_{\widetilde{\Omega}_{m+1}}V_\varepsilon^{\alpha_0\widetilde{\chi}}\right)^\frac{1}{\widetilde{\chi}}
\le&\Hat{C}_{17}(n,p,\widetilde{n})(k+1)^p\left(\frac{p-1}{p-1-\alpha_0}\right)^p\fint_{\widetilde{\Omega}_m}V_{\varepsilon}^{\alpha_0}.
\end{align}

\noindent{\bf Case 3.1.} $k\ge1$

Let
$$\alpha_0=\beta_0\widetilde{\chi}^m,\quad m=0,1,2,\cdots,k-1,$$
we have
\begin{align}\label{new2.18}
\left(\fint_{\widetilde{\Omega}_{m+1}}V_\varepsilon^{\beta_0\widetilde{\chi}^{m+1}}\right)^\frac{1}{\beta_0\widetilde{\chi}^{m+1}}
\le&\left[\Hat{C}_{17}(n,p,\widetilde{n})\left(\frac{(p-1)(k+1)}{p-1-\beta_0\widetilde{\chi}^m}\right)^p\right]^{\frac{1}{\beta_0\widetilde{\chi}^m}}\left(\fint_{\widetilde{\Omega}_m}V_{\varepsilon}^{\beta_0\widetilde{\chi}^m}\right)^{\frac{1}{\beta_0\widetilde{\chi}^m}}.
\end{align}
Since $l\in(\beta_0,~\widetilde{\chi}(p-1))$, we have
$$\frac{l}{\widetilde{\chi}}<p-1.$$
By \eqref{new2.17}, we obtain
\begin{align*}
\left(\fint_{\widetilde{\Omega}_{k+1}}V_\varepsilon^{l}\right)^\frac{1}{\widetilde{\chi}}
\le&\Hat{C}_{17}(n,p,\widetilde{n})\left(\frac{(p-1)(k+1)}{p-1-\frac{l}{\widetilde{\chi}}}\right)^p\fint_{\widetilde{\Omega}_k}V_{\varepsilon}^{\frac{l}{\widetilde{\chi}}}.
\end{align*}
By H\"older's inequality, we have
\begin{align}\label{new2.19}
\left(\fint_{\widetilde{\Omega}_{k+1}}V_\varepsilon^{l}\right)^\frac{1}{l}
\le&\left[\Hat{C}_{17}(n,p,\widetilde{n})\left(\frac{(p-1)(k+1)}{p-1-\frac{l}{\widetilde{\chi}}}\right)^p\right]^{\frac{\widetilde{\chi}}{l}}\left(\fint_{\widetilde{\Omega}_k}V_{\varepsilon}^{\frac{l}{\widetilde{\chi}}}\right)^{\frac{\widetilde{\chi}}{l}}\nonumber\\
\le&\left[\Hat{C}_{17}(n,p,\widetilde{n})\left(\frac{(p-1)(k+1)}{p-1-\frac{l}{\widetilde{\chi}}}\right)^p\right]^{\frac{\widetilde{\chi}}{l}}\left(\fint_{\widetilde{\Omega}_{k}}V_\varepsilon^{\beta_0\widetilde{\chi}^{k}}\right)^\frac{1}{\beta_0\widetilde{\chi}^{k}}.
\end{align}
By \eqref{new2.18} and \eqref{new2.19}, we have
\begin{align}\label{new2.20}
\left(\fint_{B_{\frac{3}{2}r}(x_0)} V_\varepsilon^{l}\right)^{\frac{1}{l}}\le \Hat{C}_{18}(n,p,l,\widetilde{n})\left(\fint_{B_{2r}(x_0)} V_\varepsilon^{\beta_0}\right)^{\frac{1}{\beta_0}}.
\end{align}
By \eqref{new2.16} and \eqref{new2.20}, we have
\begin{align*}
\left(\fint_{B_{\frac{3}{2}r}(x_0)} V_\varepsilon^{l}\right)^{\frac{1}{l}}\le \Hat{C}_{19}(n,p,l,\widetilde{n})\mathop{\inf}_{B_{\frac{3}{2}r}(x_0)}V_\varepsilon.
\end{align*}

\noindent{\bf Case 3.2.} $k=0$

By \eqref{new2.17} and letting $\alpha_0=\frac{l}{\widetilde{\chi}}$, we obtain
\begin{align}\label{new2.21}
\left(\fint_{B_{\frac{3}{2}r}(x_0)} V_\varepsilon^{l}\right)^{\frac{1}{l}}\le \Hat{C}_{20}(n,p,l,\widetilde{n})\left(\fint_{B_{2r}(x_0)} V_\varepsilon^{\frac{l}{\widetilde{\chi}}}\right)^{\frac{\widetilde{\chi}}{l}}.
\end{align}
Since $k=0$, we have $\frac{l}{\widetilde{\chi}}\le\beta_0$. Therefore, by H\"older's inequality, we have
\begin{align*}
\left(\fint_{B_{\frac{3}{2}r}(x_0)} V_\varepsilon^{l}\right)^{\frac{1}{l}}\le \Hat{C}_{20}(n,p,l,\widetilde{n})\left(\fint_{B_{2r}(x_0)} V_\varepsilon^{\frac{l}{\widetilde{\chi}}}\right)^{\frac{\widetilde{\chi}}{l}}\le \Hat{C}_{20}(n,p,l,\widetilde{n})\left(\fint_{B_{2r}(x_0)} V_\varepsilon^{\beta_0}\right)^{\frac{1}{\beta_0}}.
\end{align*}
By \eqref{new2.16}, we have
\begin{align*}
\left(\fint_{B_{\frac{3}{2}r}(x_0)} V_\varepsilon^{l}\right)^{\frac{1}{l}}\le \Hat{C}_{21}(n,p,l,\widetilde{n})\mathop{\inf}_{B_{\frac{3}{2}r}(x_0)}V_\varepsilon.
\end{align*}
Combining above, we can know that for any $l\in(0,~\widetilde{\chi}(p-1))$, we have the following estimate
\begin{align*}
\left(\fint_{B_{\frac{3}{2}r}(x_0)} V_\varepsilon^{l}\right)^{\frac{1}{l}}\le \mathcal{C}_1(n,p,l,\widetilde{n})\mathop{\inf}_{B_{r}(x_0)}V_\varepsilon.
\end{align*}
Letting $\epsilon\longrightarrow0_+$, we complete the proof of Theorem \ref{newtheorem2.2}.

\end{proof}

\subsection{\texorpdfstring{$L^\infty$-estimates}{L infty estimate}}\
	
Here we derive a general $L^\infty$-estimates from an integral inequality.
\begin{theorem}\label{theorem2.6}
Let $(M,g)$ be an $n$-dim $(n\ge2)$ complete manifold with $\mathrm{Ric}\ge-(n-1)\kappa$ $(\kappa\ge0)$.
Suppose $A_1>0$, $B_1\ge0$, $B_2\ge0$, $s_1>0$, $\lambda_1\in\mathbb{R}$, $\mu_1\ge\max\left\{1,~1-\lambda_1\right\}$,
$0<l_0<1$,  $J\in W^{1,2}\big(B_R(x_0)\big)\cap L^\infty_{loc}\big(B_R(x_0)\big)$ and  $J\ge0$. If the following integral inequality
\begin{align}\label{00.1}
&t\int_{B_R(x_0)} J^{t+\lambda_1-1}|\nabla J|^2\eta^2+A_1\int_{B_R(x_0)} J^{t+\lambda_1+s_1+1}\eta^2\nonumber\\
\le& B_1\int_{B_R(x_0)} J^{t+\lambda_1+1}\eta^2+\frac{B_2}{t}\int_{B_R(x_0)} J^{t+\lambda_1+1}|\nabla\eta|^2
\end{align}
holds true for any nonnegative $\eta\in C_c^\infty\big(B_R(x_0)\big)$ and $t>\mu_1$, then, for any given $\mathcal{C}_3>\mu_1$ there exists $\mathcal{C}_2=\mathcal{C}_2(n)>0$ and positive constant $\mathcal{C}_4$, depending on $\mathcal{C}_3$, $n$, $\lambda_1$, $s_1$ and $l_0$, such that the following $L^{\infty}$-estimate holds true
\begin{align*} \mathop{\sup}\limits_{B_{l_0R}(x_0)}J\le\mathcal{C}_4(1+B_2)^{\frac{n+1}{2(\mathcal{C}_3+\lambda_1+1)}
+\frac{1}{s_1}}\exp\left\{\frac{\mathcal{C}_2(1+\sqrt{\kappa}R)}{2[\mathcal{C}_3(1+B_1R^2)+\lambda_1+1]}{}\right\}\left(\frac{1+B_1R^2}{A_1R^2}\right)^{\frac{1}{s_1}}.
\end{align*}
\end{theorem}

\begin{remark}
When $M=\mathbb{R}^n$ is equipped with the standard Euclidean metric, Theorem \ref{theorem2.6} reduces to the Euclidean version, i.e., Theorem 2.1 of \cite{WWWZ} (also see \cite{Z}). The proof goes almost the same as that of the Euclidean counterpart in \cite{WWWZ}, except for we need to make the two-step argument of Theorem 2.1 of \cite{WWWZ} adapt to the Riemannian setting.
\end{remark}

\subsubsection{\texorpdfstring{$L^\theta$}{L theta}-bound of J in a ball with radius \texorpdfstring{$\frac{l_0+1}{2}R$}{\frac{l_0+1}{2}R}.}

\begin{lemma}\label{lemma01.1}
Let $n\geq 2$ and
\begin{align*}
{\overline{n}}=
\begin{cases}
n,&n>2,\\[3mm]
3,&n=2.
\end{cases}
\end{align*}
Assume that \eqref{00.1} in Theorem \ref{theorem2.6} holds and that the associated coefficients and functions satisfy the assumptions given there. If
\begin{align}\label{01.1}
\mathcal{C}_3(1+B_1R^2)\le t_0\le (\mathcal{C}_3+1)(1+B_1R^2),
\end{align}
then there exists $\mathcal{C}_5=\mathcal{C}_5(n)>0$ and a positive constant $\mathcal{C}_6$, depending on $\mathcal{C}_3,\,n, \lambda_1, s_1$ and $l_0$, such that the following $L^\theta$-estimate holds:
\begin{align*}
\left\|J\right\|_{L^\theta\left(B_{\frac{l_0+1}{2}R}\left(x_0\right)\right)}\le \mathcal{C}_6\exp\left\{\frac{\mathcal{C}_5(1+\sqrt{\kappa}R)}{\mathcal{C}_3(1+B_1R^2)
+\lambda_1+1}\right\}V^{\frac{1}{\theta}}\left(1+B_2\right)^{\frac{1}{\mathcal{C}_3+\lambda_1+1}
+\frac{1}{s_1}}\left(\frac{1+B_1R^2}{A_1R^2}\right)^\frac{1}{s_1},
\end{align*}
where $\theta=\frac{\overline{n}}{\overline{n}-2}(t_0+\lambda_1+1)$ and $V$ is the volume of $B_R(x_0)$.
\end{lemma}

\begin{proof}
By direct computation, we have that
\begin{align}\label{01.3}
\left|\nabla\left(J^{\frac{t+\lambda_1+1}{2}}\eta\right)\right|^2\le\frac{(t+\lambda_1+1)^2}{2}J^{t+\lambda_1-1}|\nabla J|^2\eta^2+2J^{t+\lambda_1+1}|\nabla\eta|^2.
\end{align}
Substituting \eqref{01.3} into \eqref{00.1}, we obtain
\begin{align}\label{01.4}
&\frac{2t}{(t+\lambda_1+1)^2}\int_{B_R(x_0)}\left|\nabla\left(J^{\frac{t+\lambda_1+1}{2}}\eta\right)\right|^2+A_1\int_{B_R(x_0)} J^{t+\lambda_1+s_1+1}\eta^2\nonumber\\
\le&B_1\int_{B_R(x_0)} J^{t+\lambda_1+1}\eta^2+\left(\frac{B_2}{t}+\frac{4t}{(t+\lambda_1+1)^2}\right)\int_{B_R(x_0)} J^{t+\lambda_1+1}|\nabla\eta|^2.
\end{align}

On the other hand, we note that Saloff-Coste's Sobolev inequality implies
\begin{align*}
&\exp\left\{-\mathcal{C}_5(n)(1+\sqrt{\kappa}R)\right\}V^\frac{2}{\overline{n}}R^{-2}
\left\|J^{\frac{t+\lambda_1+1}{2}}\eta\right\|^2_{L^\frac{2\overline{n}}{\overline{n}-2}(B_R(x_0))}\nonumber\\
\le&\int_{B_R(x_0)}\left|\nabla\left(J^{\frac{t+\lambda_1+1}{2}}\eta\right)\right|^2
+R^{-2}\int_{B_R(x_0)}{J^{t+\lambda_1+1}\eta^2}.
\end{align*}
Then back to \eqref{01.4}, and dividing both sides  by $\frac{2t}{(t+\lambda_1+1)^2}$, we obtain
\begin{align}\label{2.25}
&\exp\left\{-\mathcal{C}_5(1+\sqrt{\kappa}R)\right\}V^\frac{2}{\overline{n}}R^{-2}\left\|J^{\frac{t+\lambda_1+1}{2}}\eta\right\|^2_{L^\frac{2\overline{n}}{\overline{n}-2}(B_R(x_0))}+\frac{(t+\lambda_1+1)^2}{2t}A_1\int_{B_R(x_0)} J^{t+\lambda_1+s_1+1}\eta^2\nonumber\\
\le&\left(\frac{(t+\lambda_1+1)^2}{2t}B_1+\frac{1}{R^2}\right)\int_{B_R(x_0)}{J^{t+\lambda_1+1}\eta^2}+\left(\frac{(t+\lambda_1+1)^2}{2t^2}B_2+2\right)\int_{B_R(x_0)} J^{t+\lambda_1+1}|\nabla\eta|^2.
\end{align}
Let
\begin{align*}
\gamma_1=\mathop{\inf}\limits_{t\ge\max\{1,1-\lambda_1\}}\frac{(t+\lambda_1+1)^2}{2t^2}\quad and\quad \gamma_2=\mathop{\sup}\limits_{t\ge\max\{1,1-\lambda_1\}}\frac{(t+\lambda_1+1)^2}{2t^2},
\end{align*}
then it follows from \eqref{2.25} that
\begin{align}\label{2.26}
&\exp\left\{-\mathcal{C}_5(1+\sqrt{\kappa}R)\right\}V^\frac{2}{\overline{n}}R^{-2}\left\|J^{\frac{t+\lambda_1+1}{2}}\eta\right\|^2_{L^\frac{2\overline{n}}{\overline{n}-2}(B_R(x_0))}+{\gamma_1}{t}A_1\int_{B_R(x_0)} J^{t+\lambda_1+s_1+1}\eta^2\nonumber\\
\le&\left(\gamma_2tB_1+\frac{1}{R^2}\right)\int_{B_R(x_0)}{J^{t+\lambda_1+1}\eta^2}+\left(\gamma_2B_2+2\right)\int_{B_R(x_0)} J^{t+\lambda_1+1}|\nabla\eta|^2.
\end{align}
Now, to deal with the first term on the right hand of \eqref{2.26}, we divide ${B_R(x_0)}$ into two sets
\begin{align*}
\Omega_1=\left\{x\in{B_R(x_0)}:~J\ge\left(\frac{2B_1\gamma_2+2R^{-2}t^{-1}}{A_1\gamma_1}\right)^\frac{1}{s_1}\right\}\quad and\quad \Omega_2={B_R(x_0)}\setminus \Omega_1,
\end{align*}
then we have
\begin{align}\label{2.27}
\left(\gamma_2tB_1+\frac{1}{R^2}\right)\int_{\Omega_1}{J^{t+\lambda_1+1}\eta^2}\le\frac{A_1\gamma_1t}{2}
\int_{B_R(x_0)} J^{t+\lambda_1+s_1+1}\eta^2,
\end{align}
and
\begin{align}\label{2.28}
\left(\gamma_2tB_1+\frac{1}{R^2}\right)\int_{{\Omega}_2} J^{t+\lambda_1+1}\eta^2\le \left(\gamma_2tB_1+\frac{1}{R^2}\right)\left(\frac{2B_1\gamma_2+2R^{-2}t^{-1}}{A_1\gamma_1}\right)^\frac{t+\lambda_1+1}{s_1}V.
\end{align}
By \eqref{2.27} and \eqref{2.28}, we obtain
\begin{align}\label{2.29}
\left(\gamma_2tB_1+\frac{1}{R^2}\right)\int_{{B_R(x_0)}} J^{t+\lambda_1+1}\eta^2\le&\frac{A_1\gamma_1t}{2}\int_{B_R(x_0)} J^{t+\lambda_1+s_1+1}\eta^2\nonumber\\
&+\left(\gamma_2tB_1+\frac{1}{R^2}\right)\left(\frac{2B_1\gamma_2+2R^{-2}t^{-1}}{A_1\gamma_1}\right)^\frac{t+\lambda_1+1}{s_1}V.
\end{align}
Now, to deal with the last term of \eqref{2.26}, we choose $\widetilde\eta_1\in C_0^{\infty}(B_R(x_0))$ satisfying
\begin{align}\label{2.30}
\begin{cases}
0\leq \widetilde\eta_1(x)\leq 1, \ |\nabla \widetilde\eta_1(x)|\leq \frac{\Hat C(l_0)}{R},\ & \forall x\in B_R(x_0),\\[3mm]
\widetilde\eta_1(x)\equiv 1,\ & \forall x\in B_{\frac{l_0+1}{2}R}\left(x_0\right)
\end{cases}
\end{align}
and let
$$\eta=\widetilde\eta_1^{\frac{t+\lambda_1+s_1+1}{s_1}},$$
then we obtain
\begin{align*}
\left(\gamma_2B_2+2\right)\int_{B_R(x_0)} J^{t+\lambda_1+1}|\nabla\eta|^2=&\left(\gamma_2B_2+2\right)\left(\frac{t+\lambda_1+s_1+1}{s_1}\right)^2\int_{B_R(x_0)} J^{t+\lambda_1+1}\widetilde\eta_1^{\frac{2(t+\lambda_1+1)}{s_1}}|\nabla\widetilde\eta_1|^2\nonumber\\
\le&\frac{\left(\gamma_2B_2+2\right)\Hat C^2}{R^2}\left(\frac{t+\lambda_1+s_1+1}{s_1}\right)^2\int_{B_R(x_0)} J^{t+\lambda_1+1}\eta^{\frac{2(t+\lambda_1+1)}{t+\lambda_1+s_1+1}}.
\end{align*}
By H\"{o}lder inequality and Young inequality, we have
\begin{align}\label{2.31}
&\left(\gamma_2B_2+2\right)\int_{B_R(x_0)} J^{t+\lambda_1+1}|\nabla\eta|^2\nonumber\\
\le&\frac{\left(\gamma_2B_2+2\right)\Hat C^2}{R^2}\left(\frac{t+\lambda_1+s_1+1}{s_1}\right)^2\left(\int_{B_R(x_0)} J^{t+\lambda_1+s_1+1}\eta^2\right)^\frac{t+\lambda_1+1}{t+\lambda_1+s_1+1}V^{\frac{s_1}{t+\lambda_1+s_1+1}}\nonumber\\
\le&\frac{A_1\gamma_1t}{2}\int_{B_R(x_0)} J^{t+\lambda_1+s_1+1}\eta^2+\frac{s_1}{t+\lambda_1+s_1+1}\left(\frac{2(t+\lambda_1+1)}{A_1\gamma_1t(t+\lambda_1+s_1+1)}\right)^\frac{t+\lambda_1+1}{s_1}\nonumber\\
&\quad\quad\quad\quad\quad\quad\quad\quad\quad\quad\quad~\cdot\left[\frac{\left(\gamma_2B_2+2\right)\Hat C^2}{R^2}\left(\frac{t+\lambda_1+s_1+1}{s_1}\right)^2\right]^\frac{t+\lambda_1+s_1+1}{s_1}V.
\end{align}
Substituting \eqref{2.29} and \eqref{2.31} into \eqref{2.26}, we arrive at

\begin{align}\label{2.32}
&\exp\left\{-\mathcal{C}_5(1+\sqrt{\kappa}R)\right\}V^\frac{2-\overline{n}}{\overline{n}}\left\|J^{\frac{t+\lambda_1+1}{2}}
\eta\right\|^2_{L^\frac{2\overline{n}}{\overline{n}-2}(B_R(x_0))}\nonumber\\
\le&\left(\gamma_2tB_1R^2+1\right)\left(\frac{2B_1\gamma_2+2R^{-2}t^{-1}}{A_1\gamma_1}\right)^\frac{t+\lambda_1+1}{s_1}
+\frac{s_1}{t+\lambda_1+s_1+1}\left(\frac{2(t+\lambda_1+1)}{A_1\gamma_1t(t+\lambda_1+s_1+1)}\right)^\frac{t+\lambda_1+1}{s_1}\nonumber\\
&\quad\quad\quad\quad\quad\quad\quad\quad\quad\quad\quad\quad\quad\quad\quad\quad\quad\quad\quad~\cdot
\left[\frac{\left(\gamma_2B_2+2\right)\Hat C^2}{R^2}\left(\frac{t+\lambda_1+s_1+1}{s_1}\right)^2\right]^\frac{t+\lambda_1+s_1+1}{s_1}R^2.
\end{align}
Taking $\frac{1}{t+\lambda_1+1}$ power of the both sides of \eqref{2.32} and applying \eqref{2.30}, we have
\begin{align*}
&\exp\left\{-\frac{\mathcal{C}_5(1+\sqrt{\kappa}R)}{t+\lambda_1+1}\right\}V^{-\frac{1}{\widetilde\theta}}
\left\|J\right\|_{L^{\widetilde\theta}\left(B_{\frac{l_0+1}{2}R}\left(x_0\right)\right)}\nonumber\\
\le&\Bigg\{\left(\gamma_2tB_1R^2+1\right)\left(\frac{2B_1\gamma_2+2R^{-2}t^{-1}}
{A_1\gamma_1}\right)^\frac{t+\lambda_1+1}{s_1}+\frac{s_1}{t+\lambda_1+s_1+1}\left(\frac{2(t+\lambda_1+1)}
{A_1\gamma_1t(t+\lambda_1+s_1+1)}\right)^\frac{t+\lambda_1+1}{s_1}\nonumber\\
&\quad\quad\quad\quad\quad\quad\quad\quad\quad\quad\quad\quad\quad\quad\quad\quad\quad\quad\quad~\cdot
\left[\frac{\left(\gamma_2B_2+2\right)\Hat C^2}{R^2}\left(\frac{t+\lambda_1+s_1+1}{s_1}\right)^2\right]^\frac{t+\lambda_1+s_1+1}{s_1}R^2
\Bigg\}^{\frac{1}{t+\lambda_1+1}}\nonumber\\
=&\Bigg\{\left(B_1\gamma_2tR^2+1\right)^\frac{t+\lambda_1+s_1+1}{s_1}\left(\frac{2}{A_1\gamma_1tR^2}\right)^\frac{t+\lambda_1+1}{s_1}
+\frac{s_1}{t+\lambda_1+s_1+1}\left(\frac{2(t+\lambda_1+1)}{A_1\gamma_1t(t+\lambda_1+s_1+1)R^2}\right)^\frac{t+\lambda_1+1}{s_1}\nonumber\\
&\quad\quad\quad\quad\quad\quad\quad\quad\quad\quad\quad\quad\quad\quad\quad\quad\quad\quad\quad\cdot\left[{\left(\gamma_2B_2+2\right)\Hat C^2}\left(\frac{t+\lambda_1+s_1+1}{s_1}\right)^2\right]^\frac{t+\lambda_1+s_1+1}{s_1}\Bigg\}^{\frac{1}{t+\lambda_1+1}},
\end{align*}
where $\widetilde\theta=(t+\lambda_1+1)\frac{\overline{n}}{\overline{n}-2}$. Since
\begin{center}
$(a_1+a_2)^{b_0}\le2^{b_0}a_1^{b_0}+2^{b_0}a_2^{b_0}$ \quad($a_1,~a_2\ge0,~b_0>0$),
\end{center}
we obtain
\begin{align}\label{2.33}
&\exp\left\{-\frac{\mathcal{C}_5(1+\sqrt{\kappa}R)}{t+\lambda_1+1}\right\}V^{-\frac{1}{\widetilde\theta}}
\left\|J\right\|_{L^{\widetilde\theta}\left(B_{\frac{l_0+1}{2}R}\left(x_0\right)\right)}\nonumber\\
\le&2^{\frac{1}{t+\lambda_1+1}}\Bigg\{\left(B_1\gamma_2tR^2+1\right)^\frac{t+\lambda_1+s_1+1}{s_1(t+\lambda_1+1)}
\left(\frac{2}{A_1\gamma_1tR^2}\right)^\frac{1}{s_1}\nonumber\\
&+\left(\frac{s_1}{t+\lambda_1+s_1+1}\right)^\frac{1}{t+\lambda_1+1}
\left(\frac{2(t+\lambda_1+1)}{A_1\gamma_1t(t+\lambda_1+s_1+1)R^2}\right)^\frac{1}{s_1}\nonumber\\
&\cdot\left[{\left(\gamma_2B_2+2\right)\Hat C^2}\left(\frac{t+\lambda_1+s_1+1}{s_1}\right)^2\right]^\frac{t+\lambda_1+s_1+1}{s_1(t+\lambda_1+1)}\Bigg\}\nonumber\\
=:&I_1+I_2.
\end{align}
Next, we estimate $I_1$, where
\begin{align*}
I_1=&2^{\frac{1}{t+\lambda_1+1}}\left(B_1\gamma_2tR^2+1\right)^\frac{t+\lambda_1+s_1+1}{s_1(t+\lambda_1+1)}
\left(\frac{2}{A_1\gamma_1tR^2}\right)^\frac{1}{s_1}\nonumber\\
=&\left(2\gamma_2t\right)^\frac{1}{t+\lambda_1+1}\left(\frac{2\gamma_2}{\gamma_1}\right)^{\frac{1}{s_1}}\left(B_1R^2
+\frac{1}{\gamma_2t}\right)^\frac{1}{t+\lambda_1+1}\left(\frac{B_1R^2+{(\gamma_2t)^{-1}}}{A_1R^2}\right)^\frac{1}{s_1}\nonumber\\
\le&\left(4\gamma_2t\right)^\frac{1}{t+\lambda_1+1}\left(\frac{4\gamma_2}{\gamma_1}\right)^{\frac{1}{s_1}}\left(B_1R^2+1\right)^\frac{1}{t+\lambda_1+1}\left(\frac{B_1R^2+1}{A_1R^2}\right)^\frac{1}{s_1}
\end{align*}
Let
\begin{align*}
\gamma_3(\lambda_1,n,s_1)=\mathop{\sup}\limits_{t\ge\max\{1,1-\lambda_1\}}\left(4\gamma_2t\right)^\frac{1}{t+\lambda_1+1}
\left(\frac{4\gamma_2}{\gamma_1}\right)^{\frac{1}{s_1}},
\end{align*}
we obtain
\begin{align}\label{2.34}
I_1\le\gamma_3\left(1+B_1R^2\right)^\frac{1}{t+\lambda_1+1}\left(\frac{1+B_1R^2}{A_1R^2}\right)^\frac{1}{s_1}.
\end{align}
Then, we estimate $I_2$, where
\begin{align*}
I_2=&2^{\frac{1}{t+\lambda_1+1}}\left(\frac{s_1}{t+\lambda_1+s_1+1}\right)^\frac{1}{t+\lambda_1+1}
\left(\frac{2(t+\lambda_1+1)}{A_1\gamma_1t(t+\lambda_1+s_1+1)R^2}\right)^\frac{1}{s_1}\nonumber\\
&\cdot\left[{\left(\gamma_2B_2+2\right)\Hat C^2}\left(\frac{t+\lambda_1+s_1+1}{s_1}\right)^2\right]^\frac{t
+\lambda_1+s_1+1}{s_1(t+\lambda_1+1)}\nonumber\\
=&\left(\frac{2(t+\lambda_1+s_1+1)\Hat C^2}{s_1}\right)^\frac{1}{t+\lambda_1+1}\left(\frac{2(t+\lambda_1+1)\Hat C^2}{\gamma_1(t+\lambda_1+s_1+1)}\right)^\frac{1}{s_1}\\
&\cdot\left(\frac{t+\lambda_1+s_1+1}{s_1t}\right)^\frac{2}{s_1}\left(\gamma_2B_2+2\right)^{\frac{1}{t+\lambda_1+1}+\frac{1}{s_1}}
\left(\frac{t}{A_1R^2}\right)^\frac{1}{s_1}\\
\le&\left(\frac{2(t+\lambda_1+s_1+1)\Hat C^2}{s_1}\right)^\frac{1}{t+\lambda_1+1}\left(\frac{2(t+\lambda_1+1)\Hat C^2}{\gamma_1(t+\lambda_1+s_1+1)}\right)^\frac{1}{s_1}\\
&\cdot\left(\frac{t+\lambda_1+s_1+1}{s_1t}\right)^\frac{2}{s_1}(2+\gamma_2)^{\frac{1}{t+\lambda_1+1}+\frac{1}{s_1}}
\left(1+B_2\right)^{\frac{1}{t+\lambda_1+1}+\frac{1}{s_1}}\left(\frac{t}{A_1R^2}\right)^\frac{1}{s_1}.
\end{align*}
Let
\begin{align*}
\gamma_4(\lambda_1,n,s_1,l_0)=\mathop{\sup}\limits_{t\ge\max\{1,1-\lambda_1\}}\Bigg[&\left(\frac{2(t+\lambda_1+s_1+1)\Hat C^2}{s_1}\right)^\frac{1}{t+\lambda_1+1}(2+\gamma_2)^{\frac{1}{t+\lambda_1+1}+\frac{1}{s_1}}\\
&\cdot\left(\frac{2(t+\lambda_1+1)\Hat C^2}{\gamma_1(t+\lambda_1+s_1+1)}\right)^\frac{1}{s_1}
\left(\frac{t+\lambda_1+s_1+1}{s_1t}\right)^\frac{2}{s_1}\Bigg],
\end{align*}
we obtain
\begin{align}\label{2.35}
I_2\le\gamma_4\left(1+B_2\right)^{\frac{1}{t+\lambda_1+1}+\frac{1}{s_1}}\left(\frac{t}{A_1R^2}\right)^\frac{1}{s_1}.
\end{align}
Substituting \eqref{2.34} and \eqref{2.35} into \eqref{2.33} and letting $t=t_0$, we have
\begin{align*}
\left\|J\right\|_{L^{\theta}\left(B_{\frac{l_0+1}{2}R}\left(x_0\right)\right)}\le &\exp\left\{\frac{\mathcal{C}_5(1+\sqrt{\kappa}R)}{t_0+\lambda_1+1}\right\}V^{\frac{1}{\theta}}\\
&\cdot\left[\gamma_3\left(1+B_1R^2\right)^\frac{1}{t_0+\lambda_1+1}\left(\frac{1+B_1R^2}{A_1R^2}\right)^\frac{1}{s_1}
+\gamma_4\left(1+B_2\right)^{\frac{1}{t_0+\lambda_1+1}+\frac{1}{s_1}}\left(\frac{t_0}{A_1R^2}\right)^\frac{1}{s_1}\right].
\end{align*}
Noting \eqref{01.1} we obtain from the above that
\begin{align*}
\left\|J\right\|_{L^{\theta}\left(B_{\frac{l_0+1}{2}R}\left(x_0\right)\right)}\le &\exp\left\{\frac{\mathcal{C}_5(1+\sqrt{\kappa}R)}{\mathcal{C}_3(1+B_1R^2)+\lambda_1+1}\right\}V^{\frac{1}{\theta}}\\
&\cdot\left[\gamma_3\left(\frac{t_0}{\mathcal{C}_3}\right)^\frac{1}{t_0+\lambda_1+1}
\left(\frac{1+B_1R^2}{A_1R^2}\right)^\frac{1}{s_1}+\gamma_4\left(1+B_2\right)^{\frac{1}{\mathcal{C}_3+\lambda_1+1}+\frac{1}{s_1}}
\left(\frac{(1+\mathcal{C}_3)(1+B_1R^2)}{A_1R^2}\right)^\frac{1}{s_1}\right].
\end{align*}
Set
\begin{align*}
\mathcal{C}_6(n,\lambda_1,s_1,l_0,\mathcal{C}_3)=\mathop{\sup}\limits_{t\ge\max\{1,1-\lambda_1\}}\gamma_3
\left(\frac{t}{\mathcal{C}_3}\right)^\frac{1}{t+\lambda_1+1}+\gamma_4(1+\mathcal{C}_3)^\frac{1}{s_1},
\end{align*}
we have
\begin{align*}
\left\|J\right\|_{L^\theta\left(B_{\frac{l_0+1}{2}R}\left(x_0\right)\right)}\le \mathcal{C}_6\exp\left\{\frac{\mathcal{C}_5(1+\sqrt{\kappa}R)}{\mathcal{C}_3(1+B_1R^2)+\lambda_1+1}\right\}
V^{\frac{1}{\theta}}\left(1+B_2\right)^{\frac{1}{\mathcal{C}_3+\lambda_1+1}+\frac{1}{s_1}}\left(\frac{1+B_1R^2}{A_1R^2}\right)^\frac{1}{s_1}.
\end{align*}
Thus, the proof of this lemma is finished.

\end{proof}

\subsubsection{\texorpdfstring{$L^\infty$}{L infty} bound of J in a ball with radius \texorpdfstring{$l_0R$}{l_0R}.}

\begin{lemma}\label{lemma01.2}
Let $(M,g)$ be an $n$-dim $(n\ge2)$ complete manifold with $\mathrm{Ric}\ge-(n-1)\kappa$ $(\kappa\ge0)$. Suppose $B_1\ge0$, $B_2\ge0$,  $\lambda_1\in\mathbb{R}$, $\mu_1\ge\max\left\{1,~1-\lambda_1\right\}$, $\mathcal{C}_3>\mu_1$, $0<l_0<1$, $J\in W^{1,2}({B_R(x_0)})\cap L^\infty_{loc}({B_R(x_0)})$, $J\ge0$ and $t_0$ satisfy \eqref{01.1}.  If the following integral inequality holds for every $t>\mu_1$ and every nonnegative $\eta\in C_c^\infty({B_R(x_0)})$
\begin{align*}
t\int_{B_R(x_0)} J^{t+\lambda_1-1}|\nabla J|^2\eta^2\le B_1\int_{B_R(x_0)} J^{t+\lambda_1+1}\eta^2+\frac{B_2}{t}\int_{B_R(x_0)} J^{t+\lambda_1+1}|\nabla\eta|^2,
\end{align*}
then there exists a positive constant $\mathcal{C}_7$, depending on $n$, $\lambda_1$, $l_0$ and  $\mathcal{C}_3$, such that the following $L^{\infty}$-estimate holds true
\begin{align*}
\mathop{\sup}\limits_{B_{l_0R}(x_0)}J\le\mathcal{C}_7(1+B_2)^{\frac{\overline{n}-2}{2(\mathcal{C}_3+\lambda_1+1)}}
\exp\left\{\frac{\mathcal{C}_5(\overline{n}-2)(1+\sqrt{\kappa}R)}{2[\mathcal{C}_3(1+B_1R^2)+\lambda_1+1]}\right\}
V^{-\frac{1}{\theta}}\left\|J\right\|_{L^{\theta}\left(B_{\frac{l_0+1}{2}R}\left(x_0\right)\right)},
\end{align*}
where $\theta=\frac{\overline{n}}{\overline{n}-2}(t_0+\lambda_1+1)$ and $V=vol\left(B_R(x_0)\right)$.
\end{lemma}

\begin{proof}
Similar to the proof of \eqref{2.26}, we have
\begin{align}\label{2.36}
&\exp\left\{-\mathcal{C}_5(1+\sqrt{\kappa}R)\right\}V^\frac{2}{\overline{n}}R^{-2}\left\|J^{\frac{t+\lambda_1+1}{2}}
\eta\right\|^2_{L^\frac{2\overline{n}}{\overline{n}-2}(B_R(x_0))}\nonumber\\
\le&\left(\gamma_2tB_1+\frac{1}{R^2}\right)\int_{B_R(x_0)}{J^{t+\lambda_1+1}\eta^2}+\left(\gamma_2B_2+2\right)\int_{B_R(x_0)} J^{t+\lambda_1+1}|\nabla\eta|^2.
\end{align}
For $m\in\mathbb{N}^*$, let
\begin{align*}
r_m=l_0R+\frac{1-l_0}{4^{m-1}}\cdot\frac{R}{2}\quad and \quad \Omega_m=B_{r_m}(x_0).
\end{align*}
Choosing a sequence of cut-off functions $\eta_m\in C_0^\infty(\Omega_m)$ that satisfy
\begin{align}\label{01.18}
\begin{cases}
0\leq \eta_m(x)\leq 1, \ |\nabla \eta_m(x)|\leq \frac{\Hat C(l_0)4^m}{R},\ & \forall x\in \Omega_m,\\[3mm]
\eta_m(x)\equiv 1,\ & \forall x\in \Omega_{m+1}.
\end{cases}
\end{align}
Substituting $\eta_m$ into \eqref{2.36} instead of $\eta$, we obtain that
\begin{align*}
&\exp\left\{-\mathcal{C}_5(1+\sqrt{\kappa}R)\right\}V^\frac{2}{\overline{n}}R^{-2}
\left\|J^{\frac{t+\lambda_1+1}{2}}\right\|^2_{L^{\frac{2\overline{n}}{\overline{n}-2}}(\Omega_{m+1})}\\
\le&\left(\gamma_2tB_1+\frac{1}{R^2}\right)\int_{\Omega_m} J^{t+\lambda_1+1}\eta_m^2+\left(\gamma_2B_2+2\right)\int_{\Omega_m} J^{t+\lambda_1+1}|\nabla\eta_m|^2\nonumber\\
\le&\left[B_1\gamma_2t+\frac{1}{R^2}+\left(\gamma_2B_2+2\right)\frac{\Hat C^216^m}{R^2}\right]\int_{\Omega_m} J^{t+\lambda_1+1}.
\end{align*}
Now we choose $\theta_1=\theta$, $\theta_{m+1}=\frac{\overline{n}}{\overline{n}-2}\theta_m$ for $m=1, 2, 3, \cdots,$ and let $t=t_m$ such that
$$t_m+\lambda_1+1=\theta_m,$$
then we have
\begin{align*}
&\exp\left\{-\mathcal{C}_5(1+\sqrt{\kappa}R)\right\}V^\frac{2}{\overline{n}}
R^{-2}\left\|J\right\|^{\theta_m}_{L^{\theta_{m+1}}(\Omega_{m+1})}\\
\le&\left\{B_1\gamma_2\left[(t_0+\lambda_1+1)\left(\frac{\overline{n}}{\overline{n}-2}\right)^m-\lambda_1-1\right]+\frac{1}{R^2}+\left(\gamma_2B_2+2\right)\frac{\Hat C^216^m}{R^2}\right\}\left\|J\right\|^{\theta_m}_{L^{\theta_{m}}(\Omega_{m})}.
\end{align*}
Since $\frac{\overline{n}}{\overline{n}-2}<16$, there exists a positive constant $\gamma_5$, depending on $n$, $\lambda_1$, and $l_0$, such that
\begin{align}\label{01.19}
\exp\left\{-\mathcal{C}_5(1+\sqrt{\kappa}R)\right\}V^\frac{2}{\overline{n}}\left\|J\right\|^{\theta_m}_{L^{\theta_{m+1}}
(\Omega_{m+1})}\le&\gamma_5R^216^m(1+B_2)\left(B_1t_0+\frac{1}{R^2}\right)\left\|J\right\|^{\theta_m}_{L^{\theta_{m}}(\Omega_{m})}\nonumber\\
=&\gamma_516^m(1+B_2)\left(B_1t_0R^2+1\right)\left\|J\right\|^{\theta_m}_{L^{\theta_{m}}(\Omega_{m})}.
\end{align}
Taking $\frac{1}{\theta_m}$ power of the both sides of \eqref{01.19} respectively, we derive that
\begin{align}\label{01.20}
&\exp\left\{-\frac{\mathcal{C}_5(1+\sqrt{\kappa}R)}{\theta_m}\right\}\left\|J\right\|_{L^{\theta_{m+1}}(\Omega_{m+1})}\nonumber\\
\le&(\gamma_5)^{\frac{1}{\theta_m}}16^{\frac{m}{\theta_m}}(1+B_2)^{\frac{1}{\theta_m}}\left(B_1t_0R^2+1\right)^{\frac{1}{\theta_m}}V^{-\frac{2}{\overline{n}\theta_m}}\left\|J\right\|_{L^{\theta_{m}}(\Omega_{m})}.
\end{align}
Noting that
$$\sum_{m=1}^{\infty}\frac{1}{\theta_m}=\frac{\overline{n}}{2\theta} \quad \text{and}\quad \sum_{m=1}^\infty\frac{m}{\theta_m}=\frac{\overline{n}^2}{4\theta},$$
and taking iteration of \eqref{01.20}, we can obtain that
\begin{align*}
\exp\left\{-\frac{\mathcal{C}_5\overline{n}(1+\sqrt{\kappa}R)}{2\theta}\right\}\left\|J\right\|_{L^{\infty}(B_{l_0R}(x_0))}
\le\gamma_5^{\frac{\overline{n}}{2\theta}}16^{\frac{\overline{n}^2}{4\theta}}V^{-\frac{1}{\theta}}(1+B_2)^{\frac{\overline{n}}{2\theta}}
\left(B_1t_0R^2+1\right)^{\frac{\overline{n}}{2\theta}}\left\|J\right\|_{L^{\theta}\left(B_{\frac{l_0+1}{2}R}\left(x_0\right)\right)}.
\end{align*}
By \eqref{01.1}, we have
\begin{align*}
\gamma_5^{\frac{\overline{n}}{2\theta}}16^{\frac{\overline{n}^2}{4\theta}}
\left(B_1t_0R^2+1\right)^{\frac{\overline{n}}{2\theta}}\le\gamma_5^{\frac{\overline{n}}{2\theta}}16^{\frac{\overline{n}^2}{4\theta}}
\left(\frac{t_0^2}{\mathcal{C}_3}\right)^{\frac{\overline{n}}{2\theta}}.
\end{align*}

Letting
$$\mathcal{C}_7(n,\lambda_1,l_0,\mathcal{C}_3)=\mathop{\sup}\limits_{t\ge\max\left\{1,~1-\lambda_1\right\}}\gamma_5^{\frac{\overline{n}-2}{2(t+\lambda_1+1)}}16^{\frac{\overline{n}
(\overline{n}-2)}{4(t+\lambda_1+1)}}\left(\frac{t^2}{\mathcal{C}_3}\right)^{\frac{\overline{n}-2}{2(t+\lambda_1+1)}},$$
then we obtain that
\begin{align*}
\left\|J\right\|_{L^{\infty}(B_{l_0R}(x_0))}\le&\mathcal{C}_7(1+B_2)^{\frac{\overline{n}-2}{2(t_0+\lambda_1+1)}}
\exp\left\{\frac{\mathcal{C}_5(\overline{n}-2)(1+\sqrt{\kappa}R)}{2(t_0+\lambda_1+1)}\right\}V^{-\frac{1}{\theta}}\left\|J\right\|_{L^{\theta}\left(B_{\frac{l_0+1}{2}R}\left(x_0\right)\right)}\\
\le&\mathcal{C}_7(1+B_2)^{\frac{\overline{n}-2}{2(\mathcal{C}_3+\lambda_1+1)}}\exp\left\{\frac{\mathcal{C}_5(\overline{n}-2)
(1+\sqrt{\kappa}R)}{2[\mathcal{C}_3(1+B_1R^2)+\lambda_1+1]}\right\}V^{-\frac{1}{\theta}}\left\|J\right\|_{L^{\theta}
\left(B_{\frac{l_0+1}{2}R}\left(x_0\right)\right)}.
\end{align*}
Thus, we finish the proof.

\end{proof}

\subsubsection{Proof of Theorem \ref{theorem2.6}.}\
	
By Lemma \ref{lemma01.1}, there exists a positive constant $\mathcal{C}_6$, depending on $n, \lambda_1, s_1, l_0$ and $\mathcal{C}_3$, such that the following $L^\theta$-estimate holds:
\begin{align}\label{2.40}
\left\|J\right\|_{L^\theta\left(B_{\frac{l_0+1}{2}R}\left(x_0\right)\right)}\le \mathcal{C}_6\exp\left\{\frac{\mathcal{C}_5(1+\sqrt{\kappa}R)}{\mathcal{C}_3(1+B_1R^2)+\lambda_1+1}\right\}
V^{\frac{1}{\theta}}\left(1+B_2\right)^{\frac{1}{\mathcal{C}_3+\lambda_1+1}+\frac{1}{s_1}}\left(\frac{1+B_1R^2}{A_1R^2}\right)^\frac{1}{s_1},
\end{align}
where $$\theta=\frac{\overline{n}}{\overline{n}-2}(t_0+\lambda_1+1),$$ $t_0$ satisfies \eqref{01.1}, and $V=vol(B_R(x_0))$.

By Lemma \ref{lemma01.2}, there exists a positive constant $\mathcal{C}_7$, depending on $n$, $\lambda_1$,  $l_0$ and $\mathcal{C}_3$, such that the following $L^{\infty}$-estimate holds true
\begin{align}\label{2.41}
\mathop{\sup}\limits_{B_{l_0R}(x_0)}J\le\mathcal{C}_7(1+B_2)^{\frac{\overline{n}-2}{2(t_0+\lambda_1+1)}}\exp\left\{\frac{\mathcal{C}_5(\overline{n}-2)(1+\sqrt{\kappa}R)}{2[\mathcal{C}_3(1+B_1R^2)
+\lambda_1+1]}\right\}V^{-\frac{1}{\theta}}\left\|J\right\|_{L^{\theta}\left(B_{\frac{l_0+1}{2}R}\left(x_0\right)\right)}.
\end{align}
Substituting \eqref{2.40} into \eqref{2.41}, we have
\begin{align*}
\mathop{\sup}\limits_{B_{l_0R}(x_0)}J\le&\mathcal{C}_4\exp\left\{\frac{\mathcal{C}_5\overline{n}(1+\sqrt{\kappa}R)}{2[\mathcal{C}_3(1+B_1R^2)
+\lambda_1+1]}\right\}(1+B_2)^{\frac{\overline{n}}{2(\mathcal{C}_3+\lambda_1+1)}+\frac{1}{s_1}}\left(\frac{1+B_1R^2}{A_1R^2}\right)^{\frac{1}{s_1}}\\
\le&\mathcal{C}_4\exp\left\{\frac{\mathcal{C}_5(n+1)(1+\sqrt{\kappa}R)}{2[\mathcal{C}_3(1+B_1R^2)+\lambda_1+1]}\right\}
(1+B_2)^{\frac{n+1}{2(\mathcal{C}_3+\lambda_1+1)}+\frac{1}{s_1}}\left(\frac{1+B_1R^2}{A_1R^2}\right)^{\frac{1}{s_1}},
\end{align*}
where $\mathcal{C}_4=\mathcal{C}_6\mathcal{C}_7$. Thus, we finish the proof.

\section{From \texorpdfstring{$\beta$}{beta}-gradient estimate to Cheng-Yau gradient estimate}

\subsection{\texorpdfstring{$\beta$}{beta}-gradient estimate}

\begin{definition}\label{def3.1}
Let $(M,g)$ be an $n$-dim $(n\ge2)$ complete manifold with $\mathrm{Ric}\ge-(n-1)\kappa$, where $\kappa$ is a non-negative constant.
We say that $0<v\in C^1(\Omega)$ satisfies $\beta$-gradient estimate, if for any $B_{2\Hat{r}}(x_0)\subset\Omega$ the following estimate holds true
\begin{align*}
\mathop{\sup}\limits_{B_{\frac{\Hat{r}}{2}}(x_0)}\frac{|\nabla v|^2}{v^\beta}\le C_1\frac{1+\kappa \Hat{r}^2}{\Hat{r}^2}\mathop{\sup}\limits_{B_{\Hat{r}}(x_0)}\left(v^{2-\beta}\right),
\end{align*}
where $C_1$ is independent of $v$,
$\kappa$ and $\hat{r}$.
\end{definition}

\subsection{Harnack inequality}
\begin{theorem}\label{newtheorem3.2}
Let $(M,g)$ be an $n$-dim $(n\ge2)$ complete manifold with $\mathrm{Ric}\ge-(n-1)\kappa$, where $\kappa$ is a non-negative constant. Suppose that $v\in C^1(\Omega)\cap W^{1,p}_{loc}(\Omega)$ is a positive weak $p$-superharmonic function. Moreover, there exists
\begin{align}\label{beta}
\begin{split}
\begin{cases}
\beta\in\left(2,~\frac{2(n-1)}{n-p}\right),&1<p<n,\\[3mm]
\beta\in(2,~+\infty),&p\ge n,
\end{cases}
\end{split}
\end{align}
such that $v\in C^1(\Omega)\cap W^{1,p}_{loc}(\Omega)$ satisfies $\beta-$gradient estimate. Let $$\sqrt{\kappa}r\le1,$$ then for any $B_{16r}(x_0)\subset\Omega$, the following Harnack inequality holds true
\begin{align*}
\mathop{\sup}_{B_{\frac{r}{4}}(x_0)}v\le\mathcal{C}_8(C_1,n,p,\beta)\mathop{\inf}_{B_{\frac{r}{4}}(x_0)}v.
\end{align*}
\end{theorem}

\begin{proof}
Since $v$ satisfies $\beta-$gradient estimate, $\beta>2$ and $\sqrt{\kappa}r\le1$, then we obtain the following estimate
\begin{align*}
\mathop{\sup}\limits_{B_{\frac{r}{2}}(x_0)}\frac{|\nabla v|^2}{v^\beta}\le \frac{2C_1}{r^2}\left(\mathop{\inf}\limits_{B_{r}(x_0)}v\right)^{2-\beta}.
\end{align*}
Hence, we have
\begin{align}\label{new3.2}
\mathop{\sup}\limits_{B_{\frac{r}{2}}(x_0)}\left[\frac{\left(\mathop{\inf}\limits_{B_{r}(x_0)}v\right)^{\frac{\beta}{2}-1}}{v^{\frac{\beta}{2}-1}}\frac{|\nabla v|}{v}\right]\le \frac{\sqrt{2C_1}}{r}.
\end{align}
Denote
$$\widetilde{\mathcal{H}}=\mathop{\inf}_{B_{r}(x_0)}v,~\mathcal{H}=\mathop{\sup}_{B_{\frac{r}{4}}(x_0)}v\quad and\quad F=\frac{\widetilde{\mathcal{H}}^{\frac{\beta}{2}-1}}{{v}^{\frac{\beta}{2}-1}}\frac{|\nabla v|}{v}.$$
By \eqref{new3.2}, we obtain
\begin{align}\label{new3.3}
\mathop{\sup}\limits_{B_{\frac{r}{2}}(x_0)}F\le \frac{\sqrt{2C_1}}{r}.
\end{align}
Since $v>0$ is a weak $p$-superharmonic function, according to Theorem \ref{newtheorem2.2} we have that, for any $l\in\left(0,~\widetilde{\chi}(p-1)\right)$, there holds
\begin{align*}
\left(\fint_{B_{\frac{3}{2}r}(x_0)} v^{l}\right)^{\frac{1}{l}}\le \mathcal{C}_1(n,p,l,\widetilde{n})\widetilde{\mathcal{H}}.
\end{align*}
Using above inequality and $\sqrt{\kappa}r\le1$, we infer
\begin{align}\label{new3.4}
\fint_{B_{r}(x_0)}\left(\frac{v}{\widetilde{\mathcal{H}}}\right)^l\le C_2(n,p,l,\widetilde{n}).
\end{align}
Direct computation shows that
\begin{align*}
\mathop{\sup}\limits_{B_{\frac{r}{2}}(x_0)}\left|\nabla v^{1-\frac{\beta}{2}}\right|=\left|1-\frac{\beta}{2}\right|\widetilde{\mathcal{H}}^{1-\frac{\beta}{2}}\mathop{\sup}\limits_{B_{\frac{r}{2}}(x_0)}
\frac{\widetilde{\mathcal{H}}^{\frac{\beta}{2}-1}}{v^{\frac{\beta}{2}-1}}\frac{|\nabla v|}{v}=\left|1-\frac{\beta}{2}\right|\widetilde{\mathcal{H}}^{1-\frac{\beta}{2}}\mathop{\sup}\limits_{B_{\frac{r}{2}}(x_0)}F.
\end{align*}
Substituting \eqref{new3.2} into the above inequality, we arrive at
\begin{align}\label{new3.5}
\mathop{\sup}\limits_{B_{\frac{r}{2}}(x_0)}\left|\nabla v^{1-\frac{\beta}{2}}\right|\le C_{3}(C_1,\beta)\frac{\widetilde{\mathcal{H}}^{1-\frac{\beta}{2}}}{r}.
\end{align}
Since
\begin{align*}
\mathcal{H}=\mathop{\sup}_{B_{\frac{r}{4}}(x_0)}v
\end{align*}
we can choose $x_*\in B_{\frac{r}{4}}(x_0)$ such that
\begin{align*}
v(x_*)\ge\frac{1}{2}\mathcal{H}.
\end{align*}
Let
$$r_*=\frac{r}{4}\left(\frac{\widetilde{\mathcal{H}}}{\mathcal{H}}\right)^{\frac{\beta}{2}-1},$$
we have $B_{r_*}(x_*)\subset B_{\frac{r}{2}}(x_0)$. Therefore, for any $y\in B_{r_*}(x_*)$, we have
\begin{align*}
v(y)^{1-\frac{\beta}{2}}=&v(y)^{1-\frac{\beta}{2}}-v(x_*)^{1-\frac{\beta}{2}}+v(x_*)^{1-\frac{\beta}{2}}\le\left|v(y)^{1-\frac{\beta}{2}}
-v(x_*)^{1-\frac{\beta}{2}}\right|+v(x_*)^{1-\frac{\beta}{2}}\nonumber\\
\le&C_3\frac{\widetilde{\mathcal{H}}^{1-\frac{\beta}{2}}}{r}r_*+\left(\frac{1}{2}\mathcal{H}\right)^{1-\frac{\beta}{2}}=C_3
\frac{\widetilde{\mathcal{H}}^{1-\frac{\beta}{2}}}{r}\frac{r}{4}\left(\frac{\widetilde{\mathcal{H}}}{\mathcal{H}}\right)^{\frac{\beta}{2}-1}
+\left(\frac{1}{2}\mathcal{H}\right)^{1-\frac{\beta}{2}}\nonumber\\
\le&C_4(C_1,\beta)\mathcal{H}^{1-\frac{\beta}{2}}.
\end{align*}
Hence, for any $y\in B_{r_*}(x_*)$, we have
\begin{align*}
v(y)\ge C_5(C_1,\beta)\mathcal{H}.
\end{align*}
By \eqref{new3.4}, $r_*\le\frac{r}{4}$, $\sqrt{\kappa}r\le1$ and Bishop-Gromov comparison theorem, we can know that for any $l\in\left(0,~\widetilde{\chi}(p-1)\right)$, there holds
\begin{align*}
C_2\ge& \fint_{B_{r}(x_0)} \left(\frac{v}{\widetilde{\mathcal{H}}}\right)^l\ge \frac{|B_{r_*}(x_*)|}{\left|B_{r}(x_0)\right|}\fint_{B_{r_*}(x_*)} \left(\frac{v}{\widetilde{\mathcal{H}}}\right)^l\ge \frac{|B_{r_*}(x_*)|}{\left|B_{\frac{3}{2}r}(x_*)\right|}\fint_{B_{r_*}(x_*)} \left(\frac{v}{\widetilde{\mathcal{H}}}\right)^l\\
\ge& C_6(n)\left(\frac{r_*}{r}\right)^n\fint_{B_{r_*}(x_*)} \left(\frac{v}{\widetilde{\mathcal{H}}}\right)^l\ge C_6\left(\frac{r_*}{r}\right)^n\fint_{B_{r_*}(x_*)} \left(\frac{C_5\mathcal{H}}{\widetilde{\mathcal{H}}}\right)^l=C_6\left[\frac{1}{4}\left(\frac{\widetilde{\mathcal{H}}}
{\mathcal{H}}\right)^{\frac{\beta}{2}-1}\right]^n \left(\frac{C_5\mathcal{H}}{\widetilde{\mathcal{H}}}\right)^l\\
\ge&C_7(C_1,n,\beta,l)\left(\frac{\mathcal{H}}{\widetilde{\mathcal{H}}}\right)^{l-\left(\frac{\beta}{2}-1\right)n}.
\end{align*}
Hence, for any $l\in(0,~\widetilde{\chi}(p-1))$, we obtain
\begin{align}\label{new3.6}
\left(\frac{\mathcal{H}}{\widetilde{\mathcal{H}}}\right)^{l-\left(\frac{\beta}{2}-1\right)n}\le C_8(C_1,n,p,\beta,l,\widetilde{n}).
\end{align}

\textbf{Case 1}: $1<p<n$.

Since $\beta\in\left(2,~\frac{2(n-1)}{n-p}\right)$, we have
\begin{align*}
\left(\frac{\beta}{2}-1\right)n<\frac{n}{n-p}(p-1)=\widetilde{\chi}(p-1).
\end{align*}
Therefore, we can choose appropriate $l\in(0,\widetilde{\chi}(p-1))$, such that $l-\left(\frac{\beta}{2}-1\right)n>0$.

\textbf{Case 2}: $p\ge n$.

Since $\widetilde{\chi}=\frac{\widetilde{n}}{\widetilde{n}-p}$ and $\widetilde{n}>p$ is any positive constant, we can choose appropriate $\widetilde{n}$ and $l$, such that $l-\left(\frac{\beta}{2}-1\right)n>0$.

Combining above, we can always choose appropriate $l=l(n,p,\beta)$ such that $l-\left(\frac{\beta}{2}-1\right)n>0$. By \eqref{new3.6}, we have
\begin{align*}
\frac{\mathop{\sup}\limits_{B_{\frac{r}{4}}(x_0)}v}{\mathop{\inf}\limits_{B_{\frac{r}{4}}(x_0)}v}\le\frac{\mathop{\sup}
\limits_{B_{\frac{r}{4}}(x_0)}v}{\mathop{\inf}\limits_{B_{r}(x_0)}v}=\frac{\mathcal{H}}{\widetilde{\mathcal{H}}}\le \mathcal{C}_{8}(C_1,n,p,\beta).
\end{align*}
Thus, we finish the proof.

\end{proof}

\subsection{Cheng-Yau gradient estimate}\

\noindent\textbf{Proof of Theorem \ref{theorem3.3}}
\begin{proof}
Fix $x\in B_{R}(o)$ and let
    \begin{align*}
        r_x=\min\left\{R,~\left(\kappa^{-\frac{1}{2}}\right)_+\right\},
    \end{align*}
    where $\left(\kappa^{-\frac{1}{2}}\right)_+=+\infty$ if $\kappa=0$. Then we have
    \begin{align*}
        B_{16r_x}(x)\subset B_{17R}(o) \quad and\quad \sqrt{\kappa}r_x\le1.
    \end{align*}
    By Theorem \ref{newtheorem3.2}, we have
    \begin{align}\label{new3.8}
    \mathop{\sup}_{B_{\frac{r_x}{4}}(x)}v\le\mathcal{C}_8(C_1,n,p,\beta)\mathop{\inf}_{B_{\frac{r_x}{4}}(x)}v.
\end{align}
Since $v$ satisfies $\beta-$gradient estimate and $\sqrt{\kappa}r_x\le1$, we have
\begin{align}\label{new3.9}       \mathop{\sup}\limits_{B_{\frac{{r_x}}{8}}(x)}\frac{|\nabla v|^2}{v^\beta}\le \frac{17C_1}{r_x^2}\mathop{\sup}\limits_{B_{\frac{r_x}{4}}(x)}\left(v^{2-\beta}\right).
\end{align}
By $\beta>2$, \eqref{new3.8} and \eqref{new3.9}, we obtain the following estimate
\begin{align*}
    \mathop{\sup}\limits_{B_{\frac{{r_x}}{8}}(x)}\frac{|\nabla v|^2}{v^2}=&\mathop{\sup}\limits_{B_{\frac{{r_x}}{8}}(x)}\frac{|\nabla v|^2}{v^\beta}{v^{\beta-2}}\le\mathop{\sup}\limits_{B_{\frac{{r_x}}{8}}(x)}\frac{|\nabla v|^2}{v^\beta}\mathop{\sup}\limits_{B_{\frac{{r_x}}{4}}(x)}\left(v^{\beta-2}\right)\nonumber\\
    \le&\frac{17C_1}{r_x^2}\mathop{\sup}\limits_{B_{\frac{r_x}{4}}(x)}\left(v^{2-\beta}\right)\mathop{\sup}\limits_{B_{\frac{{r_x}}{4}}(x)}\left(v^{\beta-2}\right)=\frac{17C_1}{r_x^2}\left(\frac{\mathop{\sup}\limits_{B_{\frac{r_x}{4}}(x)}v}{\mathop{\inf}\limits_{B_{\frac{r_x}{4}}(x)}v}\right)^{\beta-2}\le \frac{C_9(C_1, \beta,n,p)}{r_x^2}.
\end{align*}
Hence, we have
\begin{align}\label{new3.10}
    \frac{|\nabla v|(x)}{v(x)}\le\frac{\sqrt{C_9}}{r_x}.
\end{align}
As
 \begin{align*}
        r_x=\min\left\{R,~\left(\kappa^{-\frac{1}{2}}\right)_+\right\},
    \end{align*}
we have
\begin{align*}
    \frac{1}{r_x}\le\frac{1+\sqrt{\kappa}R}{R}.
\end{align*}
Substituting the above inequality into \eqref{new3.10}, we obtain
\begin{align*}
    \frac{|\nabla v|(x)}{v(x)}\le C_{10}(C_1,\beta,n,p)\frac{1+\sqrt{\kappa}R}{R}.
\end{align*}
By the choice of $x$, we have
    \begin{align*}
    \mathop{\sup}_{B_{R}(o)}\frac{|\nabla v|}{v}\le{C}_{10}(C_1,n,p,\beta)\frac{1+\sqrt{\kappa}R}{R}.
\end{align*}
Thus, we finish the proof.

\end{proof}

\section{An Estimate for two Supreme}
\subsection{Point-wise estimate}\

For any positive solution $u$ to \eqref{new1.1}, we consider the linearization operator $\mathcal{L}_p$ of the $p$-Laplace operator, defined by
	\begin{align}\label{new4.1}
	\mathcal{L}_p(\psi)= \mathrm{div} \big[f^{\frac{p}{2}-1}{A}_p(\nabla\psi)\big],
	\end{align}
	where $f=|\nabla u|^2$ and
	\begin{align}\label{new4.2}
	{A}_p(\nabla \psi)=\nabla \psi+(p-2)f^{-1}\langle\nabla u ,\nabla \psi\rangle \nabla u.
	\end{align}

By using Lemma 3.2 in \cite{WZ}, we have

\begin{lemma}\label{Nlemma4.1}
The equality
\begin{align*}
\mathcal{L}_p(f)=\left(\frac{p}{2}-1\right)f^{\frac{p}{2}-2}\left|\nabla f\right|^2+2f^{\frac{p}{2}-1}\left(\left|\nabla^2 u\right|^2+\mathrm{Ric}\left(\nabla u,\nabla u\right)\right)+2\langle\nabla\Delta_pu,\nabla u\rangle
\end{align*}
holds pointwise in $\{x:~f(x)>0\}$.
\end{lemma}

Then we derive a useful expression for the linearization operator $\mathcal{L}_p$ of the  $p$-Laplace operator acting on $$\frac{|\nabla u|^p}{u^p}.$$

\begin{lemma}\label{newlemma4.2}
Let $u$ be a positive solution of equation \eqref{new1.1} in $\Omega\subset M$ and
$${\mathcal{F}}=\frac{|\nabla u|^p}{u^p}=\frac{f^\frac{p}{2}}{u^p}.$$
Then, the following
\begin{align}\label{new4.3}
\mathcal{L}_p(\mathcal{F})=&pu^{-p}f^{p-2}\left(\left|\nabla^2 u\right|^2+\mathrm{Ric}\left(\nabla u,\nabla u\right)\right)-p^2(p-1)u^{-p-1}f^{p-2}\langle \nabla f,\nabla u\rangle\nonumber\\
&+\left(\frac{p}{2}-1\right)pu^{-p}f^{p-3}|\nabla f|^2+\left(\frac{p}{2}-1\right)^2pu^{-p}f^{p-4}\langle\nabla f,\nabla u\rangle^2\nonumber\\
&+p(p-1)(p+1)u^{-p-2}f^p+p\left(p-1-q\right)u^{q-p-1}f^{\frac{p}{2}}
\end{align}
holds pointwise in $\{ x\in\Omega:~f(x)>0$ $\}$.
\end{lemma}

\begin{proof}
By Lemma \ref{Nlemma4.1} and \eqref{new1.1}, we have
\begin{align}\label{4.4}
\mathcal{L}_p(f)=\left(\frac{p}{2}-1\right)f^{\frac{p}{2}-2}\left|\nabla f\right|^2+2f^{\frac{p}{2}-1}\left(\left|\nabla^2 u\right|^2+\mathrm{Ric}\left(\nabla u,\nabla u\right)\right)-2qu^{q-1}f.
\end{align}
By \eqref{new4.2} and $\mathcal{F}=\frac{f^{\frac{p}{2}}}{u^p}$, we have
\begin{align}\label{4.5}
A_p(\nabla\mathcal{F})=\frac{p}{2}u^{-p}f^{\frac{p}{2}-1}A_p(\nabla f)-(p-1)pu^{-p-1}f^{\frac{p}{2}}\nabla u.
\end{align}
Combining \eqref{new4.1} and \eqref{4.5}, we obtain
\begin{align}\label{4.6}
\mathcal{L}_p(\mathcal{F})=\frac{p}{2}\mathrm{div}\left[u^{-p}f^{\frac{p}{2}-1}f^{\frac{p}{2}-1}A_p(\nabla f)\right]-(p-1)p\mathrm{div}\left(u^{-p-1}f^{p-1}\nabla u\right).
\end{align}
Direct computation shows that
\begin{align}\label{4.7}
&\mathrm{div}\left[u^{-p}f^{\frac{p}{2}-1}f^{\frac{p}{2}-1}A_p(\nabla f)\right]\nonumber\\
=&u^{-p}f^{\frac{p}{2}-1}\mathcal{L}_p(f)-pu^{-p-1}f^{p-2}\langle A_p(\nabla f),\nabla u\rangle+\left(\frac{p}{2}-1\right)u^{-p}f^{p-3}\langle A_p(\nabla f),\nabla f\rangle\nonumber\\
=&u^{-p}f^{\frac{p}{2}-1}\mathcal{L}_p(f)-(p-1)pu^{-p-1}f^{p-2}\langle \nabla f,\nabla u\rangle\nonumber\\
&+\left(\frac{p}{2}-1\right)u^{-p}f^{p-3}|\nabla f|^2+\left(\frac{p}{2}-1\right)(p-2)u^{-p}f^{p-4}\langle\nabla f,\nabla u\rangle^2
\end{align}
and
\begin{align}\label{4.8}
\mathrm{div}\left(u^{-p-1}f^{p-1}\nabla u\right)=-(p+1)u^{-p-2}f^p+(p-1)u^{-p-1}f^{p-2}\langle\nabla f,\nabla u\rangle+u^{-p-1}f^{p-1}\Delta u.
\end{align}
By \eqref{new1.1}, we have
\begin{align*}
\Delta u=-\left(\frac{p}{2}-1\right)f^{-1}\langle\nabla f,\nabla u\rangle-f^{1-\frac{p}{2}}u^q.
\end{align*}
Substituting the above equality into \eqref{4.8}, we obtain
\begin{align}\label{4.9}
\mathrm{div}\left(u^{-p-1}f^{p-1}\nabla u\right)=-(p+1)u^{-p-2}f^p+\frac{p}{2}u^{-p-1}f^{p-2}\langle\nabla f,\nabla u\rangle-u^{q-p-1}f^{\frac{p}{2}}.
\end{align}
Substituting \eqref{4.7} and \eqref{4.9} into \eqref{4.6}, we arrive at
\begin{align}\label{4.10}
\mathcal{L}_p(\mathcal{F})=&\frac{p}{2}u^{-p}f^{\frac{p}{2}-1}\mathcal{L}_p(f)-p^2(p-1)u^{-p-1}f^{p-2}\langle \nabla f,\nabla u\rangle\nonumber\\
&+\left(\frac{p}{2}-1\right)\frac{p}{2}u^{-p}f^{p-3}|\nabla f|^2+\left(\frac{p}{2}-1\right)^2pu^{-p}f^{p-4}\langle\nabla f,\nabla u\rangle^2\nonumber\\
&+p(p-1)(p+1)u^{-p-2}f^p+p(p-1)u^{q-p-1}f^{\frac{p}{2}}.
\end{align}
Substituting \eqref{4.4} into \eqref{4.10}, we finish the proof of Lemma \ref{newlemma4.2}.

\end{proof}

Then, we apply Lemma \ref{newlemma4.2} to derive the following key inequality.

\begin{lemma}\label{lemma4.3}
Let $u$ be a positive solution of \eqref{new1.1} in $\Omega\subset M$ with $\mathrm{Ric}\ge-(n-1)\kappa$ and
$${\mathcal{F}}=\frac{|\nabla u|^p}{u^p}=\frac{f^\frac{p}{2}}{u^p}.$$ Then there exists $b=b(n,p,q)>0$ such that, the following inequality
\begin{align}\label{4.11}
\mathcal{L}_p(\mathcal{F})
\ge&-p(n-1)\kappa u^{-p}f^{p-1}-4\frac{(p-1)^2+(p-n)^2}{(n-1)p} u^pf^{-2}\left\langle\nabla{\mathcal{F}},\nabla u\right\rangle^2\nonumber\\
&+u^{p-2}\left(\frac{p(p-1)^2}{4(n-1)}\mathcal{F}^2-bu^{(q-p+1)\frac{2}{p}}\mathcal{F}^{\frac{2(p-1)}{p}}\right)
\end{align}
holds pointwise in $\{ x\in\Omega:~f(x)>0$ $\}$.
\end{lemma}

\begin{proof}
Let $\{e_1,\cdots,e_n\}$ be an orthonormal frame of $TM$ on a domain with $f\neq0$ such that $e_1=\frac{\nabla u}{|\nabla u|}$. We hence infer that
\begin{align*}
4\sum_{i=1}^nu_{1i}^2&=f^{-1}|\nabla f|^2,\quad u_{11}=\frac{\langle\nabla f,\nabla u\rangle}{2f}
\end{align*}
and
\begin{align*}
-u^q=\Delta_pu=(p-1)f^{\frac{p}{2}-1}u_{11}+f^{\frac{p}{2}-1}\sum_{i=2}^nu_{ii}.
\end{align*}
By using above three equalities and Cauchy's inequality, we have
\begin{align}\label{4.12}
&pu^{-p}f^{p-2}\left|\nabla^2 u\right|^2+\left(\frac{p}{2}-1\right)pu^{-p}f^{p-3}|\nabla f|^2+\left(\frac{p}{2}-1\right)^2pu^{-p}f^{p-4}
\langle\nabla f,\nabla u\rangle^2\nonumber\\
\ge&pu^{-p}f^{p-2}\left(2\sum_{i=1}^nu_{1i}^2-u_{11}^2+\sum_{i=2}^nu_{ii}^2\right)+2p(p-2)u^{-p}f^{p-2}\sum_{i=1}^nu_{1i}^2+(p-2)^2p
u^{-p}f^{p-2}u_{11}^2\nonumber\\
=&2p(p-1)u^{-p}f^{p-2}\sum_{i=1}^nu_{1i}^2+p\left[(p-2)^2-1\right]u^{-p}f^{p-2}u_{11}^2+pu^{-p}f^{p-2}\sum_{i=2}^nu_{ii}^2\nonumber\\
\ge&pu^{-p}f^{p-2}\left[(p-1)^2u_{11}^2+\sum_{i=2}^nu_{ii}^2\right]\ge\frac{p}{4}(p-1)^2u^{-p}f^{p-4}\langle\nabla f,\nabla u\rangle^2+\frac{p}{n-1}u^{-p}f^{p-2}\left(\sum_{i=2}^nu_{ii}\right)^2\nonumber\\
=&\frac{p}{4}(p-1)^2\frac{n}{n-1}u^{-p}f^{p-4}\langle\nabla f,\nabla u\rangle^2+\frac{p}{n-1}u^{2q-p}+\frac{p(p-1)}{n-1}u^{q-p}f^{\frac{p}{2}-2}\langle\nabla f,\nabla u\rangle.
\end{align}
By $\mathrm{Ric}\ge-(n-1)\kappa$, we obtain
\begin{align}\label{4.13}
pu^{-p}f^{p-2}\mathrm{Ric}\left(\nabla u,\nabla u\right)\ge-p(n-1)\kappa u^{-p}f^{p-1}.
\end{align}
Substituting \eqref{4.12} and \eqref{4.13} into \eqref{new4.3}, we arrive at
\begin{align}\label{4.14}
\mathcal{L}_p(\mathcal{F})\ge&-p(n-1)\kappa u^{-p}f^{p-1}-p^2(p-1)u^{-p-1}f^{p-2}\langle \nabla f,\nabla u\rangle\nonumber\\
&+\frac{p}{4}(p-1)^2\frac{n}{n-1}u^{-p}f^{p-4}\langle\nabla f,\nabla u\rangle^2+\frac{p}{n-1}u^{2q-p}+\frac{p(p-1)}{n-1}u^{q-p}f^{\frac{p}{2}-2}\langle\nabla f,\nabla u\rangle\nonumber\\
&+p(p-1)(p+1)u^{-p-2}f^p+p\left(p-1-q\right)u^{q-p-1}f^{\frac{p}{2}}.
\end{align}
Since
$f=\mathcal{F}^{\frac{2}{p}}u^2$, we have
\begin{align}\label{4.15}
\langle\nabla f,\nabla u\rangle=\frac{2}{p}f^{1-\frac{p}{2}}u^p\left\langle\nabla{\mathcal{F}},\nabla u\right\rangle+2f^2u^{-1}.
\end{align}
Substituting \eqref{4.15} into \eqref{4.14}, we have
\begin{align}\label{4.16}
\mathcal{L}_p(\mathcal{F})\ge&-p(n-1)\kappa u^{-p}f^{p-1}+\frac{(p-1)^2n}{p(n-1)}u^pf^{-2}\left\langle\nabla{\mathcal{F}},\nabla u\right\rangle^2\nonumber\\
&+\frac{p}{n-1}u^{2q-p}+p\left[\frac{n+1}{n-1}(p-1)-q\right]u^{q-p-1}f^{\frac{p}{2}}+\frac{p(p-1)^2}{n-1}u^{-p-2}f^p\nonumber\\
&+2(p-1)\frac{p-n}{n-1}u^{-1}f^{\frac{p}{2}-1}\left\langle\nabla{\mathcal{F}},\nabla u\right\rangle+\frac{2(p-1)}{n-1}u^qf^{-1}\left\langle\nabla{\mathcal{F}},\nabla u\right\rangle.
\end{align}
Using the inequality $a_1^2-2a_1a_2\ge-a_2^2$, we infer
\begin{align*}
\Theta u^pf^{-2}\left\langle\nabla{\mathcal{F}},\nabla u\right\rangle^2+2(p-1)\frac{p-n}{n-1}u^{-1}f^{\frac{p}{2}-1}\left\langle\nabla{\mathcal{F}},\nabla u\right\rangle\ge&-\frac{(p-1)^2(p-n)^2}{(n-1)^2\Theta}u^{-p-2}f^p
\end{align*}
and
\begin{align*}
\Theta u^pf^{-2}\left\langle\nabla{\mathcal{F}},\nabla u\right\rangle^2+\frac{2(p-1)}{n-1}u^qf^{-1}\left\langle\nabla{\mathcal{F}},\nabla u\right\rangle\ge&-\frac{(p-1)^2}{(n-1)^2\Theta}u^{2q-p},
\end{align*}
where $\Theta$ is a positive constant and will be determined later. Substituting the above two inequalities into \eqref{4.16}, we obtain
\begin{align*}
\mathcal{L}_p(\mathcal{F})\ge&-p(n-1)\kappa u^{-p}f^{p-1}+\left(\frac{(p-1)^2n}{p(n-1)}-2\Theta\right)u^pf^{-2}\left\langle\nabla{\mathcal{F}},\nabla u\right\rangle^2\nonumber\\
&+\left(\frac{p}{n-1}-\frac{(p-1)^2}{(n-1)^2\Theta}\right)u^{2q-p}+p\left[\frac{n+1}{n-1}(p-1)-q\right]u^{q-p-1}f^{\frac{p}{2}}\\
&+\left(\frac{p(p-1)^2}{n-1}-\frac{(p-1)^2(p-n)^2}{(n-1)^2\Theta} \right)u^{-p-2}f^p.
\end{align*}
Letting
$$\Theta=\frac{2[(p-n)^2+(p-1)^2]}{(n-1)p},$$
we have
\begin{align}\label{4.17}
\mathcal{L}_p(\mathcal{F})\ge&-p(n-1)\kappa u^{-p}f^{p-1}-2\Theta u^pf^{-2}\left\langle\nabla{\mathcal{F}},\nabla u\right\rangle^2\nonumber\\
&+\frac{p}{2(n-1)}u^{2q-p}+p\left[\frac{n+1}{n-1}(p-1)-q\right]u^{q-p-1}f^{\frac{p}{2}}+\frac{p(p-1)^2}{2(n-1)}u^{-p-2}f^p\nonumber\\
\ge&-p(n-1)\kappa u^{-p}f^{p-1}-4\frac{(p-1)^2+(p-n)^2}{(n-1)p} u^pf^{-2}\left\langle\nabla{\mathcal{F}},\nabla u\right\rangle^2\nonumber\\
&+u^{p-2}\left(\frac{p}{2(n-1)}u^{2(q-p+1)}-p\left|\frac{n+1}{n-1}(p-1)-q\right|u^{q-p+1}\mathcal{F}+\frac{p(p-1)^2}{2(n-1)}\mathcal{F}^2\right).
\end{align}
Then, we consider the following three cases: \textbf{Case 1:} $1<p<2$; \textbf{Case 2:} $p>2$; \textbf{Case 3:} $p=2$.
\medskip

\textbf{Case 1}:
By Young's inequality with exponents $\left(\frac{2}{p},\frac{2}{2-p}\right)$, we obtain
\begin{align}\label{4.18}
u^{q-p+1}\mathcal{F}\le \frac{p}{2}b_0^{\frac{2}{p}}u^{(q-p+1)\frac{2}{p}}\mathcal{F}^{\frac{2(p-1)}{p}}+\frac{2-p}{2}b_0^{-\frac{2}{2-p}}\mathcal{F}^2,
\end{align}
where $b_0$ is a positive constant and will be determined later. By \eqref{4.18}, we have
\begin{align}\label{4.19}
\mathcal{F}^2\ge\frac{2}{2-p}b_0^{\frac{2}{2-p}}u^{q-p+1}\mathcal{F}-\frac{p}{2-p}b_0^{\frac{4}{p(2-p)}}u^{(q-p+1)\frac{2}{p}}\mathcal{F}^{\frac{2(p-1)}{p}}.
\end{align}
By \eqref{4.19}, we have
\begin{align*}
&\frac{p(p-1)^2}{4(n-1)}\mathcal{F}^2-p\left|\frac{n+1}{n-1}(p-1)-q\right|u^{q-p+1}\mathcal{F}\\
\ge&\left(\frac{p(p-1)^2}{2(2-p)(n-1)}b_0^{\frac{2}{2-p}}-p\left|\frac{n+1}{n-1}(p-1)-q\right|\right)u^{q-p+1}\mathcal{F}\\
&-\frac{p^2(p-1)^2}{4(2-p)(n-1)}b_0^{\frac{4}{p(2-p)}}u^{(q-p+1)\frac{2}{p}}\mathcal{F}^{\frac{2(p-1)}{p}}.
\end{align*}
Choosing appropriate $b_0=b_0(n,p,q)>0$, such that
\begin{align*}
\frac{p(p-1)^2}{2(2-p)(n-1)}b_0^{\frac{2}{2-p}}-p\left|\frac{n+1}{n-1}(p-1)-q\right|>0.
\end{align*}
Then, we obtain
\begin{align*}
&u^{p-2}\left(\frac{p}{2(n-1)}u^{2(q-p+1)}-p\left|\frac{n+1}{n-1}(p-1)-q\right|u^{q-p+1}\mathcal{F}+\frac{p(p-1)^2}{2(n-1)}\mathcal{F}^2\right)\\
\ge&u^{p-2}\left(\frac{p(p-1)^2}{4(n-1)}\mathcal{F}^2+\frac{p(p-1)^2}{4(n-1)}\mathcal{F}^2-p\left|\frac{n+1}{n-1}(p-1)-q\right|u^{q-p+1}\mathcal{F}\right)\\
\ge&u^{p-2}\left(\frac{p(p-1)^2}{4(n-1)}\mathcal{F}^2-\frac{p^2(p-1)^2}{4(2-p)(n-1)}b_0^{\frac{4}{p(2-p)}}u^{(q-p+1)\frac{2}{p}}
\mathcal{F}^{\frac{2(p-1)}{p}}\right).
\end{align*}
Substituting the above inequality into \eqref{4.17}, we have
\begin{align*}
\mathcal{L}_p(\mathcal{F})
\ge&-p(n-1)\kappa u^{-p}f^{p-1}-4\frac{(p-1)^2+(p-n)^2}{(n-1)p} u^pf^{-2}\left\langle\nabla{\mathcal{F}},\nabla u\right\rangle^2\nonumber\\
&+u^{p-2}\left(\frac{p(p-1)^2}{4(n-1)}\mathcal{F}^2-\frac{p^2(p-1)^2}{4(2-p)(n-1)}b_0^{\frac{4}{p(2-p)}}u^{(q-p+1)\frac{2}{p}}
\mathcal{F}^{\frac{2(p-1)}{p}}\right).
\end{align*}

\textbf{Case 2}:
By Young's inequality with exponents $\left(2-\frac{2}{p},2+\frac{2}{p-2}\right)$, we obtain
\begin{align}\label{4.20}
u^{q-p+1}\mathcal{F}\le \frac{p-2}{2(p-1)}b_1^{-\frac{2(p-1)}{p-2}}u^{2(q-p+1)}+\frac{p}{2(p-1)}b_1^{\frac{2(p-1)}{p}}u^{(q-p+1)\frac{2}{p}}\mathcal{F}^{\frac{2(p-1)}{p}},
\end{align}
where $b_1$ is a positive constant and will be determined later. By \eqref{4.20}, we have
\begin{align}\label{4.21}
u^{2(q-p+1)}\ge\frac{2(p-1)}{p-2}b_1^{\frac{2(p-1)}{p-2}}u^{q-p+1}\mathcal{F}-\frac{p}{p-2}b_1^{\frac{4(p-1)^2}{p(p-2)}}u^{(q-p+1)\frac{2}{p}}\mathcal{F}^{\frac{2(p-1)}{p}}.
\end{align}
By \eqref{4.21}, we have
\begin{align*}
&\frac{p}{2(n-1)}u^{2(q-p+1)}-p\left|\frac{n+1}{n-1}(p-1)-q\right|u^{q-p+1}\mathcal{F}\\
\ge&\left(\frac{p(p-1)}{(p-2)(n-1)}b_1^{\frac{2(p-1)}{p-2}}-p\left|\frac{n+1}{n-1}(p-1)-q\right|\right)u^{q-p+1}\mathcal{F}\\
&-\frac{p^2}{2(p-2)(n-1)}b_1^{\frac{4(p-1)^2}{p(p-2)}}u^{(q-p+1)\frac{2}{p}}\mathcal{F}^{\frac{2(p-1)}{p}}.
\end{align*}
Choosing appropriate $b_1=b_1(n,p,q)>0$, such that
\begin{align*}
\frac{p(p-1)}{(p-2)(n-1)}b_1^{\frac{2(p-1)}{p-2}}-p\left|\frac{n+1}{n-1}(p-1)-q\right|\ge0.
\end{align*}
Then, we have
\begin{align*}
&u^{p-2}\left(\frac{p}{2(n-1)}u^{2(q-p+1)}-p\left|\frac{n+1}{n-1}(p-1)-q\right|u^{q-p+1}\mathcal{F}+\frac{p(p-1)^2}{2(n-1)}\mathcal{F}^2\right)\\
\ge&u^{p-2}\left(\frac{p(p-1)^2}{2(n-1)}\mathcal{F}^2-\frac{p^2}{2(p-2)(n-1)}b_1^{\frac{4(p-1)^2}{p(p-2)}}u^{(q-p+1)\frac{2}{p}}\mathcal{F}^{\frac{2(p-1)}{p}}\right).
\end{align*}
Substituting the above inequality into \eqref{4.17}, we have
\begin{align*}
\mathcal{L}_p(\mathcal{F})\ge&-p(n-1)\kappa u^{-p}f^{p-1}-4\frac{(p-1)^2+(p-n)^2}{(n-1)p} u^pf^{-2}
\left\langle\nabla{\mathcal{F}},\nabla u\right\rangle^2\nonumber\\
&+u^{p-2}\left(\frac{p(p-1)^2}{2(n-1)}\mathcal{F}^2-\frac{p^2}{2(p-2)(n-1)}b_1^{\frac{4(p-1)^2}{p(p-2)}}u^{(q-p+1)\frac{2}{p}}\mathcal{F}^{\frac{2(p-1)}{p}}\right).
\end{align*}

\textbf{Case 3}:
By omitting a nonnegative term, we have
\begin{align*}
\frac{1}{n-1}u^{2(q-1)}-2\left|\frac{n+1}{n-1}-q\right|u^{q-1}\mathcal{F}+\frac{1}{n-1}\mathcal{F}^2\ge \frac{1}{n-1}\mathcal{F}^2-2\left|\frac{n+1}{n-1}-q\right|u^{q-1}\mathcal{F}.
\end{align*}
Substituting the above inequality into \eqref{4.17}, we have
\begin{align*}
\mathcal{L}_2(\mathcal{F})\ge&-2(n-1)\kappa u^{-2}f-2\frac{(2-n)^2+1}{(n-1)} u^2f^{-2}\left\langle\nabla{\mathcal{F}},\nabla u\right\rangle^2+\frac{1}{n-1}\mathcal{F}^2-2\left|\frac{n+1}{n-1}-q\right|u^{q-1}\mathcal{F}.
\end{align*}
Combining above, we have
\begin{align*}
\mathcal{L}_p(\mathcal{F})\ge&-p(n-1)\kappa u^{-p}f^{p-1}-4\frac{(p-1)^2+(p-n)^2}{(n-1)p} u^pf^{-2}
\left\langle\nabla{\mathcal{F}},\nabla u\right\rangle^2\nonumber\\
&+u^{p-2}\left(\frac{p(p-1)^2}{4(n-1)}\mathcal{F}^2-bu^{(q-p+1)\frac{2}{p}}\mathcal{F}^{\frac{2(p-1)}{p}}\right),
\end{align*}
where $b=b(n,p,q)$ is a positive constant. Hence, we complete the proof of Lemma \ref{lemma4.3}.

\end{proof}

\subsection{Integral inequality}\

\begin{lemma}\label{lemma4.4}
Let $u$ be a positive solution of \eqref{new1.1} in $\Omega\subset M$ with $\mathrm{Ric}\ge-(n-1)\kappa$ and
 $${\mathcal{F}}=\frac{|\nabla u|^p}{u^p}=\frac{f^\frac{p}{2}}{u^p}.$$ Then, the following integral inequality holds true
\begin{align*}
&\frac{[1-(2-p)_+]t}{4}\int_{\Omega_0}\mathcal{F}^{t-\frac{2}{p}}|\nabla \mathcal{F}|^2\eta^2+\frac{p(p-1)^2}{8(n-1)}\int_{\Omega_0}\mathcal{F}^{t+2}\eta^2\nonumber\\
\le&\left[p(n-1)\kappa+b\left\|u^{(q-p+1)\frac{2}{p}}\right\|_{L^\infty(\Omega_0)}\right]  \int_{\Omega_0}\mathcal{F}^{t+2-\frac{2}{p}}\eta^2+\frac{4(1+|p-2|)^2}{[1-(2-p)_+]t}\int_{\Omega_0}\mathcal{F}^{t+2-\frac{2}{p}}|\nabla\eta|^2,
\end{align*}
where $\Omega_0=B_R(x_0)\subset\Omega$, $\eta\in C_0^\infty(\Omega_0,\mathbb{R})$ is non-negative, $t>t_0(n,p)>0$ and $b=b(n,p,q)>0$.
\end{lemma}

\begin{proof}
Now we choose a geodesic ball $\Omega_0=B_R(x_0)\subset\Omega$. If we choose a test function $ u^{2-p}\mathcal{F}^t_\varepsilon\eta^2$ where $\eta\in C_0^\infty(\Omega_0,\mathbb{R})$ is non-negative, $\mathcal{F}_\varepsilon=(\mathcal{F}-\varepsilon)^+$, $\varepsilon>0$ and $t>1$ are to be determined later. It follows from \eqref{new4.1} that
\begin{align}\label{4.22}
\int_{\Omega_0}\mathcal{L}_p(\mathcal{F})u^{2-p}\mathcal{F}^t_\varepsilon\eta^2=&-\int_{\Omega_0}\left\langle\nabla\left(u^{2-p}\mathcal{F}^t_\varepsilon\eta^2\right),f^{\frac{p}{2}-1}\left[\nabla \mathcal{F}+(p-2)f^{-1}\langle\nabla \mathcal{F},\nabla u\rangle\nabla u\right]\right\rangle\nonumber\\
=&(p-2)(p-1)\int_{\Omega_0}u^{1-p}\mathcal{F}^t_\varepsilon f^{\frac{p}{2}-1}\langle\nabla \mathcal{F},\nabla u\rangle\eta^2\nonumber\\
&-t\int_{\Omega_0}u^{2-p}\mathcal{F}^{t-1}_\varepsilon f^{\frac{p}{2}-1}\left[|\nabla \mathcal{F}|^2+(p-2)f^{-1}\langle\nabla \mathcal{F},\nabla u\rangle^2\right]\eta^2\nonumber\\
&-2\int_{\Omega_0}u^{2-p}\mathcal{F}^t_\varepsilon f^{\frac{p}{2}-1}\left[\langle\nabla \mathcal{F},\nabla\eta\rangle+(p-2)f^{-1}\langle\nabla \mathcal{F},\nabla u\rangle\langle\nabla u,\nabla\eta\rangle\right]\eta.
\end{align}
By ${\mathcal{F}}=\frac{f^\frac{p}{2}}{u^p}$, \eqref{4.11} and \eqref{4.22}, we obtain
\begin{align}\label{4.23}
&(p-2)(p-1)\int_{\Omega_0}\mathcal{F}^{\frac{p-1}{p}}\mathcal{F}^t_\varepsilon f^{-\frac{1}{2}}\langle\nabla \mathcal{F},\nabla u\rangle\eta^2\nonumber\\
&-t\int_{\Omega_0}\mathcal{F}^{\frac{p-2}{p}}\mathcal{F}^{t-1}_\varepsilon \left[|\nabla \mathcal{F}|^2+(p-2)f^{-1}\langle\nabla \mathcal{F},\nabla u\rangle^2\right]\eta^2\nonumber\\
&-2\int_{\Omega_0}\mathcal{F}^{\frac{p-2}{p}}\mathcal{F}^t_\varepsilon \left[\langle\nabla \mathcal{F},\nabla\eta\rangle+(p-2)f^{-1}\langle\nabla \mathcal{F},\nabla u\rangle\langle\nabla u,\nabla\eta\rangle\right]\eta\nonumber\\
\ge&-p(n-1)\kappa \int_{\Omega_0}\mathcal{F}^{2-\frac{2}{p}}\mathcal{F}^t_\varepsilon\eta^2-4\frac{(p-1)^2+(p-n)^2}{(n-1)p} \int_{\Omega_0}\mathcal{F}^{-\frac{2}{p}}f^{-1}\left\langle\nabla{\mathcal{F}},\nabla u\right\rangle^2\mathcal{F}^t_\varepsilon\eta^2\nonumber\\
&-b\int_{\Omega_0}u^{(q-p+1)\frac{2}{p}}\mathcal{F}^{\frac{2(p-1)}{p}}\mathcal{F}^t_\varepsilon\eta^2+\frac{p(p-1)^2}{4(n-1)}\int_{\Omega_0}\mathcal{F}^2\mathcal{F}^t_\varepsilon\eta^2.
\end{align}
By $p>1$ and the absolute value inequality, we have
\begin{align*}
(p-2)(p-1)\int_{\Omega_0}\mathcal{F}^{\frac{p-1}{p}}\mathcal{F}^t_\varepsilon f^{-\frac{1}{2}}\langle\nabla \mathcal{F},\nabla u\rangle\eta^2\le|p-2|(p-1)\int_{\Omega_0}\mathcal{F}^{\frac{p-1}{p}}\mathcal{F}^t_\varepsilon |\nabla \mathcal{F}|\eta^2,
\end{align*}
\begin{align*}
-t\int_{\Omega_0}\mathcal{F}^{\frac{p-2}{p}}\mathcal{F}^{t-1}_\varepsilon \left[|\nabla \mathcal{F}|^2+(p-2)f^{-1}\langle\nabla \mathcal{F},\nabla u\rangle^2\right]\eta^2
\le[(2-p)_+-1]t\int_{\Omega_0}\mathcal{F}^{\frac{p-2}{p}}\mathcal{F}^{t-1}_\varepsilon |\nabla \mathcal{F}|^2\eta^2,
\end{align*}
\begin{align*}
-2\int_{\Omega_0}\mathcal{F}^{\frac{p-2}{p}}\mathcal{F}^t_\varepsilon \left[\langle\nabla \mathcal{F},\nabla\eta\rangle+(p-2)f^{-1}\langle\nabla \mathcal{F},\nabla u\rangle\langle\nabla u,\nabla\eta\rangle\right]\eta\le2(1+|p-2|)\int_{\Omega_0}\mathcal{F}^{\frac{p-2}{p}}\mathcal{F}^t_\varepsilon |\nabla \mathcal{F}||\nabla\eta|\eta,
\end{align*}
\begin{align*}
-4\frac{(p-1)^2+(p-n)^2}{(n-1)p} \int_{\Omega_0}\mathcal{F}^{-\frac{2}{p}}f^{-1}\left\langle\nabla{\mathcal{F}},\nabla u\right\rangle^2\mathcal{F}^t_\varepsilon\eta^2\ge-4\frac{(p-1)^2+(p-n)^2}{(n-1)p} \int_{\Omega_0}\mathcal{F}^{-\frac{2}{p}}|\nabla{\mathcal{F}}|^2\mathcal{F}^t_\varepsilon\eta^2
\end{align*}
and
\begin{align*}
-b\int_{\Omega_0}u^{(q-p+1)\frac{2}{p}}\mathcal{F}^{\frac{2(p-1)}{p}}\mathcal{F}^t_\varepsilon\eta^2\ge-b
\left\|u^{(q-p+1)\frac{2}{p}}\right\|_{L^\infty(\Omega_0)}\int_{\Omega_0}\mathcal{F}^{\frac{2(p-1)}{p}}\mathcal{F}^t_\varepsilon\eta^2.
\end{align*}
Substituting the above five inequalities into \eqref{4.23} and combining like terms, we have
\begin{align*}
&[1-(2-p)_+]t\int_{\Omega_0}\mathcal{F}^{\frac{p-2}{p}}\mathcal{F}^{t-1}_\varepsilon |\nabla \mathcal{F}|^2\eta^2-4\frac{(p-1)^2+(p-n)^2}{(n-1)p} \int_{\Omega_0}\mathcal{F}^{-\frac{2}{p}}|\nabla{\mathcal{F}}|^2\mathcal{F}^t_\varepsilon\eta^2\\
&+\frac{p(p-1)^2}{4(n-1)}\int_{\Omega_0}\mathcal{F}^2\mathcal{F}^t_\varepsilon\eta^2\nonumber\\
\le&\left[p(n-1)\kappa+b\left\|u^{(q-p+1)\frac{2}{p}}\right\|_{L^\infty(\Omega_0)}\right] \int_{\Omega_0}\mathcal{F}^{2-\frac{2}{p}}\mathcal{F}^t_\varepsilon\eta^2\nonumber\\
&+|p-2|(p-1)\int_{\Omega_0}\mathcal{F}^{\frac{p-1}{p}}\mathcal{F}^t_\varepsilon |\nabla \mathcal{F}|\eta^2+2(1+|p-2|)\int_{\Omega_0}\mathcal{F}^{\frac{p-2}{p}}\mathcal{F}^t_\varepsilon |\nabla \mathcal{F}||\nabla\eta|\eta.
\end{align*}
Letting $\varepsilon\longrightarrow0_+$, we have
\begin{align}\label{4.24}
&\left\{[1-(2-p)_+]t-4\frac{(p-1)^2+(p-n)^2}{(n-1)p} \right\}\int_{\Omega_0}\mathcal{F}^{t-\frac{2}{p}}|\nabla \mathcal{F}|^2\eta^2+\frac{p(p-1)^2}{4(n-1)}\int_{\Omega_0}\mathcal{F}^{t+2}\eta^2\nonumber\\
\le&\left[p(n-1)\kappa+b\left\|u^{(q-p+1)\frac{2}{p}}\right\|_{L^\infty(\Omega_0)}\right]  \int_{\Omega_0}\mathcal{F}^{t+2-\frac{2}{p}}\eta^2\nonumber\\
&+|p-2|(p-1)\int_{\Omega_0}\mathcal{F}^{t+1-\frac{1}{p}} |\nabla \mathcal{F}|\eta^2+2(1+|p-2|)\int_{\Omega_0}\mathcal{F}^{t+1-\frac{2}{p}} |\nabla \mathcal{F}||\nabla\eta|\eta.
\end{align}
By Cauchy's inequality, we obtain
\begin{align*}
&|p-2|(p-1)\int_{\Omega_0}\mathcal{F}^{t+1-\frac{1}{p}} |\nabla \mathcal{F}|\eta^2\\
\le&\frac{[1-(2-p)_+]t}{4}\int_{\Omega_0}\mathcal{F}^{t-\frac{2}{p}}|\nabla \mathcal{F}|^2\eta^2+\frac{(p-2)^2(p-1)^2}{[1-(2-p)_+]t}\int_{\Omega_0}\mathcal{F}^{t+2}\eta^2
\end{align*}
and
\begin{align*}
&2(1+|p-2|)\int_{\Omega_0}\mathcal{F}^{t+1-\frac{2}{p}} |\nabla \mathcal{F}||\nabla\eta|\eta\\
\le&\frac{[1-(2-p)_+]t}{4}\int_{\Omega_0}\mathcal{F}^{t-\frac{2}{p}}|\nabla \mathcal{F}|^2\eta^2+\frac{4(1+|p-2|)^2}{[1-(2-p)_+]t}\int_{\Omega_0}\mathcal{F}^{t+2-\frac{2}{p}}|\nabla \eta|^2.
\end{align*}
Substituting the above two inequalities into \eqref{4.24} and combining like terms, we have
\begin{align}\label{4.25}
&\left(\frac{[1-(2-p)_+]t}{2}-4\frac{(p-1)^2+(p-n)^2}{(n-1)p} \right)\int_{\Omega_0}\mathcal{F}^{t-\frac{2}{p}}|\nabla \mathcal{F}|^2\eta^2\nonumber\\
&+\left(\frac{p(p-1)^2}{4(n-1)}-\frac{(p-2)^2(p-1)^2}{[1-(2-p)_+]t}\right)\int_{\Omega_0}\mathcal{F}^{t+2}\eta^2\nonumber\\
\le&\left[p(n-1)\kappa+b\left\|u^{(q-p+1)\frac{2}{p}}\right\|_{L^\infty(\Omega_0)}\right]  \int_{\Omega_0}\mathcal{F}^{t+2-\frac{2}{p}}\eta^2+\frac{4(1+|p-2|)^2}{[1-(2-p)_+]t}\int_{\Omega_0}\mathcal{F}^{t+2-\frac{2}{p}}|\nabla\eta|^2.
\end{align}
Letting $t_0=t_0(n,p)$ large enough, such that for any $t>t_0$ the following two inequalities hold true.
\begin{align*}
\frac{[1-(2-p)_+]t}{2}-4\frac{(p-1)^2+(p-n)^2}{(n-1)p}>\frac{[1-(2-p)_+]t}{4},
\end{align*}
\begin{align*}
\frac{p(p-1)^2}{4(n-1)}-\frac{(p-2)^2(p-1)^2}{[1-(2-p)_+]t}\ge \frac{p(p-1)^2}{8(n-1)}.
\end{align*}
Substituting the above two inequalities into \eqref{4.25}, we finish the proof of Lemma \ref{lemma4.4}.

\end{proof}

\subsection{\texorpdfstring{$L^\infty$}{L infty}-estimates}

\begin{lemma}\label{Lemma4.5}
Let $p>1$ and $(M,g)$ be an $n$-dim $(n\ge2)$ complete manifold with $\mathrm{Ric}\ge-(n-1)\kappa$, where $\kappa$ is a non-negative constant. Assume $u$ is a positive solution to equation \eqref{new1.1} on the geodesic ball $B_{2R}(x_0)\subset M$. Then for any $l_0\in(0,1)$, there exists a positive constant ${\mathcal{C}}_{9}={\mathcal{C}}_{9}(n,p,q, l_0)$ such that the following estimate holds true
\begin{align*}
\mathop{\sup}\limits_{B_{l_0R}(x_0)}\frac{|\nabla u|^p}{u^p}\le\mathcal{C}_{9}\left[\left(\frac{1+\sqrt{\kappa}R}{R}\right)^p+\left\|u^{q-p+1}\right\|_{L^\infty(B_R(x_0))}\right].
\end{align*}
\end{lemma}

\begin{proof}
Lemma 3.2 of \cite{HSW} gives $W=|\nabla u|^{p-2}\nabla u\in W^{1,2}_{\mathrm{loc}}\cap L^\infty_{\mathrm{loc}}$. Since
$\mathcal F=|W|^{p/(p-1)}u^{-p}$, the Sobolev chain rule gives
$\mathcal F\in W^{1,2}_{\mathrm{loc}}\cap L^\infty_{\mathrm{loc}}$, as required in Theorem \ref{theorem2.6}.
By Theorem \ref{theorem2.6} and  Lemma \ref{lemma4.4}, we have
\begin{align}\label{4.26}
\mathop{\sup}\limits_{B_{l_0R}(x_0)}\mathcal{F}\le& C_{11}(l_0,n,p,q)\exp\left\{\frac{{C}_{12}(l_0,n,p,q)(1+\sqrt{\kappa}R)}{\left(1+\kappa R^2+\left\|u^{(q-p+1)\frac{2}{p}}\right\|_{L^\infty(B_R(x_0))}R^2\right)+1}\right\}\nonumber\\
&\cdot\left(\frac{1+\kappa R^2+\left\|u^{(q-p+1)\frac{2}{p}}\right\|_{L^\infty(B_R(x_0))}R^2}{R^2}\right)^{\frac{p}{2}}.
\end{align}
By simple estimates, we have
\begin{align*}
\exp\left\{\frac{{C}_{12}(l_0,n,p,q)(1+\sqrt{\kappa}R)}{\left(1+\kappa R^2+\left\|u^{(q-p+1)\frac{2}{p}}\right\|_{L^\infty(B_R(x_0))}R^2\right)+1}{}\right\}\le C_{13}(l_0,n,p,q)
\end{align*}
and
\begin{align*}
&\left(\frac{1+\kappa R^2+\left\|u^{(q-p+1)\frac{2}{p}}\right\|_{L^\infty(B_R(x_0))}R^2}{R^2}\right)^{\frac{p}{2}}\le C_{14}(p)\left[\left(\frac{1+\sqrt{\kappa}R}{R}\right)^p+\left\|u^{q-p+1}\right\|_{L^\infty(B_R(x_0))}\right].
\end{align*}
Substituting the above two inequalities into \eqref{4.26}, we finish the proof of Lemma \ref{Lemma4.5}.
\end{proof}

\section{The \texorpdfstring{$L^\infty$-}{L infty} estimate for \texorpdfstring{$u^{q-p+1}$}{u^{q-p+1}} }

In this section, we are going to derive the $L^\infty$-estimate of $u^{q-p+1}$.

\subsection{Point-wise estimate}

Suppose $1<p<n$ and
\begin{align}\label{5.1}
p-1<q<\frac{np}{n-p}-1.
\end{align}
For any positive solution $u$ to \eqref{new1.1}, if we take
\begin{align}\label{5.2}
\omega=\left(\frac{p}{q-p+1}\right)^\frac{p-1}{p}u^{-\frac{q-p+1}{p}},
\end{align}
then we have
\begin{align}\label{5.3}
    \Delta_p\omega=\frac{(p-1)na}{p}\omega^{-1}|\nabla\omega|^p+\omega^{-1},
\end{align}
where
\begin{align}\label{5.4}
    a=\frac{(q+1)p}{(q-p+1)n}.
\end{align}
Furthermore, we can know that $a>1$. Let $\widetilde f=|\nabla\omega|^2$ and $\textbf{W}=\widetilde{f}^{\frac{p}{2}-1}\nabla\omega$, then for each $\textbf{X}\in TM$ we define
\begin{align}\label{5.5}
    \mathcal{A}_p(\textbf{X})=\textbf{X}+(p-2)\widetilde{f}^{-1}\langle\textbf{X},\nabla\omega\rangle\nabla\omega
\end{align}
and
\begin{align}\label{5.6}
    E(\textbf{X})=\nabla_\textbf{X}\textbf{W}-\frac{\Delta_p\omega}{n}\textbf{X}.
\end{align}

\begin{lemma}\label{lemma5.2}
Let $1<p< n$ and $(M,g)$ be an $n$-dim $(n\ge2)$ complete manifold. Assume $q$ satisfies \eqref{5.1} and $\omega$ is a positive solution of \eqref{5.3}. The following identity holds pointwise in $\{x\in\Omega:\widetilde{f}\neq0\}$:
\begin{align}\label{5.7}
&\frac{1}{n(p-1)a}\omega^{(n-1)a}\mathrm{div}\left\{\omega^{(2-n)a}\widetilde f^{\frac{p}{2}-1}\mathcal{A}_p\left[\nabla\left(\omega^{1-a}\Delta_p \omega\right)\right]\right\}\nonumber\\
=&tr E^2+\mathrm{Ric}(\textbf{W},\textbf{W})+\frac{n-1}{n}(a-1)\omega^{-1}\widetilde f^{\frac{p}{2}}\Delta_p\omega.
\end{align}
\end{lemma}

\begin{proof}
Direct computation shows that
\begin{align*}
E(\textbf{W})=&\nabla_\textbf{W}\textbf{W}-\frac{\Delta_p\omega}{n}\textbf{W}=\widetilde{f}^{\frac{p}{2}-1}\left[\nabla_{\nabla\omega}\left(\widetilde{f}^{\frac{p}{2}-1}\nabla\omega\right)-\frac{\Delta_p\omega}{n}\nabla\omega\right]\nonumber\\
=&\widetilde{f}^{\frac{p}{2}-1}\left[\widetilde{f}^{\frac{p}{2}-1}\nabla_{\nabla\omega}\nabla\omega+\left(\frac{p}{2}-1\right)\widetilde{f}^{\frac{p}{2}-2}\langle\nabla\widetilde{f},\nabla\omega\rangle\nabla\omega-\frac{\Delta_p\omega}{n}\nabla\omega\right]\\
=&\frac{1}{p}\widetilde{f}^{\frac{p}{2}-1}\left[\nabla \widetilde{f}^\frac{p}{2}+\left(p-2\right)\widetilde{f}^{-1}\langle\nabla\widetilde{f}^\frac{p}{2},\nabla\omega\rangle\nabla\omega-\frac{p}{n}\Delta_p\omega\nabla\omega\right]\\
=&\frac{1}{p}\widetilde{f}^{\frac{p}{2}-1}\left[\mathcal{A}_p\left(\nabla \widetilde{f}^{\frac{p}{2}}\right)-\frac{p}{n}\Delta_p\omega\nabla\omega\right].
\end{align*}
Substituting \eqref{5.3} into the above equality, we obtain
\begin{align*}
E(\textbf{W})=\frac{1}{p}\widetilde{f}^{\frac{p}{2}-1}\left[\mathcal{A}_p\left(\nabla \widetilde{f}^{\frac{p}{2}}\right)-(p-1)a\omega^{-1}\widetilde{f}^\frac{p}{2}\nabla\omega-\frac{p}{n}\omega^{-1}\nabla\omega\right].
\end{align*}
By \eqref{5.5}, we have
\begin{align*}
\mathcal{A}_p(\nabla\omega)=(p-1)\nabla\omega.
\end{align*}
Combining the above two equalities, we have
\begin{align}\label{5.8}
E(\textbf{W})=&\frac{1}{p}\widetilde{f}^{\frac{p}{2}-1}\mathcal{A}_p\left(\nabla \widetilde{f}^{\frac{p}{2}}-a\omega^{-1}\widetilde{f}^\frac{p}{2}\nabla\omega-\frac{p}{n(p-1)}\omega^{-1}\nabla\omega\right)\nonumber\\
=&\frac{1}{p}\widetilde{f}^{\frac{p}{2}-1}\mathcal{A}_p\left[\nabla \left(\omega^{-a}\widetilde{f}^{\frac{p}{2}}+\frac{p}{n(p-1)a}\omega^{-a}\right)\right]\cdot\omega^a.
\end{align}
By \eqref{5.3}, we have
\begin{align}\label{5.9}
\frac{p}{n(p-1)a}\omega^{1-a}\Delta_p\omega=\omega^{-a}\widetilde{f}^{\frac{p}{2}}+\frac{p}{n(p-1)a}\omega^{-a}.
\end{align}
Substituting \eqref{5.9} into \eqref{5.8}, we obtain
\begin{align}\label{5.10}
E(\textbf{W})=\frac{1}{n(p-1)a}\omega^a\widetilde{f}^{\frac{p}{2}-1}\mathcal{A}_p\left[\nabla\left(\omega^{1-a}\Delta_p\omega\right)\right].
\end{align}
Then we choose a local orthonormal tangent frame $\{\widetilde e_1,\widetilde{e}_2,\cdots, \widetilde{e}_n\}$ with the properties $\nabla\widetilde{e}_i=0$ at a considering point. Direct computation shows that
\begin{align}\label{5.11}
    \mathrm{div}\left[E(\textbf{W})\right]=&\mathrm{div}\left(\nabla_\textbf{W}\textbf{W}-\frac{\Delta_p\omega}{n}\textbf{W}\right)=\left\langle\nabla_{\widetilde{e}_i}\nabla_\textbf{W}\textbf{W},\widetilde{e}_i\right\rangle-\frac{1}{n}\left\langle\nabla_{\widetilde{e}_i}\left(\Delta_p\omega\textbf{W}\right),\widetilde{e}_i\right\rangle\nonumber\\
    =&\mathrm{Ric}(\textbf{W},\textbf{W})+\langle\nabla_{\textbf{W}}\nabla_{\widetilde{e}_i}\textbf{W},\widetilde{e}_i\rangle+\left\langle\nabla_{\nabla_{\widetilde{e}_i}\textbf{W}}\textbf{W},\widetilde{e}_i\right\rangle\nonumber\\
    &-\frac{1}{n}\left\langle\nabla\Delta_p\omega,\widetilde{e}_i\right\rangle\langle\textbf{W},\widetilde{e}_i\rangle-\frac{1}{n}\Delta_p\omega\left\langle\nabla_{\widetilde{e}_i}\textbf{W},\widetilde{e}_i\right\rangle\nonumber\\
    =&\mathrm{Ric}(\textbf{W},\textbf{W})+\langle\nabla_{\textbf{W}}\nabla_{\widetilde{e}_i}\textbf{W},\widetilde{e}_i\rangle+\left\langle\nabla_{\nabla_{\widetilde{e}_i}\textbf{W}}\textbf{W},\widetilde{e}_i\right\rangle-\frac{1}{n}\left\langle\nabla\Delta_p\omega,\textbf{W}\right\rangle-\frac{1}{n}(\Delta_p\omega)^2\nonumber\\
    =&\mathrm{Ric}(\textbf{W},\textbf{W})+\textbf{W}\langle\nabla_{\widetilde{e}_i}\textbf{W},\widetilde{e}_i\rangle+trE^2-\frac{1}{n}\left\langle\nabla\Delta_p\omega,\textbf{W}\right\rangle\nonumber\\
    =&\mathrm{Ric}(\textbf{W},\textbf{W})+trE^2+\frac{n-1}{n}\left\langle\nabla\Delta_p\omega,\textbf{W}\right\rangle\nonumber\\
    =&\mathrm{Ric}(\textbf{W},\textbf{W})+trE^2+\frac{n-1}{n}\omega^{a-1}\left\langle\nabla(\omega^{1-a}\Delta_p\omega),\textbf{W}\right\rangle+\frac{n-1}{n}(a-1)\omega^{-1}\widetilde{f}^\frac{p}{2}\Delta_p\omega.
\end{align}
Substituting \eqref{5.10} into \eqref{5.11}, we arrive at
\begin{align*}
    &\frac{1}{n(p-1)a}\mathrm{div}\left\{\omega^a\widetilde{f}^{\frac{p}{2}-1}\mathcal{A}_p\left[\nabla\left(\omega^{1-a}\Delta_p\omega\right)\right]\right\}\nonumber\\
    =&\mathrm{Ric}(\textbf{W},\textbf{W})+trE^2+\frac{n-1}{n}\omega^{a-1}\left\langle\nabla(\omega^{1-a}\Delta_p\omega),\textbf{W}\right\rangle+\frac{n-1}{n}(a-1)\omega^{-1}\widetilde{f}^\frac{p}{2}\Delta_p\omega.
\end{align*}
Since
\begin{align*}
    &\frac{1}{n(p-1)a}\omega^{(n-1)a}\mathrm{div}\left\{\omega^{(2-n)a}\widetilde{f}^{\frac{p}{2}-1}\mathcal{A}_p\left[\nabla\left(\omega^{1-a}\Delta_p\omega\right)\right]\right\}\nonumber\\
    =&\frac{1}{n(p-1)a}\mathrm{div}\left\{\omega^a\widetilde{f}^{\frac{p}{2}-1}\mathcal{A}_p\left[\nabla\left(\omega^{1-a}\Delta_p\omega\right)\right]\right\}-\frac{n-1}{n}\omega^{a-1}\left\langle\nabla(\omega^{1-a}\Delta_p\omega),\textbf{W}\right\rangle,
\end{align*}
we obtain
\begin{align*}
&\frac{1}{n(p-1)a}\omega^{(n-1)a}\mathrm{div}\left\{\omega^{(2-n)a}\widetilde f^{\frac{p}{2}-1}\mathcal{A}_p\left[\nabla\left(\omega^{1-a}\Delta_p \omega\right)\right]\right\}\nonumber\\
=&tr E^2+\mathrm{Ric}(\textbf{W},\textbf{W})+\frac{n-1}{n}(a-1)\omega^{-1}\widetilde f^{\frac{p}{2}}\Delta_p\omega.
\end{align*}
Therefore, we complete the proof of Lemma \ref{lemma5.2}.

\end{proof}

By Lemma \ref{lemma5.2} and Kato's inequality \eqref{5.18}, we can achieve the following inequality.

\begin{lemma}\label{lemma5.3}
Let $1<p< n$ and $(M,g)$ be an $n$-dim $(n\ge2)$ complete manifold with $\mathrm{Ric}\ge-(n-1)\kappa$, where $\kappa$ is a non-negative constant. Assume $q$ satisfies \eqref{5.1} and $u$ is a positive solution of \eqref{new1.1}. Denote
$$P=\omega^{1-a}\Delta_p\omega=\omega^{p-a}\left(\frac{(p-1)na}{p}|\nabla\ln\omega|^p+\omega^{-p}\right),$$
where $\omega$ is defined in \eqref{5.2}. Then, for any $\tau>\frac{n-p}{(n-1)p}$, the following inequality holds in distribution sense:
\begin{align}\label{5.12}
&\mathrm{div}\left[\omega^{(2-n)a}\widetilde f^{\frac{p}{2}-1}\mathcal{A}_p\left(\nabla P^\tau\right)\right]\nonumber\\
\ge&-n(n-1)(p-1)a\tau\kappa\omega^{(1-n)a}\widetilde{f}^{p-1}P^{\tau-1}+(n-1)(p-1)a(a-1)\tau\omega^{(2-n)a-2}\widetilde{f}^{\frac{p}{2}}P^{\tau}\nonumber\\
&+\tau\omega^{(2-n)a}\left[\left(\tau-\frac{n-p}{(n-1)p}\right)\widetilde{f}^{\frac{p}{2}}+\frac{1}{(n-1)a}\right]\widetilde{f}^{-1}P^{\tau-2}\langle\mathcal{A}_p(\nabla P),\nabla P\rangle.
\end{align}
The vector field inside the divergence is understood as the $L^2_{loc}$ extension constructed in the proof. The last integrand is extended by zero on $\{\nabla\omega=0\}$.
\end{lemma}

\begin{proof}
Let $\{{e}_1, {e}_2, \cdots, {e}_n\}$ be an orthonormal frame at $x\in\{x\in\Omega: \widetilde{f}\neq  0\}$, such that ${e}_1=\frac{\nabla \omega}{|\nabla \omega|}$. Then, we have
\begin{align*}
\Delta_p\omega=(p-2)\widetilde{f}^{\frac{p}{2}-1}\omega_{11}+\widetilde{f}^{\frac{p}{2}-1}\sum\limits_{i=1}^n\omega_{ii}.
\end{align*}
Denote
\begin{align*}
z_{1}=(p-1)\omega_{11},\quad z_i=\omega_{ii}~(i=2,\cdots,n)
\end{align*}
and
\begin{align*}
\overline{z}=\frac{1}{n}\sum\limits_{i=1}^nz_i.
\end{align*}
Then we have
\begin{align}\label{5.13}
\Delta_p\omega=n\widetilde{f}^{\frac{p}{2}-1}\overline{z}.
\end{align}
By $\mathrm{div}\textbf{W}=\Delta_p\omega$ and \eqref{5.6}, we obtain
\begin{align}\label{5.14}
trE^2=\langle E(E(e_i)),e_i\rangle=\langle E(e_i),e_j\rangle\langle E(e_j),e_i\rangle=\langle\nabla_{e_i}\textbf{W},e_j\rangle\langle\nabla_{e_j}\textbf{W},e_i\rangle-\frac{1}{n}\left(\Delta_p\omega\right)^2.
\end{align}
Direct computation shows that
\begin{align}\label{5.15}
\nabla_{e_i}\textbf{W}=&\nabla_{e_i}\left(\widetilde{f}^{\frac{p}{2}-1}\nabla\omega\right)=\left(\frac{p}{2}-1\right)\widetilde{f}^{\frac{p}{2}-2}\langle\nabla\widetilde{f},e_i\rangle\nabla\omega+\widetilde{f}^{\frac{p}{2}-1}\nabla_{e_i}\nabla\omega\nonumber\\
=&(p-2)\widetilde{f}^{\frac{p}{2}-1}\langle\nabla_{e_1}\nabla\omega,e_i\rangle e_1+\widetilde{f}^{\frac{p}{2}-1}\langle\nabla_{e_i}\nabla\omega,e_l\rangle e_l\nonumber\\
=&(p-2)\widetilde{f}^{\frac{p}{2}-1}\omega_{1i} e_1+\widetilde{f}^{\frac{p}{2}-1}\omega_{il}e_l=(p-1)\widetilde{f}^{\frac{p}{2}-1}\omega_{1i} e_1+\widetilde{f}^{\frac{p}{2}-1}\sum\limits_{l=2}^n\omega_{il}e_l.
\end{align}
Substituting \eqref{5.13} and \eqref{5.15} into \eqref{5.14}, we obtain
\begin{align}\label{5.16}
trE^2=&\widetilde{f}^{p-2}\left[(p-1)\omega_{1i}\delta_{1j}+\sum\limits_{l=2}^n\omega_{il}\delta_{lj}\right]\left[(p-1)\omega_{1j}\delta_{1i}+\sum\limits_{k=2}^n\omega_{jk}\delta_{ki}\right]-n\widetilde{f}^{p-2}\overline{z}^2\nonumber\\
=&\widetilde{f}^{p-2}\left[z_1^2+2(p-1)\sum_{l=2}^n\omega_{1l}^2+\sum_{i,j=2}^n\omega_{ij}^2-n\overline{z}^2\right]\nonumber\\
=&\widetilde{f}^{p-2}\left[\sum_{i=1}^nz_i^2-n\overline{z}^2+2(p-1)\sum_{l=2}^n\omega_{1l}^2+2\sum_{2\le i<j\le n}\omega_{ij}^2\right]\nonumber\\
=&\widetilde{f}^{p-2}\left[\sum_{i=1}^n(z_i-\overline{z})^2+2(p-1)\sum_{l=2}^n\omega_{1l}^2+2\sum_{2\le i<j\le n}\omega_{ij}^2\right]\nonumber\\
\ge&\widetilde{f}^{p-2}\left[\sum_{i=1}^n(z_i-\overline{z})^2+2(p-1)\sum_{l=2}^n\omega_{1l}^2\right].
\end{align}
By Cauchy's inequality, we have
    \begin{align}\label{5.17}
        \sum_{i=1}^n(z_i-\overline{z})^2=(z_1-\overline{z})^2+\sum_{i=2}^n(z_i-\overline{z})^2\ge (z_1-\overline{z})^2+\frac{1}{n-1}\left[\sum_{i=2}^n(z_i-\overline{z})\right]^2=\frac{n}{n-1}(z_1-\overline{z})^2.
    \end{align}
    Substituting \eqref{5.17} into \eqref{5.16}, we arrive at
    \begin{align}\label{5.18}
        trE^2\ge\widetilde{f}^{p-2}\left[\frac{n}{n-1}(z_1-\overline{z})^2+2(p-1)\sum_{l=2}^n\omega_{1l}^2\right].
    \end{align}
    By \eqref{5.6}, we have
    \begin{align*}
        E(e_1)=&\nabla_{e_1}\textbf{W}-\frac{\Delta_p\omega}{n}e_1=\nabla_{e_1}\left({\widetilde{f}^{\frac{p}{2}-1}\nabla\omega}\right)-\widetilde{f}^{\frac{p}{2}-1}\overline{z}e_1\nonumber\\
        =&\left(\frac{p}{2}-1\right)\widetilde{f}^{\frac{p}{2}-2}\left\langle\nabla\widetilde{f},e_1\right\rangle\nabla\omega+\widetilde{f}^{\frac{p}{2}-1}\nabla_{e_1}\nabla\omega-\widetilde{f}^{\frac{p}{2}-1}\overline{z}e_1\nonumber\\
        =&(p-2)\widetilde{f}^{\frac{p}{2}-1}\left\langle\nabla_{e_1}\nabla\omega,e_1\right\rangle e_1+\widetilde{f}^{\frac{p}{2}-1}\left\langle\nabla_{e_1}\nabla\omega,e_j\right\rangle e_j-\widetilde{f}^{\frac{p}{2}-1}\overline{z}e_1\nonumber\\
        =&\widetilde{f}^{\frac{p}{2}-1}\left[(p-1)\omega_{11}e_1+\sum_{j=2}^n\omega_{1j}e_j-\overline{z}e_1\right]=\widetilde{f}^{\frac{p}{2}-1}\left[(z_1-\overline{z})e_1+\sum_{j=2}^n\omega_{1j}e_j\right].
    \end{align*}
Hence, we obtain
\begin{align}\label{5.19}
   E(e_1)=\widetilde{f}^{\frac{p}{2}-1}\left[(z_1-\overline{z})e_1+\sum_{j=2}^n\omega_{1j}e_j\right].
\end{align}
By $\frac{n}{n-1}\le2$, \eqref{5.5} and \eqref{5.19}, we have
\begin{align}\label{5.20}
\frac{n(p-1)}{n-1}\left\langle\mathcal{A}_p^{-1}\left[E(e_1)\right],E(e_1)\right\rangle=&\frac{n(p-1)}{n-1}\widetilde{f}^{p-2}\left[\frac{1}{p-1}(\overline{z}-z_1)^2+\sum_{j=2}^n\omega_{1j}^2\right]\nonumber\\
=&\widetilde{f}^{p-2}\left[\frac{n}{n-1}(\overline{z}-z_1)^2+\frac{n(p-1)}{n-1}\sum_{j=2}^n\omega_{1j}^2\right]\nonumber\\
\le&\widetilde{f}^{p-2}\left[\frac{n}{n-1}(z_1-\overline{z})^2+2(p-1)\sum_{l=2}^n\omega_{1l}^2\right].
\end{align}
Substituting \eqref{5.20} into \eqref{5.18}, we obtain
\begin{align}\label{5.21}
    trE^2\ge\frac{n(p-1)}{n-1}\left\langle\mathcal{A}_p^{-1}\left[E(e_1)\right],E(e_1)\right\rangle.
\end{align}
By $\textbf{W}=\widetilde{f}^{\frac{p-1}{2}}e_1$ and \eqref{5.10}, we have
\begin{align}\label{5.22}
    E(e_1)=\frac{1}{n(p-1)a}\omega^a\widetilde{f}^{-\frac{1}{2}}\mathcal{A}_p\left[\nabla\left(\omega^{1-a}\Delta_p\omega\right)\right].
\end{align}
Substituting \eqref{5.22} into \eqref{5.21}, we obtain
\begin{align}\label{5.23}
    trE^2\ge\frac{1}{(n-1)n(p-1)a^2}\omega^{2a}\widetilde{f}^{-1}\left\langle\mathcal{A}_p\left[\nabla\left(\omega^{1-a}\Delta_p\omega\right)\right],\nabla\left(\omega^{1-a}\Delta_p\omega\right)\right\rangle.
\end{align}
Substituting \eqref{5.23} into \eqref{5.7}, we have
\begin{align*}
     &\frac{1}{n(p-1)a}\omega^{(n-1)a}\mathrm{div}\left\{\omega^{(2-n)a}\widetilde f^{\frac{p}{2}-1}\mathcal{A}_p\left[\nabla\left(\omega^{1-a}\Delta_p \omega\right)\right]\right\}\nonumber\\
        \ge&\frac{1}{(n-1)n(p-1)a^2}\omega^{2a}\widetilde{f}^{-1}\left\langle\mathcal{A}_p\left[\nabla\left(\omega^{1-a}\Delta_p\omega\right)\right],\nabla\left(\omega^{1-a}\Delta_p\omega\right)\right\rangle\nonumber\\
        &+\mathrm{Ric}(\textbf{W},\textbf{W})+\frac{n-1}{n}(a-1)\omega^{-1}\widetilde f^{\frac{p}{2}}\Delta_p\omega.
\end{align*}
By $\mathrm{Ric}\ge-(n-1)\kappa$ and $P=\omega^{1-a}\Delta_p\omega$, we arrive at
\begin{align*}
    &\frac{1}{n(p-1)a}\omega^{(n-1)a}\mathrm{div}\left[\omega^{(2-n)a}\widetilde f^{\frac{p}{2}-1}\mathcal{A}_p\left(\nabla P\right)\right]\nonumber\\
        \ge&\frac{1}{(n-1)n(p-1)a^2}\omega^{2a}\widetilde{f}^{-1}\left\langle\mathcal{A}_p\left(\nabla P\right),\nabla P\right\rangle-(n-1)\kappa\widetilde{f}^{p-1}+\frac{n-1}{n}(a-1)\omega^{a-2}\widetilde f^{\frac{p}{2}}P.
\end{align*}
Consequently, for all $\tau>0$, we have
\begin{align*}
    &\frac{1}{n(p-1)a}\omega^{(n-1)a}\mathrm{div}\left[\omega^{(2-n)a}\widetilde f^{\frac{p}{2}-1}\mathcal{A}_p\left(\nabla P^\tau\right)\right]\nonumber\\
    =&\frac{\tau}{n(p-1)a}\omega^{(n-1)a}\mathrm{div}\left[\omega^{(2-n)a}\widetilde f^{\frac{p}{2}-1}P^{\tau-1}\mathcal{A}_p\left(\nabla P\right)\right]\nonumber\\
     =&\frac{\tau}{n(p-1)a}\omega^{(n-1)a}P^{\tau-1}\mathrm{div}\left[\omega^{(2-n)a}\widetilde f^{\frac{p}{2}-1}\mathcal{A}_p\left(\nabla P\right)\right]+\frac{\tau(\tau-1)}{n(p-1)a}\omega^a\widetilde{f}^{\frac{p}{2}-1}P^{\tau-2}\langle\mathcal{A}_p(\nabla P),\nabla P\rangle\nonumber\\
     \ge&\tau P^{\tau-1}\left[\frac{1}{(n-1)n(p-1)a^2}\omega^{2a}\widetilde{f}^{-1}\left\langle\mathcal{A}_p\left(\nabla P\right),\nabla P\right\rangle-(n-1)\kappa\widetilde{f}^{p-1}+\frac{n-1}{n}(a-1)\omega^{a-2}\widetilde f^{\frac{p}{2}}P\right]\nonumber\\
     &+\frac{\tau(\tau-1)}{n(p-1)a}\omega^a\widetilde{f}^{\frac{p}{2}-1}P^{\tau-2}\langle\mathcal{A}_p(\nabla P),\nabla P\rangle\nonumber\\
     =&\tau \widetilde{f}^{p-1}P^{\tau-1}\left[\frac{n-1}{n}(a-1)\omega^{a-2}\widetilde f^{1-\frac{p}{2}}P-(n-1)\kappa\right]\nonumber\\
     &+\frac{\tau}{n(p-1)a}\omega^a P^{\tau-2}\left[\left(\tau-\frac{n-p}{(n-1)p}\right)\widetilde{f}^{\frac{p}{2}}+\frac{1}{(n-1)a}\right]\widetilde{f}^{-1}\langle\mathcal{A}_p(\nabla P),\nabla P\rangle.
\end{align*}
This proves \eqref{5.12} on the regular set.

It remains to identify the global distribution. According to the Corollary 1.7 of \cite{ACF}, the measure of critical set $\{x\in\Omega:|\nabla u|=0\}=\{x\in\Omega:|\nabla \omega|=0\}$ is zero.  By the structure of $P$, we can know that $P^{\tau-1}\in W_{loc}^{1,2}\cap L^\infty_{loc}$ and $\inf P>0$ on any compact set. Notice that
$$E\in L^2_{loc},\quad \textbf{W}\in W^{1,2}_{loc}\cap L^{\infty}_{loc}\quad and\quad |E(\textbf{W})|\le|E||\textbf{W}|.$$
For details of the proof of the above conclusion, see Lemma 3.2 in \cite{HSW}. Then we define
\begin{align*}
    \omega^{(2-n)a}\widetilde f^{\frac{p}{2}-1}\mathcal{A}_p\left(\nabla P\right):=n(p-1)a\omega^{(1-n)a}E(\textbf{W})
\end{align*}
on the critical set. The right hand side belongs to $L_{loc}^2$, agrees with the regular set expression by \eqref{5.10}, and therefore defines an $L^2_{loc}$ extension of the vector field, unique up to equality almost everywhere. To pass the differential inequality to distributions, test it on the regular set with $\varphi\chi_\varepsilon(|\mathbf W|)$, where $\varphi\ge0$ is smooth and compactly supported, and $\chi_\varepsilon$ is a smooth cutoff that vanishes for $|\mathbf W|\le\varepsilon$, equals $1$ for $|\mathbf W|\ge2\varepsilon$, and satisfies $|\nabla\chi_\varepsilon(|\mathbf W|)|\le C\varepsilon^{-1}|\nabla\mathbf W|$. Since $|E(\mathbf W)|\le |E|\,|\mathbf W|$ and $\mathbf W\in W^{1,2}_{loc}$, the cutoff error is bounded by
$$C\int_{supp\phi\cap\{\varepsilon<|\mathbf W|<2\varepsilon\}}|E|\,|\nabla\mathbf W|\longrightarrow0$$
by Cauchy--Schwarz and the absolute continuity of the $L^2$ integrals. The remaining terms converge by their stated $L^1_{loc}$ bounds. At a regular point, \eqref{5.10} gives
$$\mathcal{A}_p\left(\nabla P\right)=n(p-1)a\omega^{-a}\widetilde{f}^{1-\frac{p}{2}}E(\textbf{W});$$
uniform ellipticity of $\mathcal{A}_p$ and $|E(\textbf{W})|\le|E||\textbf{W}|$ therefore yield
$$\widetilde{f}^{-1}\langle\mathcal{A}_p(\nabla P),\nabla P\rangle\le C\omega^{-2a}|E|^2\in L_{loc}^1.$$
We define the left hand to be zero on the critical set. Since that set is measure zero, the $L^1_{loc}$ class is independent of this choice. Combining above, we finish the proof of Lemma \ref{lemma5.3}.

\end{proof}

\subsection{Integral estimate}

\begin{lemma}\label{lemma5.4}
Let $1<p< n$ and $(M,g)$ be an $n$-dim $(n\ge2)$ complete manifold with $\mathrm{Ric}\ge-(n-1)\kappa$, where $\kappa$ is a non-negative constant. Assume $q$ satisfies \eqref{5.1} and $u$ is a positive solution of \eqref{new1.1}. Then, for any $$ \max\left\{\frac{n-p}{(n-1)p},~\frac{n-p}{p}\right\}<\tau<\frac{n-p}{p-1},$$
the following integral inequality holds true
\begin{align}\label{5.24}
&\int_\Omega \omega^{(2-n-\tau)a-2}\eta^\gamma+\int_\Omega\omega^{(2-n-\tau)a-2}\widetilde{f}^{\frac{p}{2}(\tau+1)}\eta^\gamma\nonumber\\
\le& \mathcal{C}_{10}(n,p,q,\gamma,\tau)\int_\Omega\left(|\nabla\eta|+\sqrt{\kappa}\eta\right)^{(n-2+\tau)a+2}\eta^{\gamma-(n-2+\tau)a-2},
\end{align}
where $a$ is defined in \eqref{5.4}, $\gamma>(n-2)a+a\tau+2$, $0\le\eta\in C_c^\infty(\Omega)$ and $\omega$ is defined in \eqref{5.2}. Furthermore, it is worth to mention that
\begin{align}\label{range}
n<(\tau+1)p<(n-2+\tau)a+2.
\end{align}
\end{lemma}

\begin{proof}
Now we choose a test function $\eta^\gamma$, where $0\le\eta\in C_c^\infty(\Omega)$ and $\gamma>(n-2)a+a\tau+2$. Then, we multiply the both sides of \eqref{5.12} by $\eta^\gamma$, and integrate the obtained inequality over $\Omega$, by a direct computation, we obtain
\begin{align}\label{5.26*}
&(n-1)(p-1)a(a-1)\tau\int_\Omega\omega^{(2-n)a-2}\widetilde{f}^{\frac{p}{2}}P^{\tau}\eta^\gamma\nonumber\\
&+\tau\int_\Omega\omega^{(2-n)a}\left[\left(\tau-\frac{n-p}{(n-1)p}\right)\widetilde{f}^{\frac{p}{2}}+\frac{1}{(n-1)a}\right]
\widetilde{f}^{-1}P^{\tau-2}\langle\mathcal{A}_p(\nabla P),\nabla P\rangle\eta^\gamma\nonumber\\
\le&n(n-1)(p-1)a\tau\kappa\int_\Omega\omega^{(1-n)a}\widetilde{f}^{p-1}P^{\tau-1}\eta^\gamma\nonumber\\
&-\tau\gamma\int_{\Omega}\omega^{(2-n)a}\widetilde f^{\frac{p}{2}-1}P^{\tau-1}\left[\langle\nabla P,\nabla\eta\rangle+(p-2)\widetilde{f}^{-1}\langle\nabla P,\nabla\omega\rangle\langle\nabla\omega,\nabla\eta\rangle\right]\eta^{\gamma-1}.
\end{align}
It is easy to see that
\begin{align*}
&\tau\int_\Omega\omega^{(2-n)a}\left[\left(\tau-\frac{n-p}{(n-1)p}\right)\widetilde{f}^{\frac{p}{2}}+\frac{1}{(n-1)a}\right]
\widetilde{f}^{-1}P^{\tau-2}\langle\mathcal{A}_p(\nabla P),\nabla P\rangle\eta^\gamma\nonumber\\
=&\tau\int_\Omega\omega^{(2-n)a}\left[\left(\tau-\frac{n-p}{(n-1)p}\right)\widetilde{f}^{\frac{p}{2}}+\frac{1}{(n-1)a}\right]
\widetilde{f}^{-1}P^{\tau-2}\left[|\nabla P|^2+(p-2)\widetilde{f}^{-1}\langle\nabla P,\nabla\omega\rangle^2\right]\eta^\gamma\nonumber\\
\ge&\tau[1-(2-p)_+]\int_\Omega\omega^{(2-n)a}\left[\left(\tau-\frac{n-p}{(n-1)p}\right)\widetilde{f}^{\frac{p}{2}}+\frac{1}{(n-1)a}\right]
\widetilde{f}^{-1}P^{\tau-2}|\nabla P|^2\eta^\gamma\nonumber\\
\ge&C_{15}(n,p,q,\tau)\int_\Omega \omega^{(3-n)a}\widetilde{f}^{-1}P^{\tau-1}|\nabla P|^2\eta^\gamma
\end{align*}
and
\begin{align*}
&-\tau\gamma\int_{\Omega}\omega^{(2-n)a}\widetilde f^{\frac{p}{2}-1}P^{\tau-1}\left[\langle\nabla P,\nabla\eta\rangle+(p-2)\widetilde{f}^{-1}\langle\nabla P,\nabla\omega\rangle\langle\nabla\omega,\nabla\eta\rangle\right]\eta^{\gamma-1}\\
\le&\tau\gamma(1+|p-2|)\int_{\Omega}\omega^{(2-n)a}\widetilde f^{\frac{p}{2}-1}P^{\tau-1}|\nabla P||\nabla\eta|\eta^{\gamma-1}.
\end{align*}
Substituting the above two inequalities into \eqref{5.26*}, we have
\begin{align*}
&(n-1)(p-1)a(a-1)\tau\int_\Omega\omega^{(2-n)a-2}\widetilde{f}^{\frac{p}{2}}P^{\tau}\eta^\gamma+C_{15}(n,p,q,\tau)\int_\Omega \omega^{(3-n)a}\widetilde{f}^{-1}P^{\tau-1}|\nabla P|^2\eta^\gamma\nonumber\\
\le&n(n-1)(p-1)a\tau\kappa\int_\Omega\omega^{(1-n)a}\widetilde{f}^{p-1}P^{\tau-1}\eta^\gamma\nonumber\\
&+\tau\gamma(1+|p-2|)\int_{\Omega}\omega^{(2-n)a}\widetilde f^{\frac{p}{2}-1}P^{\tau-1}|\nabla P||\nabla\eta|\eta^{\gamma-1}.
\end{align*}
Let
$$C_{16}(n,p,q,\tau,\gamma)=\frac{n(n-1)(p-1)a\tau+\tau\gamma(1+|p-2|)}{\min\left\{(n-1)(p-1)a(a-1)\tau,~C_{15}\right\}},$$
we obtain
\begin{align}\label{5.25}
&\int_\Omega\omega^{(2-n)a-2}\widetilde{f}^{\frac{p}{2}}P^{\tau}\eta^\gamma+\int_\Omega \omega^{(3-n)a}\widetilde{f}^{-1}P^{\tau-1}|\nabla P|^2\eta^\gamma\nonumber\\
\le&C_{16}\kappa\int_\Omega\omega^{(1-n)a}\widetilde{f}^{p-1}P^{\tau-1}\eta^\gamma+C_{16}\int_{\Omega}\omega^{(2-n)a}\widetilde f^{\frac{p}{2}-1}P^{\tau-1}|\nabla P||\nabla\eta|\eta^{\gamma-1}.
\end{align}
By Cauchy's inequality, we have
\begin{align*}
&C_{16}\int_{\Omega}\omega^{(2-n)a}\widetilde f^{\frac{p}{2}-1}P^{\tau-1}|\nabla P||\nabla\eta|\eta^{\gamma-1}\nonumber\\
\le&\int_\Omega \omega^{(3-n)a}\widetilde{f}^{-1}P^{\tau-1}|\nabla P|^2\eta^\gamma+\frac{C_{16}^2}{4}\int_\Omega \omega^{(1-n)a}\widetilde{f}^{p-1}P^{\tau-1}|\nabla\eta|^2\eta^{\gamma-2}.
\end{align*}
Substituting the above inequality into \eqref{5.25}, we obtain
\begin{align}\label{5.26}
\int_\Omega\omega^{(2-n)a-2}\widetilde{f}^{\frac{p}{2}}P^{\tau}\eta^\gamma\le& C_{16}\kappa\int_\Omega\omega^{(1-n)a}\widetilde{f}^{p-1}P^{\tau-1}\eta^\gamma+\frac{C_{16}^2}{4}\int_\Omega \omega^{(1-n)a}\widetilde{f}^{p-1}P^{\tau-1}|\nabla\eta|^2\eta^{\gamma-2}\nonumber\\
\le&\frac{C_{16}(C_{16}+4)}{4}\int_\Omega\omega^{(1-n)a}\widetilde{f}^{p-1}P^{\tau-1}\left(\sqrt{\kappa}\eta+|\nabla\eta|\right)^2\eta^{\gamma-2}.
\end{align}
Since
\begin{align}\label{Pv}
P=\omega^{-a}\left(\frac{(p-1)na}{p}\widetilde{f}^\frac{p}{2}+1\right),
\end{align}
we have
\begin{align}\label{5.27}
\widetilde{f}^{p-1}P^{\tau-1}\le\left[\left(\frac{(p-1)na}{p}\right)^{\tau-1}+1\right]\omega^{-a(\tau-1)}\widetilde{f}^{p-1}
\left(1+\widetilde{f}^{\frac{p}{2}}\right)^{\tau-1}.
\end{align}
Then, we consider the following two cases: \textbf{Case 1}: $\widetilde{f}\le1;$ \quad   \textbf{Case 2}: $\widetilde{f}>1.$

\textbf{Case 1}: By \eqref{5.27}, we have
\begin{align}\label{5.28}
\widetilde{f}^{p-1}P^{\tau-1}\le\left[\left(\frac{(p-1)na}{p}\right)^{\tau-1}+1\right](2^\tau+1)\omega^{-a(\tau-1)}.
\end{align}

\textbf{Case 2}: Notice that
\begin{align}\label{5.29}
\sup\limits_{d\in(1,+\infty)}\frac{d^{p-1}\left(1+d^{\frac{p}{2}}\right)^{\tau-1}}{\left[\left(1+d^{\frac{p}{2}}\right)^\tau d^{\frac{p}{2}}\right]^{1-\frac{2}{(\tau+1)p}}}\le C_{17}(p,\tau).
\end{align}
By \eqref{5.27} and \eqref{5.29}, we have
\begin{align}\label{5.30}
\widetilde{f}^{p-1}P^{\tau-1}\le C_{17}\left[\left(\frac{(p-1)na}{p}\right)^{\tau-1}+1\right]\omega^{-a(\tau-1)}\left[\left(1+\widetilde{f}^{\frac{p}{2}}\right)^\tau \widetilde{f}^{\frac{p}{2}}\right]^{1-\frac{2}{(\tau+1)p}}.
\end{align}
Since $\tau>\frac{n-p}{(n-1)p}$, it follows
$$(\tau+1)p>\frac{(n-2)p+n}{n-1}=\frac{(n-2)(p-1)}{n-1}+2\ge2.$$
Combining \eqref{5.28} and \eqref{5.30} and using $1+X^\sigma\le2(1+X)^\sigma$ for $X\ge0$ and $0<\sigma$, we have
\begin{align}\label{5.31}
\widetilde{f}^{p-1}P^{\tau-1}\le& C_{18}(n,p,q,\tau)\omega^{-a(\tau-1)}\left\{1+\left[\left(1+\widetilde{f}^{\frac{p}{2}}\right)^\tau \widetilde{f}^{\frac{p}{2}}\right]^{1-\frac{2}{(\tau+1)p}}\right\}\nonumber\\
\le&2C_{18}(n,p,q,\tau)\omega^{-a(\tau-1)}\left[1+\left(1+\widetilde{f}^{\frac{p}{2}}\right)^\tau \widetilde{f}^{\frac{p}{2}}\right]^{1-\frac{2}{(\tau+1)p}}.
\end{align}
Substituting \eqref{5.31} into \eqref{5.26}, we have
\begin{align}\label{5.32}
\int_\Omega\omega^{(2-n)a-2}\widetilde{f}^{\frac{p}{2}}P^{\tau}\eta^\gamma\le C_{19}\int_\Omega\omega^{(2-n-\tau)a}\left[1+\left(1+\widetilde{f}^{\frac{p}{2}}\right)^\tau \widetilde{f}^{\frac{p}{2}}\right]^{1-\frac{2}{(\tau+1)p}}\left(\sqrt{\kappa}\eta+|\nabla\eta|\right)^2\eta^{\gamma-2},
\end{align}
where
$$C_{19}(p,q,n,\tau,\gamma)=\frac{C_{16}(C_{16}+4)}{2}C_{18}.$$
Applying Young's inequality with exponents $\left(\frac{(\tau+1)p}{2},\frac{(\tau+1)p}{(\tau+1)p-2}\right)$, we obtain
\begin{align*}
&C_{19}\int_\Omega\omega^{(2-n-\tau)a}\left[1+\left(1+\widetilde{f}^{\frac{p}{2}}\right)^\tau \widetilde{f}^{\frac{p}{2}}\right]^{1-\frac{2}{(\tau+1)p}}\left(\sqrt{\kappa}\eta+|\nabla\eta|\right)^2\eta^{\gamma-2}\nonumber\\
\le&\epsilon_0\int_\Omega \omega^{(2-n-\tau)a-2}\left[1+\left(1+\widetilde{f}^{\frac{p}{2}}\right)^\tau \widetilde{f}^{\frac{p}{2}}\right]\eta^\gamma+C_{20}\int_\Omega \omega^{(2-n-\tau)a-2+(\tau+1)p}\left(\sqrt{\kappa}\eta+|\nabla\eta|\right)^{(\tau+1)p}\eta^{\gamma-(\tau+1)p},
\end{align*}
where $\epsilon_0>0$ and $C_{20}=C_{20}(\epsilon_0,n,p,q,\tau,\gamma)>0$. Substituting the above inequality into \eqref{5.32}, we get
\begin{align}\label{5.33}
\int_\Omega\omega^{(2-n)a-2}\widetilde{f}^{\frac{p}{2}}P^{\tau}\eta^\gamma\le&\epsilon_0\int_\Omega \omega^{(2-n-\tau)a-2}\left[1+\left(1+\widetilde{f}^{\frac{p}{2}}\right)^\tau \widetilde{f}^{\frac{p}{2}}\right]\eta^\gamma\nonumber\\
&+C_{20}\int_\Omega \omega^{(2-n-\tau)a-2+(\tau+1)p}\left(\sqrt{\kappa}\eta+|\nabla\eta|\right)^{(\tau+1)p}\eta^{\gamma-(\tau+1)p}.
\end{align}
In view of \eqref{Pv}, we infer from the above inequality
\begin{align}\label{5.34}
\int_\Omega\omega^{(2-n)a-2}\widetilde{f}^{\frac{p}{2}}P^{\tau}\eta^\gamma
\ge&\min\left\{1,~\left(\frac{(p-1)na}{p}\right)^{\tau}\right\}\int_\Omega\omega^{(2-n-\tau)a-2}
\widetilde{f}^{\frac{p}{2}}\left(1+\widetilde{f}^\frac{p}{2}\right)^{\tau}\eta^\gamma.
\end{align}
Hence, combining \eqref{5.33} and \eqref{5.34} leads to
\begin{align*}
&\int_\Omega\omega^{(2-n-\tau)a-2}\widetilde{f}^{\frac{p}{2}}\left(1+\widetilde{f}^\frac{p}{2}\right)^{\tau}\eta^\gamma\nonumber\\
\le&C_{21}\epsilon_0\int_\Omega \omega^{(2-n-\tau)a-2}\left[1+\left(1+\widetilde{f}^{\frac{p}{2}}\right)^\tau \widetilde{f}^{\frac{p}{2}}\right]\eta^\gamma\nonumber\\
&+C_{21}C_{20}\int_\Omega \omega^{(2-n-\tau)a-2+(\tau+1)p}\left(\sqrt{\kappa}\eta+|\nabla\eta|\right)^{(\tau+1)p}\eta^{\gamma-(\tau+1)p},
\end{align*}
where $C_{21}=C_{21}(n,p,q,\tau,\gamma)>0$. By letting $0<\epsilon_0<\frac{1}{2C_{21}}$, we obtain
\begin{align}\label{5.36}
&\int_\Omega\omega^{(2-n-\tau)a-2}\widetilde{f}^{\frac{p}{2}}\left(1+\widetilde{f}^\frac{p}{2}\right)^{\tau}\eta^\gamma\nonumber\\
\le&\frac{C_{21}\epsilon_0}{1-C_{21}\epsilon_0}\int_\Omega \omega^{(2-n-\tau)a-2}\eta^\gamma+\frac{C_{21}C_{20}}{1-C_{21}\epsilon_0}\int_\Omega \omega^{(2-n-\tau)a-2+(\tau+1)p}\left(\sqrt{\kappa}\eta+|\nabla\eta|\right)^{(\tau+1)p}\eta^{\gamma-(\tau+1)p}.
\end{align}

On the other hand, we have
\begin{align*}
\int_\Omega \omega^{(2-n-\tau)a-2}\widetilde{f}^{\frac{p}{2}}\eta^\gamma=&-\frac{1}{(n-2+\tau)a+1}\int_\Omega
\left\langle\widetilde{f}^{\frac{p}{2}-1}\nabla\omega,\nabla\omega^{(2-n-\tau)a-1}\right\rangle\eta^\gamma\nonumber\\
=&\frac{1}{(n-2+\tau)a+1}\int_\Omega \omega^{(2-n-\tau)a-1}\Delta_p\omega\eta^\gamma\nonumber\\
&+\frac{\gamma}{(n-2+\tau)a+1}\int_\Omega \omega^{(2-n-\tau)a-1}\widetilde{f}^{\frac{p}{2}-1}\langle\nabla\omega,\nabla\eta\rangle\eta^{\gamma-1}\nonumber\\
=&\frac{1}{(n-2+\tau)a+1}\int_\Omega \omega^{(2-n-\tau)a-2}\left(\frac{(p-1)na}{p}\widetilde{f}^\frac{p}{2}+1\right)\eta^\gamma\nonumber\\
&+\frac{\gamma}{(n-2+\tau)a+1}\int_\Omega \omega^{(2-n-\tau)a-1}\widetilde{f}^{\frac{p}{2}-1}\langle\nabla\omega,\nabla\eta\rangle\eta^{\gamma-1}.
\end{align*}
Hence, we have
\begin{align*}
\int_\Omega \omega^{(2-n-\tau)a-2}\eta^\gamma=&\left[(n-2+\tau)a+1-\frac{(p-1)na}{p}\right]\int_\Omega \omega^{(2-n-\tau)a-2}\widetilde{f}^\frac{p}{2}\eta^\gamma\\
&-\gamma\int_\Omega \omega^{(2-n-\tau)a-1}\widetilde{f}^{\frac{p}{2}-1}\langle\nabla\omega,\nabla\eta\rangle\eta^{\gamma-1}.
\end{align*}
Therefore, we have
\begin{align}\label{5.37}
\int_\Omega \omega^{(2-n-\tau)a-2}\eta^\gamma\le C_{22}(n,p,q,\tau,\gamma)\left(\int_\Omega \omega^{(2-n-\tau)a-2}\widetilde{f}^\frac{p}{2}\eta^\gamma+\int_\Omega \omega^{(2-n-\tau)a-1}\widetilde{f}^{\frac{p-1}{2}}|\nabla\eta|\eta^{\gamma-1}\right).
\end{align}
Applying Young's inequality with exponents $\left(p,\frac{p}{p-1}\right)$ to the last integral, 
we obtain
\begin{align}\label{5.38}
\int_\Omega \omega^{(2-n-\tau)a-1}\widetilde{f}^{\frac{p-1}{2}}|\nabla\eta|\eta^{\gamma-1}
\le\frac{p-1}{p}\int_\Omega\omega^{(2-n-\tau)a-2}\widetilde{f}^\frac{p}{2}\eta^\gamma+\frac{1}{p}\int_\Omega \omega^{(2-n-\tau)a-2+p}|\nabla\eta|^p\eta^{\gamma-p}.
\end{align}
By applying Young's inequality with exponents $\left(\frac{\tau+1}{\tau},~\tau+1\right)$ again, we obtain the following integral inequality
\begin{align}\label{5.39}
&\int_\Omega \omega^{(2-n-\tau)a-2+p}|\nabla\eta|^p\eta^{\gamma-p}\nonumber\\
\le&\epsilon_1\int_\Omega \omega^{(2-n-\tau)a-2}\eta^\gamma+C_{23}(\epsilon_1,\tau)\int_\Omega\omega^{(2-n-\tau)a+p(\tau+1)-2}|\nabla\eta|^{(\tau+1)p}\eta^{\gamma-(\tau+1)p}\nonumber\\
\le&\epsilon_1\int_\Omega \omega^{(2-n-\tau)a-2}\eta^\gamma+C_{23}(\epsilon_1,\tau)\int_\Omega\omega^{(2-n-\tau)a+p(\tau+1)-2}
\left(\sqrt{\kappa}\eta+|\nabla\eta|\right)^{(\tau+1)p}\eta^{\gamma-(\tau+1)p}.
\end{align}
Now, combining \eqref{5.37}, \eqref{5.38} and \eqref{5.39} leads to
\begin{align*}
\int_\Omega \omega^{(2-n-\tau)a-2}\eta^\gamma\le& C_{24}(n,p,q,\tau,\gamma)\left(\int_\Omega\omega^{(2-n-\tau)a-2}\widetilde{f}^\frac{p}{2}\eta^\gamma+\epsilon_1\int_\Omega \omega^{(2-n-\tau)a-2}\eta^\gamma\right)\nonumber\\
&+C_{25}(n,p,q,\tau,\gamma,\epsilon_1)\int_\Omega\omega^{(2-n-\tau)a+p(\tau+1)-2}
\left(\sqrt{\kappa}\eta+|\nabla\eta|\right)^{(\tau+1)p}\eta^{\gamma-(\tau+1)p}.
\end{align*}
Letting $\epsilon_1=\frac{1}{2C_{24}}$, we rearrange the above inequalty to obtain
\begin{align}\label{5.40}
\int_\Omega \omega^{(2-n-\tau)a-2}\eta^\gamma\le& 2C_{24}\int_\Omega\omega^{(2-n-\tau)a-2}\widetilde{f}^\frac{p}{2}\eta^\gamma\nonumber\\
&+2C_{26}(n,p,q,\tau,\gamma)\int_\Omega\omega^{(2-n-\tau)a+p(\tau+1)-2}\left(\sqrt{\kappa}\eta+|\nabla\eta|\right)^{(\tau+1)p}
\eta^{\gamma-(\tau+1)p}.
\end{align}
From \eqref{5.36} we can see
\begin{align}\label{5.41}
&\int_\Omega\omega^{(2-n-\tau)a-2}\widetilde{f}^{\frac{p}{2}}\eta^\gamma\nonumber\\
\le&\frac{C_{21}\epsilon_0}{1-C_{21}\epsilon_0}\int_\Omega \omega^{(2-n-\tau)a-2}\eta^\gamma+\frac{C_{21}C_{20}}{1-C_{21}\epsilon_0}
\int_\Omega \omega^{(2-n-\tau)a-2+(\tau+1)p}\left(\sqrt{\kappa}\eta+|\nabla\eta|\right)^{(\tau+1)p}\eta^{\gamma-(\tau+1)p}.
\end{align}
Substituting \eqref{5.41} into \eqref{5.40} and collecting like terms, we obtain
\begin{align*}
&\left(1-\frac{2C_{24}C_{21}\epsilon_0}{1-C_{21}\epsilon_0}\right)\int_\Omega \omega^{(2-n-\tau)a-2}\eta^\gamma\nonumber\\
\le&\left(\frac{2C_{24}C_{21}C_{20}}{1-C_{21}\epsilon_0}+2C_{26}\right)\int_\Omega \omega^{(2-n-\tau)a-2+(\tau+1)p}\left(\sqrt{\kappa}\eta+|\nabla\eta|\right)^{(\tau+1)p}\eta^{\gamma-(\tau+1)p}.
\end{align*}
Letting $\epsilon_0=\epsilon_0(n,p,q,\gamma,\tau)\in\left(0,\frac{1}{C_{21}}\right)$ small enough, such that
$$1-\frac{2C_{24}C_{21}\epsilon_0}{1-C_{21}\epsilon_0}\ge\frac{1}{2}.$$
Then, we have
\begin{align}\label{5.42}
    &\int_\Omega \omega^{(2-n-\tau)a-2}\eta^\gamma\nonumber\\
    \le&C_{27}(n,p,q,\tau,\gamma)\int_\Omega \omega^{(2-n-\tau)a-2+(\tau+1)p}\left(\sqrt{\kappa}\eta+|\nabla\eta|\right)^{(\tau+1)p}\eta^{\gamma-(\tau+1)p}.
\end{align}
Combining \eqref{5.36} and \eqref{5.42}, we obtain
\begin{align}\label{5.43}
&\int_\Omega \omega^{(2-n-\tau)a-2}\eta^\gamma+\int_\Omega\omega^{(2-n-\tau)a-2}\widetilde{f}^{\frac{p}{2}(\tau+1)}\eta^\gamma\nonumber\\
\le&C_{28}(n,p,q,\tau,\gamma)\int_\Omega \omega^{(2-n-\tau)a-2+(\tau+1)p}\left(\sqrt{\kappa}\eta
+|\nabla\eta|\right)^{(\tau+1)p}\eta^{\gamma-(\tau+1)p}.
\end{align}
Choosing
\begin{align*}
\max\left\{\frac{n-p}{(n-1)p},~\frac{n-p}{p}\right\}<\tau<\frac{n-p}{p-1},
\end{align*}
we have
$$\frac{p(\tau+1)-2}{n-2+\tau}=p-\frac{pn-3p+2}{n-2+\tau}<p-\frac{pn-3p+2}{n-2+\frac{n-p}{p-1}}=1<a$$
and
$$(\tau+1)p>\left(\frac{n-p}{p}+1\right)p=n.$$
Therefore, we obtain
\begin{align*}
n<(\tau+1)p<(n-2+\tau)a+2.
\end{align*}
It is not hard to verify
\begin{align}\label{5.44}
&C_{28}\int_\Omega \omega^{(2-n-\tau)a-2+(\tau+1)p}\left(\sqrt{\kappa}\eta+|\nabla\eta|\right)^{(\tau+1)p}\eta^{\gamma-(\tau+1)p}\nonumber\\
\le&\frac{1}{2}\int_\Omega \omega^{(2-n-\tau)a-2}\eta^\gamma+C_{29}(n,p,q,\gamma,\tau)
\int_\Omega\left(|\nabla\eta|+\sqrt{\kappa}\eta\right)^{(n-2+\tau)a+2}\eta^{\gamma-(n-2+\tau)a-2},
\end{align}
where we have used the Young's inequality with exponent pair $$\left(\frac{(n-2+\tau)a+2}{(n-2+\tau)a+2-p(\tau+1)},~\frac{(n-2+\tau)a+2}{p(\tau+1)}\right)$$
for the right hand side of the above inequality. Substituting \eqref{5.44} into \eqref{5.43}, we have
\begin{align*}
&\frac{1}{2}\int_\Omega \omega^{(2-n-\tau)a-2}\eta^\gamma+\int_\Omega\omega^{(2-n-\tau)a-2}\widetilde{f}^{\frac{p}{2}(\tau+1)}
\eta^\gamma\nonumber\\
\le& C_{29}\int_\Omega\left(|\nabla\eta|+\sqrt{\kappa}\eta\right)^{(n-2+\tau)a+2}\eta^{\gamma-(n-2+\tau)a-2}.
\end{align*}
Hence, we complete the proof of Lemma \ref{lemma5.4}.

\end{proof}

\subsection{Proof of Theorem \ref{theorem5.1}}\

Now, we apply Morrey Sobolev inequality to obtain the $L^\infty-$estimate of $u^{q-p+1}$. Then we give the following proof.
\begin{proof}
Let $x_1\in B_R(x_0)$ and
\begin{align}\label{rho}
\rho=\frac{1}{R^{-1}+\sqrt{\kappa}}.
\end{align}
By \eqref{5.24} and letting $0\le\eta\le1$ satisfy
\begin{align*}
\begin{cases}
\mathrm{supp}\eta\subset B_{2\rho}(x_1),\quad|\nabla \eta|\leq \frac{C(n)}{\rho},\\[3mm]
\eta\equiv 1\quad in\quad B_\rho(x_1),
\end{cases}
\end{align*}
we have
\begin{align}\label{5.47}
&\int_{B_\rho(x_1)}\omega^{(2-n-\tau)a-2}+\int_{B_\rho(x_1)}\omega^{(2-n-\tau)a-2}\widetilde{f}^{\frac{p}{2}(\tau+1)}\nonumber\\
\le&\int_{B_{2\rho}(x_1)}\omega^{(2-n-\tau)a-2}\eta^\gamma+\int_{B_{2\rho}(x_1)}\omega^{(2-n-\tau)a-2}\widetilde{f}^{\frac{p}{2}(\tau+1)}
\eta^\gamma\nonumber\\
\le& \mathcal{C}_{10}\int_{B_{2\rho}(x_1)}\left(|\nabla\eta|+\sqrt{\kappa}\eta\right)^{(n-2+\tau)a+2}\eta^{\gamma-(n-2+\tau)a-2}\nonumber\\
\le&\frac{\mathcal{C}_{10}(1+C)^{(n-2+\tau)a+2}}{\rho^{(n-2+\tau)a+2}}\left|B_{2\rho}(x_1)\right|.
\end{align}
By Bishop-Gromov comparison theorem and $\sqrt{\kappa}\rho\le1$, we can know that
\begin{align}\label{5.48}
\frac{\left|B_{2\rho}(x_1)\right|}{\left|B_{\rho}(x_1)\right|}\le C_{30}(n).
\end{align}
Substituting \eqref{5.48} into \eqref{5.47} and dividing both sides by $\left|B_{\rho}(x_1)\right|$, we have
\begin{align}\label{5.49}
&\fint_{B_\rho(x_1)}\omega^{(2-n-\tau)a-2}+\fint_{B_\rho(x_1)}\omega^{(2-n-\tau)a-2}\widetilde{f}^{\frac{p}{2}(\tau+1)}\le C_{31}(n,p,q,\gamma,\tau)\rho^{-(n-2+\tau)a-2}.
\end{align}
By \eqref{range}, \eqref{5.49} and H\"older's inequality, we obtain
\begin{align}\label{5.50}
\fint_{B_\rho(x_1)}\omega^{p(\tau+1)-(n-2+\tau)a-2}\le&\left(\fint_{B_\rho(x_1)}\omega^{-(n-2+\tau)a-2}\right)^{1-\frac{p(\tau+1)}{(n-2+\tau)a+2}}\nonumber\\
\le&C_{31}^{1-\frac{p(\tau+1)}{(n-2+\tau)a+2}}\rho^{p(\tau+1)-(n-2+\tau)a-2}.
\end{align}
Since
\begin{align*}
\fint_{B_\rho(x_1)}\left|\nabla\omega^{1-\frac{(n-2+\tau)a+2}{(\tau+1)p}}\right|^{(\tau+1)p}
=&\left(\frac{(n-2+\tau)a+2-(\tau+1)p}{(\tau+1)p}\right)^{(\tau+1)p}\fint_{B_\rho(x_1)}\omega^{(2-n-\tau)a-2}|\nabla\omega|^{p(\tau+1)}\\
=&\left(\frac{(n-2+\tau)a+2-(\tau+1)p}{(\tau+1)p}\right)^{(\tau+1)p}\fint_{B_\rho(x_1)}\omega^{(2-n-\tau)a-2}\widetilde{f}^{\frac{p}{2}(\tau+1)},
\end{align*}
we have
\begin{align}\label{5.51}
&\rho^{p(\tau+1)}\fint_{B_\rho(x_1)}\left|\nabla\omega^{1-\frac{(n-2+\tau)a+2}{(\tau+1)p}}\right|^{(\tau+1)p}\nonumber\\
\le&\left(\frac{(n-2+\tau)a+2-(\tau+1)p}{(\tau+1)p}\right)^{(\tau+1)p} C_{31}\rho^{p(\tau+1)-(n-2+\tau)a-2}.
\end{align}
Combining \eqref{5.50} and \eqref{5.51}, we have
\begin{align}\label{5.53}
&\left(\fint_{B_\rho(x_1)}\omega^{\left(1-\frac{(n-2+\tau)a+2}{(\tau+1)p}\right)(\tau+1)p}\right)^{\frac{1}{p(\tau+1)}}+\rho\left(\fint_{B_\rho(x_1)}\left|\nabla\omega^{1-\frac{(n-2+\tau)a+2}{(\tau+1)p}}\right|^{(\tau+1)p}\right)^{\frac{1}{p(\tau+1)}}\nonumber\\
\le&C_{32}(p,q,n,\tau,\gamma)\rho^{1-\frac{(n-2+\tau)a+2}{(\tau+1)p}}.
\end{align}
By \eqref{5.53}, $p(\tau+1)>n$ (see \eqref{range}) and Morrey Sobolev inequality, we have
\begin{align*}
\sup_{B_{\frac{\rho}{2}}(x_1)}\left(\omega^{1-\frac{(n-2+\tau)a+2}{(\tau+1)p}}\right)\le C_{33}(n,p,q,\gamma,\tau)\rho^{1-\frac{(n-2+\tau)a+2}{(\tau+1)p}}
\end{align*}
By \eqref{range}, we have
$$1-\frac{(n-2+\tau)a+2}{(\tau+1)p}<0.$$
Therefore, we have
\begin{align}\label{5.54}
    \sup_{B_{\frac{\rho}{2}}(x_1)}\left(\omega^{-1}\right)\le C_{34}(n,p,q,\gamma,\tau){\rho^{-1}}.
\end{align}
Substituting \eqref{5.2} and \eqref{rho} into \eqref{5.54}, we have
\begin{align*}
    \left(\frac{q-p+1}{p}\right)^{\frac{p-1}{p}}\sup_{B_{\frac{\rho}{2}}(x_1)}u^{\frac{q-p+1}{p}}\le C_{34}\frac{1+\sqrt{\kappa}R}{R}.
\end{align*}
Hence, we have
\begin{align*}
    [u(x_1)]^{\frac{q-p+1}{p}}\le C_{35}(n,p,q,\gamma,\tau)\frac{1+\sqrt{\kappa}R}{R}.
\end{align*}
By $x_1\in B_R(x_0)$, we have
\begin{align*}
    \left\|u^{q-p+1}\right\|_{L^\infty(B_R(x_0))}\le C_{36}(n,p,q,\gamma,\tau)\left(\frac{1+\sqrt{\kappa}R}{R}\right)^p.
\end{align*}
Since $\tau=\tau(n,p,q)$ and $\gamma=\gamma(n,p,q)$, we finish the proof of Theorem \ref{theorem5.1}.

\end{proof}

\section{Proof of the main results}\

Theorem \ref{theorem3.3} has been proved in Chapter 3. Moreover, Theorem \ref{theorem5.1} has been proved in Chapter 5. In this section, we will prove the remaining conclusions.

\subsection{Proof of the Theorem \ref{theorem1.1}}\

By using Theorem 1.1 in \cite{WZ}, we have
\begin{theorem}\label{theorem6.1}
Let $n\le p$ and $(M,g)$ be an $n$-dim $(n\ge2)$ complete manifold with $\mathrm{Ric}\ge-(n-1)\kappa$, where $\kappa$ is a non-negative constant. Assume $u$ is a positive solution to equation \eqref{new1.1} on the geodesic ball $B_{2R}(x_0)\subset M$. If the constants $p$ and $q$ satisfy  the following condition
\begin{align*}
q<\frac{\beta}{2}\cdot\frac{n+1}{n-1}(p-1)+\sqrt{\beta(p-1)\left[\frac{p-n}{(n-1)^2}\beta+\frac{2}{n-1}\right]},
\end{align*}
where $\beta\in(0,+\infty)$,
then there exists a positive constant ${\mathcal{C}}_0={\mathcal{C}}_0(n,p,q, \beta)$ such that the following estimate holds true
\begin{align}\label{6.1}
\mathop{\sup}\limits_{B_{\frac{R}{2}}\left(x_0\right)}\frac{|\nabla u|^2}{u^\beta}\le\mathcal{C}\frac{1+\kappa R^2}{R^2}\mathop{\sup}\limits_{B_{{R}}(x_0)}\left(u^{2-\beta}\right).
\end{align}
\end{theorem}

\begin{remark}\label{remark6.2}
\item[(1)] Using Theorem 1.1 in \cite{WZ}, we can achieve the above theorem under $n\ge3$. The proof of Theorem \ref{theorem6.1} under $n=2$ is similar. In fact, one just needs to use Lemma 3.6 in \cite{WZ} to achieve a integral inequality and then use Theorem \ref{theorem2.6}.
\item[(2)] By Definition \ref{def3.1}, we can know that $u$ satisfies $\beta-$gradient estimate.
\item[(3)] For any $q\in \mathbb{R}$, one can choose appropriate $\beta=\beta(n,p,q)\in(2,+\infty)$ such that \eqref{6.1} holds true.
\item[(4)] When $1<p<n$, $u$ still satisfies $\beta-$gradient estimate under the above strict bound on $q$, by restricting $\beta\in\left(0,~\frac{2(n-1)}{n-p}\right)$.
\end{remark}

\noindent\textbf{Proof of the Theorem \ref{theorem1.1}.}
\begin{proof}
We consider the following two cases: \textbf{Case 1}: $1<p<n;$ \quad \textbf{Case 2}: $p\ge n.$

\noindent \textbf{Case 1}: First suppose $p-1<q<p^*-1$ By Lemma \ref{Lemma4.5}, we have
\begin{align}\label{6.2}
\mathop{\sup}\limits_{B_{\widetilde R}(o)}\frac{|\nabla u|^p}{u^p}\le\mathcal{C}_{37}(n,p,q)\left[\left(\frac{1+\sqrt{\kappa}\widetilde R}{\widetilde R}\right)^p+\left\|u^{q-p+1}\right\|_{L^\infty(B_{2\widetilde R}(o))}\right].
\end{align}
By Theorem \ref{theorem5.1}, we have
\begin{align}\label{6.3}
\left\|u^{q-p+1}\right\|_{L^\infty(B_{2\widetilde R}(o))}\le C_{38}(n,p,q)\left(\frac{1+\sqrt{\kappa}\widetilde R}{\widetilde R}\right)^p
\end{align}
where $p-1<q<\frac{np}{n-p}-1$. Substituting \eqref{6.3} into \eqref{6.2}, we have
\begin{align}\label{6.4}
\mathop{\sup}\limits_{B_{\widetilde R}(o)}\frac{|\nabla u|^p}{u^p}\le C_{37}(1+C_{38})\left(\frac{1+\sqrt{\kappa}\widetilde R}{\widetilde R}\right)^p,
\end{align}
where $p-1<q<\frac{np}{n-p}-1$. By Corollary 1.2 in \cite{HWW} for $n>2$ and by (1) in Remark 6.2 with $\beta=2$ for $n=2$, we can know that for any $q<\frac{n+3}{n-1}(p-1)$, the following estimate holds true
\begin{align}\label{6.5}
\sup_{B_{\widetilde R}(o)}\frac{|\nabla u|}{u}\le C_{39}(n,p,q)\frac{1+\sqrt{\kappa}\widetilde R}{\widetilde R}.
\end{align}
Combining \eqref{6.4} and \eqref{6.5}, we finish the proof of Theorem \ref{theorem1.1} under case 1.

\noindent \textbf{Case 2}: By (2) and (3) in Remark \ref{remark6.2}, we can know that for any $q\in\mathbb{R}$, there exists $\beta=\beta(n,p,q)\in(2,~+\infty)$, such that the following $\beta-$gradient estimate holds true for any $B_{2\Hat{r}}(x_0)\subset B_{17\widetilde{R}}(o)$
\begin{align*}
\mathop{\sup}\limits_{B_{\frac{\Hat r}{2}}\left(x_0\right)}\frac{|\nabla u|^2}{u^\beta}\le {C}_{40}(n,p,q)\frac{1+\kappa \Hat{r}^2}{\Hat{r}^2}\mathop{\sup}\limits_{B_{\Hat{r}}(x_0)}\left(u^{2-\beta}\right).
\end{align*}
By \eqref{new1.1}, $u$ is a positive weak $p$-superharmonic function.  By Theorem \ref{theorem3.3}, we have the following gradient estimate
\begin{align}\label{6.6}
          \sup_{B_{\widetilde R}(o)}\frac{|\nabla u|}{u}\le C_{40}(n,p,q)\frac{1+\sqrt{\kappa}\widetilde R}{\widetilde R}.
     \end{align}
Combining above, we finish the proof of Theorem \ref{theorem1.1}.

\end{proof}

\subsection{Proof of the Corollary \ref{corollary1.2}}\
\begin{proof}
    Assume $u$ is a positive solution of \eqref{new1.1} on $M$. By using Theorem \ref{theorem1.1}, we can know that if
    \begin{align*}
    q<
\begin{cases}
\frac{np}{n-p}-1,&1<p<n,\\[3mm]
+\infty,&p\ge n,
\end{cases}
\end{align*}
    then there exists a positive constant ${\mathcal{C}}={\mathcal{C}}(n,p,q)$ such that the following estimate holds true
    \begin{align*}
        \sup_{B_{\widetilde R}(o)}\frac{|\nabla u|}{u}\le\frac{\mathcal{C}}{\widetilde R}.
    \end{align*}
    By letting $\widetilde R\longrightarrow +\infty$, we can know that
\begin{align*}
\mathop{\sup}\limits_{M}|\nabla u|=0.
\end{align*}
Hence, $u$ is a constant. But, any positive constant is not a positive solution to \eqref{new1.1}.

\end{proof}

\subsection{Proof of the Corollary \ref{corollary1.5}}\
\begin{proof}
    By Theorem \ref{theorem1.1} and $\sqrt{\kappa}r\le 1$, we have
\begin{align*}
    \sup_{B_r(o)}|\nabla\ln u|\le\frac{2\mathcal{C}}{r}
\end{align*}
where $q$ satisfies
\begin{align*}
    q<
\begin{cases}
\frac{np}{n-p}-1,&1<p<n,\\[3mm]
+\infty,&p\ge n.
\end{cases}
\end{align*}
For any $y_1,~y_2\in B_r(o)$, we have
\begin{align}\label{6.7}
    |\ln u(y_1)-\ln u(y_2)|\le&|\ln u(y_1)-\ln u(o)|+|\ln u(y_2)-\ln u(o)|.
\end{align}
Choosing the unit-speed minimizing geodesics $\widetilde \gamma_i(t)$ joining $o$ and $y_i$ $(i=1,2)$:
$$\widetilde{\gamma}_i:[0,~d_i]\longrightarrow B_r(o),\quad\widetilde{\gamma}_i(0)=o, \quad\widetilde{\gamma}_i(d_i)=y_i$$
where $d_i=dist(o,y_i)$ is the distance of $o$ and $y_i$. So we have
\begin{align}\label{6.8}
    |\ln u(y_i)-\ln u(o)|=\left|\int_0^{d_i}\frac{d}{dt}[(\ln u)\circ\widetilde\gamma_i(t)]dt\right|\le\int_0^{d_i}\left|\frac{d}{dt}[(\ln u)\circ\widetilde\gamma_i(t)]\right|dt.
\end{align}
Since
\begin{align}\label{6.9}
    \left|\frac{d}{dt}[(\ln u)\circ\widetilde\gamma_i(t)]\right|\le|\nabla\ln u||\widetilde\gamma_i'(t)|\le\frac{2\mathcal{C}}{r},
\end{align}
it follows from \eqref{6.8} and \eqref{6.9} that
\begin{align}\label{6.10}
     |\ln u(y_i)-\ln u(o)|\le2\mathcal{C}.
\end{align}
By \eqref{6.10}, we have
\begin{align*}
    |\ln u(y_1)-\ln u(y_2)|\le4\mathcal{C}.
\end{align*}
Therefore, for any $y_1,~y_2\in B_r(o)$, we have
\begin{align*}
    \frac{u(y_1)}{u(y_2)}\le e^{4\mathcal{C}}.
\end{align*}
Combining above, we finish the proof of Corollary \ref{corollary1.5}.

\end{proof}

\subsection{Proof of the Corollary \ref{corollary1.12}}\
\begin{proof}
Fix $x\in B_{R}(o)$ and let
    \begin{align*}
        r_x=\min\left\{R,~\left(\kappa^{-\frac{1}{2}}\right)_+\right\},
    \end{align*}
    where $\left(\kappa^{-\frac{1}{2}}\right)_+=+\infty$ if $\kappa=0$. Then we have
    \begin{align*}
        B_{16r_x}(x)\subset B_{17R}(o) \quad and\quad \sqrt{\kappa}r_x\le1.
    \end{align*}
    Letting $0\le\eta\le1$ satisfy
\begin{align}
\begin{cases}\label{6.11}
\mathrm{supp}\eta\subset B_{r_x}(x),\quad|\nabla \eta|\leq \frac{C(n)}{r_x},\\[3mm]
\eta\equiv 1\quad in\quad B_{\frac{r_x}{2}}(x).
\end{cases}
\end{align}
Testing \eqref{new1.1} with $u^{1-p}\eta^p$, we have
\begin{align}\label{6.12}
    \int_{ B_{r_x}(x)}u^{q-p+1}\eta^p=&\int_{ B_{r_x}(x)}|\nabla u|^{p-2}\left\langle\nabla u,(1-p)u^{-p}\eta^p\nabla u+pu^{1-p}\eta^{p-1}\nabla\eta\right\rangle\nonumber\\
    \le&p\int_{ B_{r_x}(x)}\frac{|\nabla u|^{p-1}}{u^{p-1}}|\nabla\eta|\eta^{p-1}-(p-1)\int_{ B_{r_x}(x)}\frac{|\nabla u|^p}{u^p}\eta^p.
\end{align}
By Young's inequality, we obtain
\begin{align}\label{6.13}
    p\int_{ B_{r_x}(x)}\frac{|\nabla u|^{p-1}}{u^{p-1}}|\nabla\eta|\eta^{p-1}\le (p-1)\int_{ B_{r_x}(x)}\frac{|\nabla u|^p}{u^p}\eta^p+\frac{1}{p}\int_{B_{r_x}(x)}|\nabla\eta|^p.
\end{align}
Substituting \eqref{6.13} into \eqref{6.12}, we arrive at
\begin{align}\label{6.14}
    \int_{ B_{r_x}(x)}u^{q-p+1}\eta^p\le\frac{1}{p}\int_{B_{r_x}(x)}|\nabla\eta|^p.
\end{align}
By \eqref{6.11} and \eqref{6.14}, we have
\begin{align*}
    \mathop{\inf}_{x\in B_{\frac{r_x}{2}}(x)}(u^{q-p+1})\left|B_{\frac{r_x}{2}}(x)\right|\le\frac{1}{p}\frac{1}{r_x^p}|B_{r_x}(x)|.
\end{align*}
By Bishop-Gromov comparison theorem and $\sqrt{\kappa}r_x\le1$, we can know that
\begin{align*}
\frac{\left|B_{r_x}(x)\right|}{\left|B_{\frac{r_x}{2}}(x)\right|}\le C_{41}(n).
\end{align*}
Hence, we have
\begin{align}\label{6.15}
     \mathop{\inf}_{x\in B_{\frac{r_x}{2}}(x)}(u^{q-p+1})\le C_{42}(n,p)\frac{1}{r_x^p}\le C_{42}(n,p)\left(\frac{1+\sqrt{\kappa}R}{R}\right)^p.
\end{align}
By Corollary \ref{corollary1.5}, we have
\begin{align*}
\mathop{\sup}_{B_{\frac{r_x}{2}}(x)}u\le\overline{\mathcal{C}}(n,p,q)\mathop{\inf}_{B_{\frac{r_x}{2}}(x)}u.
\end{align*}
Hence, we have
\begin{align}\label{6.16}
      [u(x)]^{q-p+1}\le\mathop{\sup}_{x\in B_{\frac{r_x}{2}}(x)}(u^{q-p+1})\le C_{43}(n,p,q)\mathop{\inf}_{x\in B_{\frac{r_x}{2}}(x)}(u^{q-p+1}).
\end{align}
Inserting \eqref{6.16} into \eqref{6.15}, we obtain
\begin{align*}
    [u(x)]^{q-p+1}\le C_{44}(n,p,q)\left(\frac{1+\sqrt{\kappa}R}{R}\right)^p.
\end{align*}
Since $x\in B_R(o)$, we have
\begin{align*}
\sup_{B_R(o)}u^{q-p+1}\le\mathcal{C}(n,p,q)\left(\frac{1+\sqrt{\kappa} R}{ R}\right)^p.
\end{align*}
Therefore, we finish the proof of Corollary \ref{corollary1.12}.

\end{proof}

\subsection{Proof of the Corollary \ref{corollary1.11}}\
\begin{proof}
For any $x\in \Omega$, we have $B_{\frac{d(x,\partial\Omega)}{2}}\left(x\right)\subset\Omega$. By Remark 1.13, we can achieve the following estimate
\begin{align*}
\sup_{B_{\frac{d(x,\partial\Omega)}{36}}(x)}\left(\frac{|\nabla u|^p}{u^p}+u^{q-p+1}\right)\le\mathcal{C}(n,p,q)\left(\frac{1+\sqrt{\kappa}d(x,\partial\Omega)}{d(x,\partial\Omega)}\right)^p,
\end{align*}
where $q<p^*-1$. Hence, we have
\begin{align*}
\frac{|\nabla u(x)|^p}{u(x)^p}+u(x)^{q-p+1}\le \mathcal{C}(n,p,q)\left(\frac{1+\sqrt{\kappa}d(x,\partial\Omega)}{d(x,\partial\Omega)}\right)^p
\end{align*}
By $p-1<q<p^*-1$ and the above estimate, we have
\begin{align*}
    |\nabla u(x)|=&\frac{|\nabla u(x)|}{u(x)}u(x)\le C_{45}(n,p,q)\frac{1+\sqrt{\kappa}d(x,\partial\Omega)}{d(x,\partial\Omega)}\left(\frac{1+\sqrt{\kappa}d(x,\partial\Omega)}{d(x,\partial\Omega)}\right)^\frac{p}{q-p+1}\nonumber\\
    \le&C_{45}(n,p,q)\left(\frac{1+\sqrt{\kappa}d(x,\partial\Omega)}{d(x,\partial\Omega)}\right)^\frac{q+1}{q-p+1}
\end{align*}
and
\begin{align*}
    u(x)^{\frac{q+1}{p}}\le C_{46}(n,p,q)\left(\frac{1+\sqrt{\kappa}d(x,\partial\Omega)}{d(x,\partial\Omega)}\right)^\frac{q+1}{q-p+1}.
\end{align*}
Therefore, we finish the proof of Corollary \ref{corollary1.11}.

\end{proof}

\section{Generalizations of the main results}

Now we present some results concerning the equation of more general type as follows
\begin{align*}
\Delta_pu+h_0(u,|\nabla u|^2)=0.
\end{align*}
In the preceding sections, we have focused on the most representative case (e.g., $h_0(u,|\nabla u|^2)=u^q$) to keep the presentation concise. In this final section, we state the corresponding results in a more general setting. The proofs of these generalized results rely on the same techniques developed in this paper.

\subsection{\texorpdfstring{$h_0(a,b)$}{h_0(a,b)} is independent of b}

\begin{theorem}\label{theorem7.1}
Let $1<p$ and $(M,g)$ be an $n$-dim $(n\ge2)$ complete manifold with $\mathrm{Ric}\ge-(n-1)\kappa$, where $\kappa$ is a non-negative constant. Assume $h_0\in C^1((0,+\infty))$, $h_0>0$ and $u$ is a positive solution to equation
\begin{align}\label{7.1}
    \Delta_pu+h_0(u)=0
\end{align}
on the geodesic ball $B_{17{ R}}(o)\subset M$. Suppose there exists $q_0$ satisfying
\begin{align*}
    q_0<
\begin{cases}
\frac{np}{n-p}-1,&1<p<n,\\[3mm]
+\infty,&p\ge n,
\end{cases}
\end{align*}
such that
\begin{align}\label{7.2}
      a^{-q_0}h_0(a)
\end{align}
is nonincreasing on an interval containing the essential range of $u$ there.
Then, there exists a positive constant ${\mathcal{C}}={\mathcal{C}}(n,p,q_0)$, which depends only on $n$, $p$ and $q_0$, such that the following estimate holds true
\begin{align*}
\sup_{B_{ R}(o)}\frac{|\nabla u|}{u}\le\mathcal{C}\frac{1+\sqrt{\kappa} R}{ R}.
\end{align*}
\end{theorem}
\begin{remark}
    \item[(1)] In fact, the monotonicity in \eqref{7.2} is equivalent to
    $$ah_0'(a)\le q_0h_0(a).$$
    \item[(2)] Letting $h_0(u)=u^q$, we can achieve Theorem \ref{theorem1.1}.
\end{remark}

Using Theorem \ref{theorem7.1},  we can derive the following Harnack inequality.
\begin{corollary}\label{corollary7.3}
Assume $u$ is a positive solution to equation \eqref{7.1} on $\Omega$.  Under the same assumptions of Theorem \ref{theorem7.1} and
letting $$\sqrt{\kappa}r\le1\quad and\quad B_{17r}(o)\subset\Omega.$$  then there exists a positive constant ${\mathcal{C}}={\mathcal{C}}(n,p,q_0)$, such that the following Harnack inequality holds true
\begin{align*}
\mathop{\sup}_{B_{r}(o)}u\le{\mathcal{C}}\mathop{\inf}_{B_{r}(o)}u.
\end{align*}
\end{corollary}

\subsection{\texorpdfstring{$h_0(a,b)$}{h_0(a,b)} depends on both a and b}

\begin{theorem}\label{theorem7.4}
    Let $1<p$ and $(M,g)$ be an $n$-dim $(n\ge2)$ complete manifold with $\mathrm{Ric}\ge-(n-1)\kappa$, where $\kappa$ is a non-negative constant. Assume $h_0\in C^1((0,+\infty)\times[0,+\infty))$, $h_0\ge0$ and $u$ is a positive solution to equation
\begin{align}\label{7.3}
    \Delta_pu+h_0(u,|\nabla u|^2)=0
\end{align}
on the geodesic ball $B_{17{ R}}(o)\subset M$.  Let
       \begin{align*}
\begin{split}
\begin{cases}
\beta\in\left(2,~\frac{2(n-1)}{n-p}\right),&1<p<n,\\[3mm]
\beta\in(2,~+\infty),&p\ge n.
\end{cases}
\end{split}
\end{align*}
		 For this $\beta$, suppose there exists $\delta_0>0$ and $Q_0>0$, such that $h_0(a,b)$ satisfies
         \begin{align*}
             \left|b\frac{\partial h_0}{\partial b}\right|\le Q_0h_0
         \end{align*}
         and
        \begin{align*}
            a\frac{\partial h_0}{\partial a}+\beta b\frac{\partial h_0}{\partial b}\le\left[\frac{\beta}{2}\frac{n+1}{n-1}(p-1)+\sqrt{\beta(p-1)\left[\frac{p-n}{(n-1)^2}\beta+\frac{2}{n-1}\right]}-\delta_0\right]h_0
        \end{align*}
        on $I\subset \mathbb{R}^2$ containing the essential range of $(u,|\nabla u|^2)$ there.
Then, there exists a positive constant ${\mathcal{C}}={\mathcal{C}}(n,p,\beta,Q_0,\delta_0)$, which depends only on $n$, $p$, $\beta$, $Q_0$ and $\delta_0$, such that the following estimate holds true
\begin{align*}
\sup_{B_{R}(o)}\frac{|\nabla u|}{u}\le\mathcal{C}\frac{1+\sqrt{\kappa}R}{R}.
\end{align*}
\end{theorem}
\begin{remark}
    In fact, by deriving $\beta$-gradient estimate and using Theorem \ref{theorem3.3}, we can achieve the above theorem.
\end{remark}

Letting $p\ge n$ and using Theorem \ref{theorem7.4}, we have the following corollary.
\begin{corollary}
    Let $p\ge n$ and $(M,g)$ be an $n$-dim $(n\ge2)$ complete manifold with $\mathrm{Ric}\ge-(n-1)\kappa$, where $\kappa$ is a non-negative constant. Assume $h_0\in C^1((0,+\infty)\times[0,+\infty))$, $h_0\ge0$ and $u$ is a positive solution to equation
\begin{align*}
    \Delta_pu+h_0(u,|\nabla u|^2)=0
\end{align*}
on the geodesic ball $B_{17{R}}(o)\subset M$. Suppose there exists $\delta_1>0$ and $Q>0$, such that
\begin{align*}
     a\frac{\partial h_0}{\partial a}\le Qh_0 \quad and\quad -Qh_0\le 2b\frac{\partial h_0}{\partial b}\le \left(\frac{(n+1)(p-1)+2\sqrt{(p-1)(p-n)}}{n-1}-\delta_1\right)h_0
\end{align*}
on $I\subset \mathbb{R}^2$ containing the essential range of $(u,|\nabla u|^2)$ there.
Then, there exists a positive constant ${\mathcal{C}}={\mathcal{C}}(n,p,\delta_1,Q)$, which depends only on $n$, $p$, $Q$ and $\delta_1$, such that the following estimate holds true
\begin{align*}
\sup_{B_{R}(o)}\frac{|\nabla u|}{u}\le\mathcal{C}\frac{1+\sqrt{\kappa} R}{ R}.
\end{align*}
\end{corollary}

Using Theorem \ref{theorem7.4},  we can derive the following Harnack inequality.
\begin{corollary}\label{corollary7.3}
Assume $u$ is a positive solution to equation \eqref{7.3} on $\Omega$.  Under the same assumptions of Theorem \ref{theorem7.4} and
letting $$\sqrt{\kappa}r\le1\quad and\quad B_{17r}(o)\subset\Omega.$$  then there exists a positive constant ${\mathcal{C}}={\mathcal{C}}(n,p,\beta,\delta_0,Q_0)$, such that the following Harnack inequality holds true
\begin{align*}
\mathop{\sup}_{B_{r}(o)}u\le{\mathcal{C}}\mathop{\inf}_{B_{r}(o)}u.
\end{align*}
\end{corollary}

\hfill$\Box$

	\bigskip
	
	\noindent {\bf Acknowledgements}
	
	Linlin Sun acknowledges support from the National Natural Science Foundation of China (Grant Nos. 12571055 and 12671062), the Natural Science Foundation of Hunan Province (Grant No. 2026JJ20014), the 111 Project (Grant No. D23017), the Program for Science and Technology Innovative Research Team in Higher Educational Institutions ofHunan Province, China, the Hunan Research Center of the Basic Discipline Fundamental Algorithmic Theory and Novel Computational Methods, and the Key Laboratory of Mathematical Theory of Fluid Mechanics and Its Applications for Higher Education Institutions in Hunan Province; Y. Wang is supported by National Natural Science Foundation of China (Grant No.\,12431003).

\label{appendixB}

\end{document}